\documentclass[11pt,reqno,a4paper]{amsart}
\usepackage[width=155mm,height=235mm,centering,headheight=14pt,headsep=7mm]{geometry}
\usepackage{amsmath,amssymb,amsthm,mathtools,booktabs}
\usepackage[expansion=false]{microtype}
\usepackage{xcolor}
\definecolor{inklink}{rgb}{0.07,0.20,0.32}
\usepackage[colorlinks=true,linkcolor=inklink,citecolor=inklink,urlcolor=inklink,bookmarksnumbered=true,bookmarksdepth=2]{hyperref}
\hypersetup{pdftitle={Quasi-periodic standing waves for reversible quasilinear Klein--Gordon equations},pdfauthor={}}
\allowdisplaybreaks[2]
\makeatletter
\renewcommand{\@bibtitlestyle}{\section*{\refname}}
\makeatother
\numberwithin{equation}{section}
\newtheorem{theorem}{Theorem}[section]
\newtheorem{lemma}[theorem]{Lemma}
\newtheorem{proposition}[theorem]{Proposition}
\newtheorem{corollary}[theorem]{Corollary}
\theoremstyle{definition}
\theoremstyle{remark}\newtheorem{remark}[theorem]{Remark}
\newcommand{\av}[1]{\langle #1\rangle}
\newcommand{\Id}{\mathrm{Id}}
\newcommand{\Lip}{\mathrm{Lip}}
\newcommand{\ZZ}{\mathbb Z}
\newcommand{\TT}{\mathbb T}
\newcommand{\RR}{\mathbb R}
\newcommand{\cR}{\mathcal R}
\newcommand{\cL}{\mathcal L}
\newcommand{\cI}{\mathcal I}
\newcommand{\cP}{\mathcal P}
\newcommand{\diag}{\operatorname{diag}}
\newcommand{\eps}{\varepsilon}
\newcommand{\dd}{\mathrm d}
\DeclareMathOperator{\sgn}{sgn}
\newcommand{\NN}{\mathbb N}
\newcommand{\cE}{\mathcal E}
\newcommand{\cD}{\mathcal D}
\newcommand{\cW}{\mathcal W}
\newcommand{\cB}{\mathcal B}
\newcommand{\cJ}{\mathcal J}
\newcommand{\cA}{\mathcal A}
\newcommand{\ii}{\mathrm{i}}
\DeclareMathOperator{\meas}{meas}

\newcommand{\tr}{\mathsf T}
\newcommand{\be}{\mathbf e}
\newcommand{\AN}{\mathbf A}
\newcommand{\BN}{\mathbf B}
\newcommand{\FN}{\mathbf F}
\newcommand{\Nz}{\mathcal N}
\newcommand{\Zs}{\mathcal Z}
\newcommand{\Za}{Z^{[0]}}
\newcommand{\Zb}{Z^{[1]}}
\newcommand{\Mt}{\mathsf M}
\newcommand{\st}{\mathsf s}
\newcommand{\Al}{\operatorname{diag}(\alpha_i)}
\title[Standing waves for quasilinear Klein--Gordon equations]
{Quasi-periodic standing waves for reversible\\quasilinear Klein--Gordon equations}
\author{Huining Xue}
\date{}

\begin{document}
\begin{abstract}
We construct small quasi-periodic standing waves for autonomous
reversible quasilinear Klein--Gordon equations on the unit interval
with Dirichlet boundary conditions. The principal coefficients may
depend on the displacement, strain and velocity, and the equation
may contain a mixed space-time derivative. For any finite set of
distinct modes, we give an explicit nondegeneracy condition on the
quadratic and cubic terms. It concerns the variation of the temporal
frequencies normalized by the effective propagation speed. The mass
is fixed in a set of full measure containing every positive algebraic
number. The squared amplitudes are the only parameters, and the
admissible set has asymptotically full relative measure. To separate
the two characteristic directions, we solve a local integral equation
with a prescribed jump across the spatial diagonal. Averaging this
equation shows that the constant part of the normal perturbation on
the complementary modes is quadratic in the amplitude, even when
the principal coefficients vary to first order. We verify the
nondegeneracy condition for quadratic and cubic strain laws, a mixed
derivative equation and the massive Born--Infeld equation.
\end{abstract}
\maketitle
\tableofcontents

\section{Introduction and main result}\label{sec:intro}

Consider a string with fixed endpoints, a linear restoring force
and a wave speed that depends on the strain. A simple model is
\[
    u_{tt}-(1-\lambda u_x)u_{xx}+\mu u=0,\qquad
    u(t,0)=u(t,1)=0 ,
\]
where $\lambda\ne0$ and $\mu>0$ are fixed. Which finite
superpositions of linear standing waves persist as quasi-periodic
motions when only their amplitudes may vary? For $\mu=1$, our
answer applies to every finite set of distinct Dirichlet modes.
For each such set, the admissible squared amplitudes occupy a
proportion tending to one in any fixed positive box after rescaling.

Two different orders of magnitude enter this problem. A strain
of size $\eps$ changes the local wave speed at order $\eps$.
The first possible shift in the temporal frequencies of the standing
waves is of order $\eps^2$. At this same order, the effective
propagation speed also changes. Its contribution to the small
divisors grows with the spatial frequency. The twist condition
below takes both shifts into account.

We study the more general Dirichlet problem
\begin{equation}\label{eq:main}
 \begin{cases}
 u_{tt}-u_{xx}+\mu u+\AN(x,z)u_{xx}+\BN(x,z)u_{tx}+\FN(x,z)=0,\\
 z=(u,u_x,u_t),\qquad t\in\RR,\quad 0<x<1,\\
 u(t,0)=u(t,1)=0 .
 \end{cases}
\end{equation}
We identify the doubled interval with $\mathbb S=\RR/(2\ZZ)$
and write $z=(u,p,v)$. The coefficients are real and $C^\infty$ on
$\mathbb S\times\mathcal U$, where $\mathcal U$ is a neighborhood
of $0$ in $\RR^3$. We assume that $\AN,\BN=O(|z|)$ and
$\FN=O(|z|^2)$ and impose the two symmetries in the following table.
The signs indicate the transformation of each coefficient.
\begin{equation}\label{eq:sym}
\begin{array}{c|ccc}
 (x,u,p,v)\ \text{mapped to}&\AN&\BN&\FN\\ \hline
 (-x,-u,p,-v)&+&-&-\\
 (x,u,p,-v)&+&-&+
\end{array}
\end{equation}
The first symmetry permits odd extension of the displacement. The
second expresses time reversibility. We assume no variational
structure. If the coefficient of $u_{tt}$ does not vanish, we first
divide by it and impose our hypotheses on the resulting equation.
The law $\AN=3p^2$, $\BN=\FN=0$ gives the local stress term
$\partial_x(u_x^3)$. Taking $\AN=\lambda p$ and $\BN=\FN=0$
recovers the motivating equation.

\subsection{The two frequency shifts}
Write $\TT=\RR/(2\pi\ZZ)$ and extend the displacement oddly in space.
Fix a set $S=\{j_1,\ldots,j_d\}$ of distinct positive integers, where
$d\ge1$. Put
\[
 p_j=\pi j,\qquad \lambda_j=\sqrt{p_j^2+\mu}\quad(j>0),\qquad
 P_i=p_{j_i},\qquad \alpha_i=\lambda_{j_i}.
\]
For $b$ in a compact box $\cB=\prod_{i=1}^d[b_i^-,b_i^+]\subset(0,\infty)^d$
of positive volume, define
\begin{equation}\label{eq:u0}
 a_i=\sqrt{b_i},\qquad
 U_0(\theta,x;b)=\sum_{i=1}^d a_i\cos\theta_i\sin(P_i x).
\end{equation}
Set $\rho=\eps^2$ and $D_\omega=\omega\cdot\partial_\theta$.
For the ansatz $u(t,x)=\eps U(\omega t,x)$, we first treat the
displacement, strain and velocity as independent functions
$Z=(U,P,V_0)$ on $\TT^d\times\mathbb S$. We define the nonlinear
term on such triples and then set $P=U_x$ and $V_0=D_\omega U$
to obtain the profile equation.
\begin{align}
 \Nz_\eps[Z]&=\AN(x,\eps Z)P_x+\BN(x,\eps Z)(V_0)_x
                                +\eps^{-1}\FN(x,\eps Z),\label{eq:Nonlin}\\
 F(U,\omega)&=D_\omega^2U-U_{xx}+\mu U+
            \Nz_\eps[U,U_x,D_\omega U]=0 .\label{eq:profile}
\end{align}
The quotient in \eqref{eq:Nonlin} extends smoothly to $\eps=0$.
With $\AN_j,\BN_j,\FN_j$ denoting the homogeneous Taylor polynomials
of degree $j$ in $z$ (including the factorials), we have
\[
 \Nz_\eps=\eps N_2+\eps^2 N_3+O(\eps^3),\qquad
 N_j[Z]=\AN_{j-1}(x,Z)P_x+\BN_{j-1}(x,Z)(V_0)_x+\FN_j(x,Z).
\]
In particular, Taylor's formula gives
\[
 \eps^{-1}\FN(x,\eps Z)=
 \eps\int_0^1 (1-t)D_z^2\FN(x,t\eps Z)[Z,Z]\,\dd t .
\]
This representation is useful when comparing two parameter
families. We henceforth suppress $x$ in the arguments of the
coefficients. Let $\av{\cdot}$ denote normalized integration over $\TT^d\times\mathbb S$ and put
$[f]_i=4\av{f\cos\theta_i\sin(P_i x)}$. Define
$Z^{[l]}=(U_l,\partial_x U_l,D_\alpha U_l)$ for $l=0,1$, where
\begin{equation}\label{eq:u1}
 \mathcal L_\alpha U_1=-N_2[\Za],\qquad
 \mathcal L_\alpha=D_\alpha^2-\partial_{xx}+\mu .
\end{equation}
Here $U_1$ is odd in space and supported in the angle labels
$\pm e_i\pm e_j$, including zero, with $e_i$ the coordinate vectors.

The positive speed used in the proof is
\begin{equation}\label{eq:speedfunction}
 c_\eps[Z]=\sqrt{1-\AN(\eps Z)+\BN(\eps Z)^2/4}-\BN(\eps Z)/2 .
\end{equation}
Write $c_\eps[\Za+\eps\Zb]=1+\eps c_1+\eps^2c_2+O(\eps^3)$.
Explicitly,
\begin{align*}
 c_1&=-\tfrac12(\AN_1+\BN_1)(\Za),\\
 c_2&=-\tfrac12\big((\AN_2+\BN_2)(\Za)+(\AN_1+\BN_1)(\Zb)\big)
              +\tfrac18(\BN_1^2-\AN_1^2)(\Za).
\end{align*}
Solve the zero-mean transport equation
\begin{equation}\label{eq:b1}
 (D_\alpha-\partial_x)\beta_1=c_1,\qquad \av{\beta_1}=0 .
\end{equation}
The divisor bounds of Lemma~\ref{lem:base} suffice to solve
\eqref{eq:u1} and \eqref{eq:b1}. For a nonzero quadratic angle
label $\ell$, the
two factors $\alpha\cdot\ell\pm\lambda_n$ are bounded away from
zero by \eqref{eq:base-mel} with a radial endpoint if $n\notin S$,
$n>0$. For $n=j_i$ use \eqref{eq:base-tran} at $\ell\pm e_i$
with $k=0$, since quadratic labels have even coordinate sum. At
$\ell=0$ use $\lambda_n^2>0$. In \eqref{eq:b1} the right side has
only the labels $\pm e_i$, so \eqref{eq:base-tran} applies directly.
There are only finitely many angle labels and the spatial Fourier
coefficients decay faster than any power. We obtain smooth functions
on the full box, with $U_1$ even in $\theta$, $[U_1]_i=0$ and
$\beta_1$ odd under simultaneous reversal of $\theta,x$.

For a Banach space $X$ and a subset $\Omega\subset\cB$, the notation
$O_{\Lip(X)}(\xi)$ bounds both the supremum in $X$ and the Lipschitz
seminorm in $b$ on $\Omega$ by $C\xi$. We omit $X$ for scalar or
finite-dimensional quantities.

The normal frequency of a large signed spatial mode $j$ has
leading term $m\pi j$, where $m$ is the effective propagation speed
determined along with the profile. Dividing the small divisors by
$m$ makes the leading term of each normal frequency difference
independent of $b$. The relevant frequency map is therefore
$b\mapsto\omega/m$. Define the matrix $\Mt$, the column $\st$
and the normalized twist matrix $W$ by
\begin{equation}\label{eq:twistdef}
 \begin{aligned}
 (\Mt b)_i&=a_i^{-1}[N_3[\Za]+DN_2[\Za]\Zb]_i,\\
 \st^\tr b&=\av{c_2+c_1\partial_x\beta_1},\\
 W&=\tfrac12\diag(\alpha_i^{-1})\Mt-\alpha\st^\tr .
 \end{aligned}
\end{equation}
The differential $DN_2$ acts on all three components and also
on the terms containing their spatial derivatives. Each factor $a_j$ carries an
angle label $\pm e_j$. Both inversions preserve the labels. Thus a
cubic term contributing to $[\,\cdot\,]_i$ contains $a_i a_j^2$ for
some $j$, including $j=i$. A quadratic term contributing to a mean
contains $a_j^2$. This proves linearity in $b$ even for
space-dependent coefficients. The two terms in the speed shift
account for the direct change in speed and the change in spatial
coordinate. More precisely, Lemma~\ref{lem:twist} will give
\[
 m=1+\rho\st^\tr b+O_{\Lip}(\eps^3),\qquad
 \omega/m=\alpha+\rho Wb+O_{\Lip}(\eps^3).
\]
The estimates hold on the entire current parameter set at the
beginning of every step $n\ge1$, before we test the divisors for
that step. The initial values are $m=1$ and $\omega=\alpha$.

\subsection{Main theorem and examples}
\begin{theorem}\label{thm:main}
There is a set $\mathfrak M\subset(0,\infty)$ of full Lebesgue
measure that contains every positive algebraic number and has the
following property. Fix $\mu\in\mathfrak M$, a nonempty finite mode set $S$,
a box $\cB$ as above and an integer $r_*\ge3$.
Assume that the coefficients satisfy the hypotheses of
\eqref{eq:main}--\eqref{eq:sym} and that
\begin{equation}\label{eq:twistcondition}
                         \det W\ne0 .
\end{equation}
Then there exist constants $\eps_0,C,\eta>0$ such that, for each
$0<\eps<\eps_0$, there is a compact set
$\cB_{\eps,\mu}\subset\cB$ with
\begin{equation}\label{eq:measuremain}
 \frac{\meas(\cB\setminus\cB_{\eps,\mu})}{\meas(\cB)}
      \le C\eps^\eta.
\end{equation}
On $\cB_{\eps,\mu}$ there is a Lipschitz family of solutions
$(U,\omega)$ of \eqref{eq:profile}, with $U\in C^{r_*}(\TT^d\times\mathbb S)$
real and $\omega\in(0,\infty)^d$ Diophantine. These solutions satisfy
\begin{align}
 U(-\theta,x)&=U(\theta,x),\qquad U(\theta,-x)=-U(\theta,x),
 \label{eq:parity}\\
 U&=U_0+\eps U_1+O_{\Lip(C^{r_*})}(\eps^2),\label{eq:profilemain}\\
 \omega_i&=\alpha_i+\frac{\eps^2}{2\alpha_i}(\Mt b)_i+
                     O_{\Lip}(\eps^3),\qquad 1\le i\le d.\label{eq:freq}
\end{align}
In particular $u(t,x)=\eps U(\omega t+\theta^0,x)$ solves
\eqref{eq:main} for every initial phase $\theta^0$.
The map
$\theta\mapsto\eps(U(\theta,\cdot),D_\omega U(\theta,\cdot))$
embeds $\TT^d$ into $H^1_0(0,1)\times L^2(0,1)$.
\end{theorem}

Here the Diophantine bound is $|\omega\cdot\ell|\ge
c(1+|\ell|_1)^{-\tau_{\mathrm D}}$ for every $0\ne\ell\in\ZZ^d$,
with $c,\tau_{\mathrm D}>0$ independent of $b$ and $\eps$.
The coordinates $b_i$ are the squared amplitudes in the leading
profile $U_0$. The fundamental coefficients of $U$ may differ from
$a_i$ by $O(\eps^2)$. They all remain nonzero, so for $d>1$ the
motion has $d$ independent frequencies. For $d=1$ it is periodic.

The mass set is independent of the coefficients. Proposition~\ref{prop:algebraic}
treats prescribed masses by a separate arithmetic argument. For a particular
$S$ it suffices to check the two bounds of Lemma~\ref{lem:base}
(with any fixed admissible exponent) and
\eqref{eq:twistcondition}. Constants may depend on all fixed data.
If $\AN,\BN$ are even in $z$ and $\FN$ is odd in $z$,
then $U_1=0$ and the remainder in \eqref{eq:freq} is
$O_{\Lip}(\eps^4)$. This refinement follows from the same projection
in Section~\ref{sec:measure}.

\begin{corollary}\label{cor:laws}
On the unit interval there is a set of positive masses of full
Lebesgue measure containing all positive algebraic numbers, including
$\mu=1$, with the following property. For every mass in this set
and every nonempty finite $S$, the conclusions of
Theorem~\ref{thm:main} hold for each of the nonlinearities
\[
 \lambda u_xu_{xx},\qquad \lambda u_xu_tu_{tx},\qquad
 \lambda u^2u_{xx},\qquad \partial_x(u_x^3)
 \qquad (\lambda\ne0).
\]
For the mixed derivative law one may replace $\lambda$ by a smooth
even two-periodic function $h(x)$ such that either $h$ or $-h$
satisfies \eqref{eq:spatial}. The same conclusion holds for the
massive Born--Infeld equation
\begin{equation}\label{eq:BI}
 \partial_t\left(\frac{u_t}{\sqrt{1+u_x^2-u_t^2}}\right)
 -\partial_x\left(\frac{u_x}{\sqrt{1+u_x^2-u_t^2}}\right)+\mu u=0 .
\end{equation}
\end{corollary}
Section~\ref{sec:laws} proves the corollary and gives a
one-parameter test of the twist condition. The mass set in the
corollary is common to all finite mode sets. The smallness threshold
for $\eps$ may depend on $S$ and on the coefficients. In the first
example the entire twist comes from the second-order effect of a
quadratic nonlinearity.

\subsection{Relation to earlier work}

\emph{Derivative waves and quasilinear waves.}
Kuksin \cite{Kuk}, Wayne \cite{Way} and P\"oschel \cite{Pos}
developed KAM methods for Hamiltonian partial differential equations.
Craig and Wayne \cite{CW} and Bourgain \cite{Bou} developed an
approach based on Newton iteration and estimates for the inverse
of the linearized operator. For the semilinear Dirichlet
equation with an odd analytic nonlinearity and a nonzero cubic
coefficient, P\"oschel's main theorem \cite{Pos} already covers all
positive masses for the multimode sets satisfying his condition~(4).
Berti and Biasco \cite{BBi} treated arbitrary choices of the excited
modes for almost every mass and constructed further families of tori
accumulating on elliptic tori.

Berti, Biasco and Procesi developed Hamiltonian and reversible KAM
theories for derivative wave equations \cite{BBPH,BBPR}. In the
reversible problem the nonlinear term has the form $g(x,u,u_x,u_t)$.
Their Theorem~1.1 in \cite{BBPR} gives analytic invariant tori and
linear stability in the spatially even subspace. They also asked
whether one can obtain a KAM theorem for quasilinear Klein--Gordon
equations \cite[p.~205, following (1.14)]{BBPQ}. The model in
that discussion, with a mass term added, is
$u_{tt}-(1+\sigma(u_x))u_{xx}+\mu u=0$. The choices
$\sigma(p)=-\lambda p$ and $\sigma(p)=-3p^2$ give two of the
Dirichlet examples in Corollary~\ref{cor:laws}.
Theorem~\ref{thm:main} answers the existence question for the
reversible class \eqref{eq:main}--\eqref{eq:sym} under
\eqref{eq:twistcondition}. It gives invariant tori of prescribed
finite regularity. We make no claim about their stability.

The main difficulty in passing from derivative wave equations to
\eqref{eq:main} is already visible in the principal part of the
linearization of \eqref{eq:profile},
\begin{equation}\label{eq:principal}
 D_\omega^2-(1-\AN)\partial_{xx}+\BN D_\omega\partial_x .
\end{equation}
Even a constant change of size $\eps$ in the spatial coefficient
changes the squared frequency of the $j$th mode by order $\eps j^2$.
The mixed derivative can also give the two characteristic speeds
different absolute values. Both effects must be accounted for in the
normal equations. In the massless case, Klainerman and Majda
\cite{KM} proved finite-time breakdown for classes of nonlinear
vibrating strings. In our argument the mass is essential already in
the linear divisor estimates. At $\mu=0$ the tangential frequencies
are integer multiples of $\pi$.

\smallskip
\noindent\emph{Nonlinear dynamics and linear reducibility.}
Delort \cite{Del} developed a quasilinear Birkhoff normal form method
for long-time existence on the circle. Feola and Giuliani \cite{FG} studied a class of quadratic
Hamiltonian nonlinearities that includes the stress
$\lambda u_xu_{xx}$, obtained from the density
$G(u,p)=-\lambda p^3/6$ by taking $G_u-\partial_xG_p$.
They identified the second-order correction to the temporal
frequencies and approximated the evolution of an open set of small
initial data by oscillatory motions over long finite times.
Here we select the initial data on invariant tori and obtain exact
quasi-periodic motions for all time. The construction also requires
the second-order correction to the propagation speed. For the
quadratic stress this correction contributes to the determinant
in \eqref{eq:twistcondition}. Section~\ref{sec:quad} verifies the resulting
condition for every finite mode set at the masses specified in
Corollary~\ref{cor:laws}.

For linear Klein--Gordon equations with prescribed quasi-periodic
coefficients, Berti, Feola, Procesi and Terracina \cite{BFPT}
proved reducibility for perturbations of the form
$a^{(2)}\partial_{xx}+a^{(1)}\partial_x+a^{(0)}$.
They straighten the two characteristic families by a quantitative
Egorov theorem. Chatzikaleas and Smulevici \cite{CS} constructed
quasi-periodic null coordinates that make the principal part
constant up to a conformal factor. In the autonomous problem
\eqref{eq:main}, the embedding determines the coefficients, including
the coefficient of $D_\omega\partial_x$. The embedding, the
frequencies and the normal directions change together at each step.

\smallskip
\noindent\emph{Other quasilinear KAM problems.}
We use a moving frame along an approximate torus, following the
Nash--Moser approach of Berti and Bolle \cite{BB}. Baldi, Berti and
Montalto \cite{BBM} treated autonomous quasilinear perturbations of
KdV. Feola, Giuliani and Procesi \cite{FGPlin,FGP} developed a
reducibility theory and constructed KAM tori for the weakly dispersive
Degasperis--Procesi equation. We use their idea of imposing two distinct nonresonance thresholds
to count pairs of normal modes in Section~\ref{sec:measure}.

For Kirchhoff equations, Montalto \cite{Mon} treated the forced
one-dimensional problem with periodic boundary conditions. Chen
and Geng \cite{CG,CGD} studied the higher-dimensional equation and
the forced Dirichlet problem, and Cui and Geng \cite{CuG} treated
higher-dimensional reversible perturbations. The Kirchhoff
coefficient depends on a spatial integral and is constant in space.
In \eqref{eq:principal} the principal coefficients depend pointwise
on the evolving solution and its first derivatives.

The Born--Infeld example also has a massless counterpart.
Manojlovic, Perlick and Potting \cite{MPP} constructed time-periodic
Dirichlet standing waves for the scalar massless equation.
Yan and Zhang \cite{YZ} studied quasi-periodic motion for a system
of relativistic strings of Born--Infeld type. Equation~\eqref{eq:BI}
contains the restoring force $\mu u$. For each choice of finitely many Dirichlet modes, we construct
small standing waves with one independent frequency per mode.

\smallskip
\noindent\emph{The role of arithmetic.}
Feola and Massetti \cite{FM} obtained a Diophantine condition on
the infinite Klein--Gordon frequency vector for a positive-measure
set of masses. Our conditions involve a fixed finite set of
tangential frequencies and at most two other frequencies. This bound on the number of distinct square roots allows us to
work with polynomials of fixed degree. On the unit interval the
spectral parameter after rescaling is $\mu/\pi^2$, so Mahler's
transcendence measure for $\pi$ \cite{Nest} yields quantitative
bounds for a prescribed positive algebraic mass. The constants need not
be uniform in the modes or the mass.

\subsection{Outline of the proof}

Section~\ref{sec:base} establishes two families of small-divisor
bounds at zero amplitude. In Section~\ref{sec:frame} we encode
strain and velocity in a single real function on the doubled
interval. Spatial reflection $Rf(x)=f(-x)$ exchanges the two
characteristic directions. Diagonalizing the principal symbol
leaves a coupling of order zero involving $R$. A change of spatial
variable would move the reflected diagonal $x=-z$ with the angles.
Angular differentiation could then produce a singular measure.

We therefore remove this coupling before changing the spatial
variable. In Section~\ref{sec:kernel} we construct a transformation
$I+HR$ by prescribing the jump of the kernel of $H$ across $x=z$.
The jump cancels the reflected multiplication operator. We solve
the remaining kernel equation in a neighborhood of the diagonal.
The error vanishes there and has a globally regular kernel, which
remains regular after reflection of its input.

In Sections~\ref{sec:normal} and~\ref{sec:steps} we straighten the
transport operator, remove a scalar potential and compress the
transformations to the complement of the excited spatial modes.
The normal space also contains one radial direction for each
excited mode. We keep the first-order differential error in the
conjugacy separate from the matrix of order $-1$. In the new
defect this error acts on a correction whose derivatives we can
estimate. Section~\ref{sec:loss} gives two bounds for each
correction. A fixed loss of derivatives controls the low norms in
terms of the defect. A second bound controls the Fourier tail in
terms of the bandwidth of the current data. Three increasing
cutoffs in Section~\ref{sec:iteration} allow us to recompute the
coefficients twice during each step.

The difference in orders between the change in the principal
coefficients and the frequency shift is crucial in preparing the
iteration. In Lemma~\ref{lem:prep} we average the kernel equation
itself, retaining the two integral products with the unperturbed
Klein--Gordon kernel. The resulting equation for the mean has a
fixed bounded inverse. We show that the average of the entire
complementary block of the normal defect is $O(\eps^2)$.
A preliminary conjugation then makes all four defects $O(\eps^2)$
while leaving the linear frequencies unchanged.
Section~\ref{sec:measure} establishes the twist on each current
parameter set before the next exclusion. We pass to the limit in
Section~\ref{sec:limit} and evaluate the twist for specific
equations in Section~\ref{sec:laws}.

\subsection{Guide to the notation}
We write $\cW=(K,\omega,\beta,h_0,m,G,r)$ for the unknowns.
The iteration solves four equations in the order indicated below.
The last three rows describe the linearization along the current torus.
The two scalar equations are corrected together.
\begin{center}
\begin{tabular}{@{}lll@{}}
\toprule
Unknowns & Defect & Purpose\\
\midrule
$K,\omega$ & $E$ in \eqref{eq:errors} & Invariance in first-order coordinates\\
$\beta,m$ & $e_1$ in \eqref{eq:defects} & Constant principal speed\\
$h_0$ & $e_0$ in \eqref{eq:defects} & Removal of the local potential\\
$G,r$ & $\cP$ in \eqref{eq:P} & Diagonal normal dynamics\\
\bottomrule
\end{tabular}
\end{center}
The mass $\mu$ is fixed. The scalar $m$ varies with the torus.
We use $K$ for the embedding and $H$ for the integral kernel in
Section~\ref{sec:kernel}. The transformation $T_0$ diagonalizes the
linear equation at the origin, $T_h$ removes the singular reflected
coupling, and $T=I+G$ conjugates the remaining normal matrix. Of
these three transformations, only $T$ requires a small-divisor
iteration.

\section{The choice of the mass}\label{sec:base}

We establish the small-divisor bounds in two ways. Transversality
gives them for almost every mass. A separate argument using
polynomial heights covers prescribed masses, including $\mu=1$.
Both arguments use only the linear spectrum. We can therefore fix
the mass before constructing the torus.

\subsection{A full-measure set of masses}
We introduce the indices and frequencies of the normal equations.
For each spatial Fourier index $n\in\ZZ$, set
\[
 \nu_n^0=\sgn(n)\sqrt{\pi^2 n^2+\mu}\quad(n\ne0),\qquad \nu_0^0=0 .
\]
Thus $\nu_{j_a}^0=\alpha_a$ for $1\le a\le d$. The normal coordinates
used below consist of $d$ radial coordinates and the spatial modes
outside the excited pairs. Their labels are
\[
 \mathcal J=\ZZ\setminus\big(\{0\}\cup S\cup(-S)\big),\qquad
 \mathcal A=\{0_1,\ldots,0_d\}\sqcup\mathcal J .
\]
Write $n_i=0$ on the radial labels and $n_i=i$ on $\mathcal J$.
For $i\in\mathcal A$ we use $\nu_i^0=\nu_{n_i}^0$ and set
$r_i^0=\nu_i^0-\pi n_i$. In particular each radial frequency is zero.
For $n_i\ne0$ we have
\begin{equation}\label{eq:base-tail}
 r_i^0=\frac{\sgn(n_i)\mu}{\sqrt{\pi^2 n_i^2+\mu}+\pi|n_i|},
 \qquad
 |r_i^0|\le \frac{C_{\mu_+}}{1+|n_i|}.
\end{equation}
The bound is uniform for $0\le\mu\le\mu_+<\infty$ and also holds on the
radial block. Throughout, $L=1+|\ell|_1$ for $\ell\in\ZZ^d$.

\begin{lemma}\label{lem:base}
There is a set $\mathfrak M_0\subset(0,\infty)$ of full Lebesgue measure
with the following property. For each $\mu\in\mathfrak M_0$ and each
nonempty finite $S\subset\mathbb N$ there are $0<\gamma_*<1$ and an
integer $\tau_*>d$ such that, for every $\ell\in\ZZ^d\setminus\{0\}$,
\begin{align}
 |\alpha\cdot\ell-\pi k| &\ge \gamma_* L^{-\tau_*}
      &&(k\in\ZZ),\label{eq:base-tran}\\
 |\alpha\cdot\ell-\nu_i^0+\nu_j^0| &\ge \gamma_* L^{-\tau_*}
      &&(i,j\in\mathcal A).\label{eq:base-mel}
\end{align}
We may choose $\tau_*$ to depend only on $d$, whereas $\gamma_*$ may
depend on $\mu$ and $S$. For $\ell=0$ the nonzero gaps satisfy
$|\pi k|\ge\pi$ for $k\ne0$ and
$|\nu_i^0-\nu_j^0|\ge c_\mu|n_i-n_j|$ for $n_i\ne n_j$,
where $c_\mu>0$.
\end{lemma}

\begin{proof}
Fix $S$ and allow $\mu$ to vary in $[0,\mu_+]$ with $\mu_+>0$ finite.
Constants in this proof may depend on $S$ and $\mu_+$.
The gap bound for indices of the same sign follows from
$\partial_x\sqrt{\pi^2x^2+\mu}\ge\pi^2/\sqrt{\pi^2+\mu_+}$ for $x\ge1$.
If the indices have opposite signs, or if one is zero, the gap is
at least $\pi|n_i-n_j|$.

For $\ell\ne0$, let $f_{\ell k}$ and $g_{\ell ij}$ denote the
expressions inside the absolute values in \eqref{eq:base-tran}
and \eqref{eq:base-mel}, respectively. Since $|\alpha\cdot\ell|\le C L$,
\eqref{eq:base-tail} shows that $|f_{\ell k}|\le1$ requires
$|k|\le C' L$ and $|g_{\ell ij}|\le1$ requires $|n_i-n_j|\le C' L$.
We restrict attention to these ranges.

\smallskip
\noindent\emph{Uniform transversality.}
Set $q_*=d+2$. For either choice $F=f_{\ell k}$ or $F=g_{\ell ij}$
we claim that
\begin{equation}\label{eq:base-der}
 \max_{1\le h\le q_*}|\partial_\mu^h(F/L)|\ge c>0
 \quad\text{at every }\mu\in[0,\mu_+].
\end{equation}
For the tangential combination put $x_a=P_a^2+\mu$.
The matrix of derivatives of orders $1,\ldots,d$ has entries
\[
 \partial_\mu^h\alpha_a
 =c_h x_a^{-1/2}(x_a^{-1})^{h-1},\qquad
 c_h=\prod_{s=0}^{h-1}(1/2-s).
\]
Removing nonzero row and column factors gives the Vandermonde
matrix at the distinct nodes $x_a^{-1}$. Both matrices have smallest
singular values bounded away from zero on the compact mass interval.
Since $|\ell|_1/L\ge1/2$, this proves
\eqref{eq:base-der} for $f_{\ell k}$.

For $1\le h\le q_*+1$ the same derivative formula gives
$|\partial_\mu^h\nu_i^0|\le C_h(1+|n_i|)^{1-2h}$, also valid for radial
indices. For large $L$ the contribution of the two normal frequencies
to the derivative vector of $g_{\ell ij}/L$ is therefore uniformly small.
For bounded $L$ the same conclusion holds if both spatial indices have
large absolute value. The remaining choices form a finite list, since
one index and the difference of the two indices are bounded. In each
case combine repeated square roots, discarding zero coefficients.
A tangential coefficient survives because $\ell\ne0$ and no normal
label has absolute index in $S$. If there are $m$ distinct roots left,
then $1\le m\le d+2$. Applying the preceding Vandermonde argument with
orders $1,\ldots,m$ and taking the minimum over the finite list proves
\eqref{eq:base-der}.

\smallskip
\noindent\emph{A sublevel estimate.}
The derivatives of $F/L$ of orders $1,\ldots,q_*+1$ are uniformly
bounded. We can therefore partition $[0,\mu_+]$ into at most $C$
intervals so that on each interval some derivative of order
$1\le h\le q_*$ has magnitude at least $c/2$ throughout. Indeed,
choose $h$ at the midpoint using \eqref{eq:base-der} and apply the
bound on the next derivative.
If $h+1$ points $t_0<\cdots<t_h$ in this interval are pairwise at
distance at least $a$ and satisfy $|F(t_j)|<w$, the divided difference
formula and the mean value theorem give
\[
 \frac{c}{2h!}
 \le \left|\sum_{j=0}^{h}
    \frac{F(t_j)/L}{\prod_{m\ne j}(t_j-t_m)}\right|
 \le \frac{(h+1)w}{L a^h}.
\]
With $a=C'(w/L)^{1/h}$ and $C'$ sufficiently large this is
impossible. A maximal $a$-separated subset thus contains at most $h$
points, and the intervals of radius $a$ about them cover the sublevel
set in that interval. Summing over the subdivision yields
\begin{equation}\label{eq:base-sublevel}
 \big|\{\mu\in[0,\mu_+]\colon |F(\mu)|<w\}\big|
 \le C(w/L)^{1/q_*},\qquad 0<w\le1 .
\end{equation}

\smallskip
\noindent\emph{Counting pairs and summing.}
Choose integers $B_*>q_*(d+1)$ and $T_*>q_*(d+B_*+2)$.
For $0<\zeta<1/4$ first remove the union, over all
$\ell\ne0$ and $k\in\ZZ$, of the sets where
$|f_{\ell k}|<\zeta L^{-B_*}$.
There are at most $C L$ relevant $k$ for each $\ell$.
On what remains, if $\min(|n_i|,|n_j|)>C\zeta^{-1}L^{B_*}$ with
$C$ large enough, then \eqref{eq:base-tail} gives
\[
 |g_{\ell ij}|\ge |f_{\ell,n_i-n_j}|-|r_i^0|-|r_j^0|
 \ge \tfrac12\zeta L^{-B_*}\ge \zeta^{2q_*}L^{-T_*}.
\]
For the second exclusion, at threshold $\zeta^{2q_*}L^{-T_*}$,
it therefore suffices to count pairs with at least one index of
magnitude at most $C\zeta^{-1}L^{B_*}$. Choose this index and the
signed difference $n_i-n_j$. The other index is then determined up
to the multiplicity $d$ at zero. This gives at most
$C\zeta^{-1}L^{B_*+1}$ ordered pairs.

There are at most $C_dL^{d-1}$ vectors in the shell
$1+|\ell|_1=L$. By \eqref{eq:base-sublevel} the total measure removed
is bounded by
\begin{align*}
 &C\sum_{L\ge2}L^{d-1}
 \left[L(\zeta L^{-B_*-1})^{1/q_*}
   +\zeta^{-1}L^{B_*+1}
       (\zeta^{2q_*}L^{-T_*-1})^{1/q_*}\right] \\
 &\hspace{15mm}\le C\big(\zeta^{1/q_*}+\zeta\big).
\end{align*}
The two powers of $L$ in the sum are $d-(B_*+1)/q_*$ and
$d+B_*-(T_*+1)/q_*$, both strictly less than $-1$.
Take the union of the retained sets along a sequence $\zeta\downarrow0$.
The measure estimate shows that this union has full measure in
$[0,\mu_+]$. For each mass in the union, a single value of $\zeta$
in the sequence gives both bounds with $\gamma_*=\zeta^{2q_*}$
and $\tau_*=T_*$.

For each positive integer $N$ and each nonempty finite $S$, let
$E_{N,S}\subset[0,N]$ be the null exceptional set just obtained with
$\mu_+=N$. Then
\[
 \mathfrak M_0=(0,\infty)\setminus\bigcup_{N,S} E_{N,S}
\]
has full measure by countability. The exponents depend only on $d$.
\end{proof}

\subsection{Prescribed masses on the unit interval}\label{sec:prescribed}

The preceding argument does not decide whether a given mass, such
as $\mu=1$, satisfies the required bounds. On the unit interval the
factor $\pi$ in the Dirichlet frequencies permits a more explicit
criterion. Let $\mathfrak H$ be the set of positive numbers $y$
such that for every integer $D\ge1$ there exist $c_D,\kappa_D>0$
with
\begin{equation}\label{eq:height}
 |P(y)|\ge c_D H(P)^{-\kappa_D}
 \qquad (0\ne P\in\ZZ[X],\quad \deg P\le D).
\end{equation}
Here $H(P)=\max_l|P_l|$ for $P(X)=\sum_l P_l X^l$.
Every element of $\mathfrak H$ is transcendental. We need the
quantitative bound \eqref{eq:height} because the height can grow
with the Fourier indices even at fixed degree.

\begin{proposition}\label{prop:algebraic}
If $y=\mu/\pi^2\in\mathfrak H$, then both estimates of
Lemma~\ref{lem:base} hold for every nonempty finite $S$, with
exponents that may depend on $y$ and $d$. In particular, the
estimates hold for every positive algebraic $\mu$.
\end{proposition}
\begin{proof}
\emph{Transfer of the height estimate.}
By Mahler's transcendence measure for $\pi$
\cite[Theorem~6, p.~132]{Nest}, for each $N\ge1$ there are
$C_N,K_N>0$ such that
\[
 |R(\pi)|\ge C_N H(R)^{-K_N}
 \qquad(0\ne R\in\ZZ[T],\quad \deg R\le N).
\]
Suppose first that $\mu>0$ is algebraic. Put $E_\mu=\mathbb Q(\mu)$,
$h=[E_\mu:\mathbb Q]$, and choose an integer $a>0$ such that
$a\mu$ is an algebraic integer. Given $P$ as in \eqref{eq:height}, let
\[
 Q(T)=a^D T^{2D}P(\mu/T^2)
     =\sum_{l=0}^D P_l a^{D-l}(a\mu)^l T^{2D-2l},\qquad
 R(T)=\prod_{\sigma:E_\mu\hookrightarrow\mathbb C}\sigma Q(T),
\]
where $\sigma$ acts only on the coefficients. Each conjugate
polynomial is nonzero, since the displayed powers of $T$ are
distinct and $\sigma(\mu)\ne0$. The Galois group of the normal
closure permutes the factors. The coefficients of $R$ are therefore
rational algebraic integers. In particular $0\ne R\in\ZZ[T]$,
$\deg R\le 2Dh$ and $H(R)\le C_{\mu,D} H(P)^h$.
At $T=\pi$ each of the $h-1$ factors other than $Q$ has modulus at
most $C_{\mu,D}H(P)$. It follows that
\[
 a^D\pi^{2D}|P(\mu/\pi^2)|=|Q(\pi)|
 \ge c_{\mu,D}H(P)^{-hK_{2Dh}-(h-1)} .
\]
Thus $y=\mu/\pi^2$ belongs to $\mathfrak H$, with
$\kappa_D=hK_{2Dh}+h-1$.

\smallskip
\noindent\emph{Eliminating the square roots.}
Take any $y\in\mathfrak H$. Divide either divisor in
Lemma~\ref{lem:base} by $\pi$, combine terms whose spatial indices
have the same absolute value and discard zero coefficients. This gives
\[
 F(y)=-k+\sum_{a=1}^m c_a\sqrt{q_a^2+y},\qquad
 1\le m\le d+2,\qquad c_a\in\ZZ\setminus\{0\},
\]
with distinct positive integers $q_a$. In the second test $k=0$.
Since $\ell\ne0$ and the normal labels avoid $\pm S$, at least
one tangential coefficient survives. Set
$B=2+|k|+\sum_a(|c_a|+q_a)$. We claim that
\begin{equation}\label{eq:heightmult}
                        |F(y)|\ge c_{y,d} B^{-C_{y,d}} .
\end{equation}
Let $N=2^m$ and form the product of the $N$ signed factors
\[
 P(X)=\prod_{\sigma\in\{-1,1\}^m}
       \left(-k+\sum_{a=1}^m \sigma_a c_a\sqrt{q_a^2+X}\right).
\]
Regarded as a polynomial in formal radicals, this product is
invariant under each individual sign change. Only even powers of
each radical can occur. Substituting $q_a^2+X$ for the squares gives
an integer polynomial of degree at most $N/2$. In each term the integer
coefficients contribute at most $B^N$, and the product of at most
$N/2$ factors $q_a^2+X$ has coefficient sum at most
$(1+B^2)^{N/2}$. There are at most $(m+1)^N$ terms, so
$H(P)\le C_d B^{2N}$. The Vandermonde argument in
Lemma~\ref{lem:base}, with derivative orders $1,\ldots,m$, shows
that no signed factor vanishes identically on $X>0$. Analyticity
on that interval gives $P\ne0$.

Apply \eqref{eq:height} with $D=N/2$ and bound the remaining
$N-1$ factors at $y$ by $C_yB^2$ each. This proves
\eqref{eq:heightmult}, for instance with the exponent
\[
 C_{y,d}=\max_{1\le m\le d+2}
 \big\{2^{m+1}\kappa_{2^{m-1}}+2(2^m-1)\big\}.
\]

\smallskip
\noindent\emph{Uniformity along a spatial diagonal.}
For the transport bound we need only consider $|k|\le C_{\mu,S}L$.
In this range $B\le C_{\mu,S}L$, and \eqref{eq:heightmult} yields
the lower bound $\gamma_1 L^{-\tau_1}$ for the original divisor
with $\tau_1\ge\max(1,C_{y,d})$. For the second bound we may assume
$|n_i-n_j|\le C_{\mu,S}L$ by \eqref{eq:base-tail}. The individual
normal indices may still be arbitrarily large. If
\[
 \min(|n_i|,|n_j|)>C_\mu\gamma_1^{-1}L^{\tau_1},
\]
then for sufficiently large $C_\mu$ the sum $|r_i^0|+|r_j^0|$
is at most half the transport lower bound at $k=n_i-n_j$ by
\eqref{eq:base-tail}. Otherwise both indices have magnitude at most
$C_{\mu,S}L^{\tau_1+1}$ and we can apply \eqref{eq:heightmult} with
$B\le C_{\mu,S}L^{\tau_1+1}$. Thus both bounds hold for any integer
$\tau_*>\max\{d,\tau_1,C_{y,d}(\tau_1+1)\}$ and sufficiently small
$\gamma_*>0$.
\end{proof}

We henceforth take
$\mathfrak M=\mathfrak M_0\cup\{\pi^2 y:y\in\mathfrak H\}$.
The constants for the second set may depend on $y$. On an interval
of length $l$ the corresponding arithmetic parameter is
$\mu l^2/\pi^2$. For example, when $l=\pi$ and $\mu=1$, the
frequencies of modes $1$ and $7$ are $\sqrt2$ and $5\sqrt2$.
If both modes belong to $S$, the transport bound fails at $k=0$.
This resonance prevents us from starting the present iteration.
Other bifurcation mechanisms may still apply.

\section{First-order coordinates and the normal frame}\label{sec:frame}

Fix $\mu,S,\cB$ as in Theorem~\ref{thm:main}. Encoding the
displacement and velocity in one real function assigns a single
signed frequency to each nonzero spatial Fourier index. We use
these coordinates to split the linearized equation along an
approximate torus into its tangential and normal components.

We use normalized Fourier coefficients with basis
$\exp(\ii(\ell\cdot\theta+\pi jx))$. For real functions the coefficients
at opposite indices are complex conjugates. Write
\[
 Rf(\theta,x)=f(\theta,-x),\quad
 \cI f(\theta,x)=f(-\theta,-x),\qquad
 f_e=(f+Rf)/2,\quad f_o=(f-Rf)/2 .
\]
We take spatial means at fixed $\theta$. The symbol of
$\partial_x^{-1}$ is $(\ii\pi j)^{-1}$ for $j\ne0$ and zero for $j=0$.

\subsection{A signed spectrum}
Let $V_0$ be the scaled velocity. Both $U$ and $V_0$ are odd in
space. The correspondence $(U,V_0)\mapsto q=U_x+V_0$ is a bijection
onto real functions of zero spatial mean, with inverse
\[
 U=\partial_x^{-1}q_e,\qquad V_0=q_o.
\]
The evolution in these coordinates is
\begin{equation}\label{eq:q}
 q_t=\partial_xq-\mu\partial_x^{-1}q_e-
                 \Nz_\eps[\partial_x^{-1}q_e,q_e,q_o].
\end{equation}
Indeed, the nonlinear term is odd in space by \eqref{eq:sym}.
Taking the even part of \eqref{eq:q} gives $(q_e)_t=(q_o)_x$,
so $\partial_x(U_t-V_0)=0$. Since $U_t-V_0$ is odd, it vanishes.
The odd part of \eqref{eq:q} then gives the scaled wave equation.
Replacing $\partial_t$ by $D_\omega$ yields the invariance equation.

Let $k(D_x)$ denote the Fourier multiplier with real even entries
\[
 k_{\pm j}=-\frac{\lambda_j-p_j}{\lambda_j+p_j}\quad(j>0),
 \qquad k_0=0,\qquad T_0=I+k(D_x)R.
\]
In the ordered basis of modes $j,-j$ with $j>0$, the linear
part of the vector field in \eqref{eq:q} has matrix $\ii A_j$, where
\[
 A_j=\begin{pmatrix}p_j+h_j&h_j\\-h_j&-p_j-h_j\end{pmatrix},
 \qquad h_j=\mu/(2p_j).
\]
The identities $h_j(1+k_j)=\lambda_j-p_j$ and
$k_j(\lambda_j+p_j)=p_j-\lambda_j$ show that
$(1,k_j)^\tr$ and $(k_j,1)^\tr$ are eigenvectors of $A_j$ with
eigenvalues $\lambda_j$ and $-\lambda_j$, respectively. Since
$\sup_j|k_j|<1$ for fixed $\mu$ and $k(D_x)$ commutes with $R$,
\[
 T_0^{-1}=(I-k(D_x)R)(I-k(D_x)^2)^{-1}.
\]
Writing $q=T_0 w$ gives
\begin{equation}\label{eq:X}
 \dot w=X(w):=\ii\nu^0 w-T_0^{-1}\Nz_\eps[\Zs(w)].
\end{equation}
Here $\nu^0$ is the signed multiplier of Section~\ref{sec:base}, and
\[
 \Zs(w)=\big(\partial_x^{-1}(T_0w)_e,(T_0w)_e,(T_0w)_o\big).
\]
Both terms in $X$ have zero spatial mean. By \eqref{eq:sym} and
the commutation of $T_0$ with $R$, the nonlinear term is odd in
space. Replacing $w$ by $Rw$ reverses the sign of $V_0$ and leaves
the other two components of $\Zs(w)$ unchanged. The two sign
changes in $\BN(\eps\Zs(w))(V_0)_x$ cancel, and the remaining
nonlinear terms are even in $V_0$. Since the symbol of $\nu^0$
is odd, we obtain $X(Rw)=-RX(w)$.

We seek an embedding $K$ of zero spatial mean satisfying $\cI K=K$.
Write the defect and its linearization as
\begin{equation}\label{eq:errors}
 E=D_\omega K-X(K),\qquad \cL=D_\omega-X'(K).
\end{equation}
Then $\cI E=-E$ and $\cI\cL\cI=-\cL$. For
$U=\partial_x^{-1}(T_0K)_e$ and $V_0=(T_0K)_o$, taking the even
and odd parts of $T_0 E$ and eliminating $D_\omega V_0$ gives
\begin{equation}\label{eq:physicalerror}
 \begin{aligned}
 D_\omega U-V_0&=\partial_x^{-1}(T_0 E)_e,\\
 D_\omega V_0-U_{xx}+\mu U+\Nz_\eps[\Zs(K)]&=(T_0 E)_o,\\
 D_\omega^2 U-U_{xx}+\mu U+\Nz_\eps[\Zs(K)]&=(T_0 E)_o+
                          D_\omega\partial_x^{-1}(T_0 E)_e .
 \end{aligned}
\end{equation}
In particular, the last equation holds for every approximate embedding.
The nonlinear term must retain the velocity $V_0$ until $E=0$.
We use this distinction in Section~\ref{sec:measure}, where we
estimate the frequencies before reaching an invariant torus.
Since $(T_0K)_e$ is even in space and even under $\theta\mapsto-\theta$,
the reconstructed position satisfies \eqref{eq:parity}.

Put $d_i=a_i(P_i+\alpha_i)/2$ and define
\begin{equation}\label{eq:base}
 Z_i=d_i\cos(P_i x+\theta_i),\qquad K_0=\sum_i Z_i .
\end{equation}
The identities $d_i(1+k_{j_i})=a_iP_i$ and
$d_i(1-k_{j_i})=a_i\alpha_i$ recover $(U_0,D_\alpha U_0)$.
At $\eps=0$ we have $D_\alpha K_0=\ii\nu^0 K_0$.

\subsection{Tangential, radial and complementary coordinates}
Let $Q_S$ project onto $\pm S$ and $\Pi$ onto $\cJ$. The space
$Y=\RR^d\oplus\Pi L^2(\mathbb S)$ has labels $\cA$ after
complexification. For $\eta=(y,z)$ set
\[
 Z_r y=\sum_i Z_i y_i,\qquad Z\eta=Z_r y+z,\qquad
 J(h,\eta)=K_\theta h+Z\eta ,
\]
where $K_\theta$ has columns $\partial_{\theta_i}K$. In this frame
the tangent columns vary with $K$, whereas the radial columns remain
fixed at their values for $K_0$. At $K_0$ the two columns in the
$i$th excited mode are
$-d_i\sin(P_i x+\theta_i)$ and $d_i\cos(P_i x+\theta_i)$.
These columns are orthogonal, and $\min_i\inf_{\cB}d_i>0$.
Orthogonality of distinct modes gives a uniform bound on the inverse
of $J_L=Q_S(K_\theta,Z_r)$ at $K_0$. By continuity the bound persists,
up to a fixed factor, in a $C^1$ neighborhood of $K_0$. For any $f$
of zero spatial mean, projecting onto the two sets of modes gives
$J^{-1}f=(h,(y,z))$ with
\begin{equation}\label{eq:Jinv}
 (h,y)=J_L^{-1}Q_S f,\qquad z=\Pi f-\Pi K_\theta h .
\end{equation}
Thus each row of $J_L^{-1}Q_S$ is a finite linear combination
of Fourier projections at fixed $\theta$.

Define $C$ and $N$ by the block decomposition
$J^{-1}\cL Z=(C,N)^\tr$. Since $J^{-1}Z=(0,I)^\tr$, all angular
derivatives of the input $\eta$ occur in $N\eta$ as $D_\omega\eta$.
To compute the remaining terms, write $\cL=D_\omega+A_x$ with $A_x$
a spatial operator. Set $B_r=(D_\omega Z_r)+A_x Z_r$, where
$D_\omega$ acts on the columns of $Z_r$. Then
\begin{align}
 (C\eta,(N\eta)_r-D_\omega y)&=J_L^{-1}Q_S(B_r y+A_x z),\nonumber\\
 (N\eta)_z&=D_\omega z+\Pi A_x z+\Pi B_r y-\Pi K_\theta C\eta .
 \label{eq:normalrows}
\end{align}
To express $Q_S A_x$ in terms of regular rows, move the leftmost
fixed multiplier to the Fourier test mode by duality. Integration by
parts transfers each spatial derivative to the product of the test
mode and the corresponding coefficient. Moving the remaining fixed
multipliers and reflections onto this product gives regular rows
for $C$. In particular, $N-\diag(D_\omega,\Pi\cL\Pi)$ has finite
spatial rank at each angle.
At $(\eps,K,\omega)=(0,K_0,\alpha)$ we have $B_r=0$,
$Q_S A_x\Pi=0$, and consequently
$C=0$ and $N=D_\alpha-\ii\diag_{i\in\cA}\nu_i^0$.

Since $X$ has no explicit angle dependence, differentiating
\eqref{eq:errors} gives $\cL K_{\theta_i}=\partial_{\theta_i} E$.
The product rule now yields
\begin{equation}\label{eq:frame}
 \cL(K_\theta h+Z\eta)=
 K_\theta(D_\omega h+C\eta)+ZN\eta+E_\theta h .
\end{equation}
On $Y$ we use the involution
$\cI_Y(y,z)=(y(-\theta),z(-\theta,-x))$ and on tangent vectors
we use $h\mapsto-h(-\theta)$. The minus sign comes from
$\cI K_{\theta_i}=-K_{\theta_i}$. With these conventions $J$
intertwines the involutions. Since $\cL$ anticommutes with $\cI$,
$N$ anticommutes with $\cI_Y$ and
$(C\cI_Y\eta)(\theta)=(C\eta)(-\theta)$.
Thus $C$ sends an even normal correction to an even tangential
right-hand side.

\subsection{The full spatial operator and its two speeds}
We first work on the full spatial space $L^2(\mathbb S)$, including
the constant mode. We extend $\cL$ by \eqref{eq:X} with $\nu_0^0=0$.
The compression to $\Pi L^2(\mathbb S)$ will follow the reduction
of the principal part.

We call $H(\theta,x,z)$ a \emph{cut kernel} of class $C^s$ if its
pullback $H(\theta,z+t,z)$ on $0<t<2$ extends to a $C^s$ function
on $\TT^d\times\mathbb S\times[0,2]$. The two one-sided traces
may differ. We integrate against Lebesgue measure $\dd z$ on the
circle of length two, so the value on the diagonal is immaterial.

For example, $\partial_x^{-1}$ has kernel $1/2-t/2$, where
$t=x-z$ modulo two and $0<t<2$. Its distributional derivative is the
periodic point mass minus $1/2$. Successive mean-zero primitives give
the kernels of $\partial_x^{-l}$, continuous for $l\ge2$. To treat
the other fixed multipliers, expand $\sqrt{1+\mu/(\pi j)^2}$ and the
rational functions of this square root in $T_0^{\pm1}$ for large $|j|$.
The leading term of $\ii(\nu_j^0-\pi j)$ is
$-(\mu/2)(\ii\pi j)^{-1}$. The multipliers in $T_0^{\pm1}-I$ are of
order at most $-2$. For each $s$ we can expand far enough to leave
a remainder $O_s((1+|j|)^{-s-3})$. Its Fourier kernel is $C^s$ by
absolute convergence, and the finitely many low indices give smooth
kernels. Thus $\ii(\nu^0-\pi j)$ has a cut kernel, and
$T_0^{\pm1}-I$ are sums of continuous cut kernels with or without
$R$ on the right.

Write $(U,P_K,V_0)=\Zs(K)$ and abbreviate
\[
 \bar A=\AN(\eps\Zs(K)),\quad \bar B=\BN(\eps\Zs(K)),\quad
 \bar F=\eps^{-1}\FN(\eps\Zs(K)).
\]
For derivatives with respect to the scaled variables
$Z=(U,P,V_0)$, indexed by $U,P,V$, set
\[
 l_j=(\partial_{Z_j}\bar A)\partial_x P_K+
       (\partial_{Z_j}\bar B)\partial_x V_0+\partial_{Z_j}\bar F,
       \qquad j=U,P,V .
\]
The nonlinear part of $\cL$ is $T_0^{-1}\mathcal B_K T_0$, where
\begin{equation}\label{eq:jetlin}
 \mathcal B_K h=\bar A\partial_x h_e+\bar B\partial_x h_o+
         l_P h_e+l_V h_o+l_U\partial_x^{-1}h_e .
\end{equation}
In the extension to the constant mode, $P_K$ is the entire even
component of $T_0K$. Each term in
$T_0^{-1}\mathcal B_K T_0-\mathcal B_K$ contains a factor
$T_0^{\pm1}-I$. If the factor lies to the left of a spatial derivative,
integration by parts transfers that derivative to the continuous
kernel and the intervening coefficient. If it lies to the right,
the derivative acts directly on the continuous kernel. In both cases
continuity rules out a delta measure. The last term of \eqref{eq:jetlin}
already contains the cut kernel of $\partial_x^{-1}$. Moving all
reflections to the right yields operators of the form $P+QR$, where
$P,Q$ are cut kernels. Section~\ref{sec:kernel} justifies the kernel
products used in this expansion.

For a coefficient let $f^r(\theta,x)=f(\theta,-x)$. By \eqref{eq:sym},
$\bar A,l_V$ are even in $x$ and $\bar B,l_P$ are odd in $x$.
Using $R\partial_x=-\partial_xR$, the local part on $(h,Rh)^\tr$
is $D_\omega-\mathbb A\partial_x+\mathbb L$, where
\begin{equation}\label{eq:matA}
 \mathbb A=\tfrac12\begin{pmatrix}
 2-\bar A-\bar B&-\bar A+\bar B\\
 \bar A+\bar B&-2+\bar A-\bar B
 \end{pmatrix},\qquad
 \mathbb L=\tfrac12\begin{pmatrix}
 l_P+l_V& l_P-l_V\\
 -l_P-l_V&-l_P+l_V
 \end{pmatrix}.
\end{equation}
Set
\[
 c=c_\eps[\Zs(K)],\qquad g=\frac{1-c^r}{1+c^r},\qquad
 S_1=\begin{pmatrix}1&g\\ g^r&1\end{pmatrix}.
\]
For $K$ in a fixed bounded neighborhood of $K_0$ and $\eps$
sufficiently small, $1/2<c,c^r<2$ and $|g|<1/2$.
Taking the sum and difference of the two components of
$\mathbb A(1,g^r)^\tr=c(1,g^r)^\tr$ gives
\[
 1-g^r=c(1+g^r),\qquad
 (1-\bar A)(1+g^r)-\bar B(1-g^r)=c(1-g^r).
\]
These identities follow from $c^2+\bar Bc=1-\bar A$. Reflection
gives the other column, so $\mathbb A S_1=S_1\diag(c,-c^r)$.
On a scalar function this change of variables acts as $I+gR$,
with inverse $(I-gR)/(1-gg^r)$. The local potentials are given by
\begin{equation}\label{eq:ab}
 (a,b_{\rm r})=(1,0)S_1^{-1}
          \big(D_\omega S_1-\mathbb A\partial_x S_1+\mathbb L S_1\big).
\end{equation}
The derivatives in parentheses act only on $S_1$. Consequently
\begin{equation}\label{eq:Ld}
 (I+gR)^{-1}\cL(I+gR)=
 D_\omega-c\partial_x+a+P+(b_{\rm r}+Q)R .
\end{equation}
Here $P,Q$ are cut kernels. To fix a representation with the
required symmetry, observe that
$\Zs(K)(-\theta,-x)=(-U,P_K,V_0)(\theta,x)$. The two symmetries
in \eqref{eq:sym} imply that $\bar A,\bar B$ are even under $\cI$
and $l_P,l_V$ are odd. Thus $c,g$ are even and $a,b_{\rm r}$ are odd.
By \eqref{eq:Ld}, the sum $P+QR$ anticommutes with $\cI$.
Its representation by a pair of kernels need not be unique. We fix
the same expansion of the operator products for all parameter values,
move each reflection to the right, and replace each resulting kernel
$D$ by $(D-\cI D\cI)/2$. Since $R$ commutes with $\cI$, this
projection leaves $P+QR$ unchanged. All estimates and comparisons
of $P$ and $Q$ below refer to these fixed representatives.

At $\eps=0$ we have $P=P^0$, the fixed multiplier with symbol
$-\ii(\nu^0_j-\pi j)$, and $Q=0$. Every term of $P-P^0$ and $Q$
contains a small factor from \eqref{eq:jetlin} or $I+gR$.
Consequently these kernels and $a,b_{\rm r},c-1,g$ are
$O(\eps)$ in $C^j$ for $K$ bounded in $C^{j+1}$ at any fixed $j$.
The two characteristic speeds may differ in magnitude. The sum of
their absolute values, $c+c^r=2\sqrt{1-\bar A+\bar B^2/4}$,
determines the jump condition in Section~\ref{sec:kernel}.

\section{Eliminating the reflection by a local kernel equation}\label{sec:kernel}

A jump of the kernel of $Q$ across $x=z$ becomes a jump across
$x=-z$ in the kernel of $QR$. An angle-dependent spatial
diffeomorphism preserves the ordinary diagonal but can move the
reflected diagonal. Angular differentiation would then act on the
location of the jump. We therefore remove the singularity along
$x=-z$ before changing coordinates. The argument uses the sum of
the absolute values of the characteristic speeds and requires no
arithmetic condition on $\omega$.

In this section $A,B,L$ denote operators or coefficients of the
kernel equation. We write $A^r=RAR$, which reflects both spatial
arguments of a kernel. In particular $c^r(\theta,z)=c(\theta,-z)$.
We measure a cut kernel in $C^j$ on the closed strip with coordinates
$(\theta,z,t)$, $x=z+t$, $0\le t\le2$. Throughout the kernel
construction $t$ denotes the spatial difference. Integrals defining
the operators use Lebesgue measure $\dd z$.

\begin{lemma}[Removal of the reflected term]\label{lem:kernel}
Let
\[
 L=L_d+BR,\qquad L_d=D_\omega-c\partial_x+a+P,\qquad
 B=b_{\rm r}+Q .
\]
Suppose the data $\mathfrak d=(\omega,c,a,b_{\rm r},P,Q)$ are real,
$1/2\le c\le2$, and $P,Q$ are cut kernels. Under conjugation by
$\cI$, $c$ is even and $a,b_{\rm r},P,Q$ are odd.
Fix an integer $h_*\ge1$ and constants $C_j\ge1$. Assume for $M\ge1$ that
\begin{equation}\label{eq:kr-data}
 \|\mathfrak d\|_{C^j}+\|c\|_{C^{j+1}}\le C_j M^j,
 \qquad 0\le j\le h_*+5 .
\end{equation}
We equip tuples with the sum norm. There exists a constant
$\epsilon_{\rm r}>0$, independent of $M$, with the following
property. If $\|(b_{\rm r},Q)\|_{C^0}\le\epsilon_{\rm r}$, then
there is a real invertible operator $T_h=I+HR$ commuting with $\cI$
such that
\begin{equation}\label{eq:kr-conj}
 T_h^{-1}=I+U_h+V_hR,\qquad
 T_h^{-1}LT_h=L_d+W_h,\qquad \cI W_h\cI=-W_h.
\end{equation}
The conjugacy identity holds as an equality of operators
$C^m\to C^{m-1}$ for $1\le m\le h_*$. Both $T_h$ and $T_h^{-1}$
are bounded on spatial $L^2$ at each angle.
The four entries of $\mathfrak G(\mathfrak d)=(H,U_h,V_h,W_h)$ are
cut kernels. For $0\le j\le h_*$,
\begin{equation}\label{eq:kr-scale}
 \|\mathfrak G(\mathfrak d)\|_{C^j}\le C'_j M^j .
\end{equation}
Suppose that the data depend on a parameter in an arbitrary set and
that the sum of the Lipschitz seminorms corresponding to
\eqref{eq:kr-data} is bounded by $C_j M^{j+k}$ for some $k\ge0$.
Then, for $0\le j\le h_*$,
\begin{equation}\label{eq:kr-par}
 [\mathfrak G(\mathfrak d)]_{C^j}^{\Lip}\le C'_j M^{j+k+1}.
\end{equation}
For $0\le s\le h_*$ and two such families on the same parameter
set, bounded in the full $C^{s+5}$ Lipschitz norm, we also have
\begin{align}
 \|\mathfrak G(\mathfrak d)-\mathfrak G(\widetilde{\mathfrak d})\|_{C^s}^{\Lip}
 &\le C_s\|\mathfrak d-\widetilde{\mathfrak d}\|_{C^{s+5}}^{\Lip},
 \label{eq:kr-two}\\
 \|\mathfrak G(\mathfrak d)\|_{C^s}^{\Lip}
 &\le C_s\|(b_{\rm r},Q)\|_{C^{s+5}}^{\Lip}.
 \label{eq:kr-small}
\end{align}
The constants in \eqref{eq:kr-two} and \eqref{eq:kr-small} may
depend on the bound for the two families. Estimates
\eqref{eq:kr-scale}--\eqref{eq:kr-small} also hold with
$\mathfrak G$ replaced by the map $\mathfrak d\mapsto J_h(\mathfrak d)$
defined by \eqref{eq:kr-transport}. For $J_h$ we take the maximum
of the corresponding norms on the two closed half strips. The same
construction gives these estimates at every admissible scale.
\end{lemma}

\subsection{The operator identity and the jump across the diagonal}

We begin the proof of Lemma~\ref{lem:kernel} on smooth test
functions, taking kernel derivatives in the distributional sense.
For any cut kernel $H$, the identity $RA=A^rR$ gives
\[
 \begin{split}
 LT_h&=L_d+BH^r+(L_d H+B)R,\\
 T_h(L_d+BH^r)&=L_d+BH^r+(HL_d^r+HB^rH)R.
 \end{split}
\]
Consequently
\begin{equation}\label{eq:kr-riccati}
 LT_h=T_h(L_d+BH^r)+E_h R,\qquad
 E_h=B+L_dH-HL_d^r-HB^rH .
\end{equation}
For $C^1$ inputs this computation amounts to integration by parts
on each side of the cut, with both boundary terms retained. We want
the kernel of $E_h$ to be globally $C^{h_*}$ in the angles and both
spatial variables. We achieve this by imposing $E_h=0$ in a
neighborhood of $x=z$.

In this section only, write $Y=(\theta,z)$ and
$H^\sharp(Y,t)=H(\theta,z+t,z)$. Near the diagonal we use a signed
lift of $t$, identifying $t<0$ with $t+2$. Set
\[
 [H](Y)=H^\sharp(Y,0+)-H^\sharp(Y,2-),\qquad
 A(Y,t)=c(\theta,z+t)+c^r(\theta,z),\qquad A_0(Y)=A(Y,0).
\]
The angular commutator in $L_dH-HL_d^r$ differentiates only the kernel.
Since $L_d^r=D_\omega+c^r\partial_x+a^r+P^r$, integration by parts in
the input variable gives the spatial terms
\[
 -c(\theta,x)\partial_x H+
       \left.\partial_z\right|_x\big(c^r(\theta,z)H\big).
\]
Here $\partial_x=\partial_t$ and
$\partial_z|_x=\partial_z|_t-\partial_t$. The distributional derivative
in $t$ includes $[H]\delta_{t=0}$. Thus the entire singular part of $E_h$
supported on the diagonal is
\begin{equation}\label{eq:kr-jump}
 \big(b_{\rm r}(\theta,z)-A_0(Y)[H](Y)\big)\delta_{x=z}.
\end{equation}
In particular, the derivatives in the input and output variables
contribute with the same sign. The other kernel products in
\eqref{eq:kr-riccati} have bounded integrands and produce no further
delta measures.

Suppressing the superscript $\sharp$, we write the regular part of
$E_h$ off the diagonal as
\begin{equation}\label{eq:kr-reg}
 \begin{aligned}
 &\big(D_\omega+c^r(\theta,z)\partial_z-A\partial_t\big)H
                  +\Phi_{\mathfrak d}(H),\\
 &\Phi_{\mathfrak d}(H)=Q+
   \big(\partial_z c^r(\theta,z)+a(\theta,z+t)-a^r(\theta,z)\big)H
                  +PH-HP^r-HB^rH .
 \end{aligned}
\end{equation}
The derivative $\partial_z$ on the first line holds $t$ fixed, and
the last three products on the second line are operator products.

Let $\psi\in C^\infty_c((-1,1))$ be even and equal to one on
$[-1/3,1/3]$. For $0<\delta<1/2$ set $\psi_\delta(t)=\psi(t/\delta)$
in the signed lift and extend by zero. We seek $J_h$ on
$[-\delta,0]$ and $[0,\delta]$ with independent one-sided traces
at zero. Set $H=\psi_\delta J_h$ on these intervals and $H=0$
elsewhere. The equations for $J_h$ are
\begin{equation}\label{eq:kr-transport}
 \begin{split}
 (\partial_t+v\cdot\partial_Y)J_h&=A^{-1}\Phi_{\mathfrak d}(\psi_\delta J_h),
       \qquad v=-A^{-1}(\omega,c^r(\theta,z)),\\
 J_h(Y,0\pm)&=\pm b_{\rm r}(\theta,z)/(2A_0(Y)).
 \end{split}
\end{equation}
Since $A\ge1$, the initial hypersurface is noncharacteristic. The
two traces give $[H]=b_{\rm r}/A_0$ and cancel \eqref{eq:kr-jump}.
Once \eqref{eq:kr-transport} holds, substituting $H=\psi_\delta J_h$
in \eqref{eq:kr-reg} gives the global identity
\begin{equation}\label{eq:kr-resid}
 E_h=(1-\psi_\delta)\Phi_{\mathfrak d}(H)
             -\delta^{-1} A\psi'(t/\delta)J_h .
\end{equation}
We extend the second term by zero outside the two intervals. Both
terms vanish for $|t|<\delta/3$, so the higher traces of $J_h$ need
not agree. Although we solve the transport equation locally, the
operator products in $\Phi_{\mathfrak d}$ involve the entire
circle. This is why the cutoff enters the argument of the source
in \eqref{eq:kr-transport}.

\subsection{Composition of kernels in scaled norms}

Put $\lambda=\Lambda M$, where $\Lambda\ge1$ will be fixed. For an
integer $m\ge0$ define
\begin{equation}\label{eq:kr-norm}
 |F|_m=\max_{|\alpha|+j\le m}
   \lambda^{-|\alpha|}(\delta/\lambda)^j
   \|\partial_Y^\alpha\partial_t^j F^\sharp\|_\infty .
\end{equation}
On the two half intervals we take the larger of the corresponding
norms. For data on $Y$ alone, or ordinary coefficients in
$(\theta,x)$, each derivative has weight $\lambda^{-1}$.
Pulling back an ordinary coefficient by $x=z+t$ gives a bound in
\eqref{eq:kr-norm} by the corresponding ordinary scaled norm.
Restriction to either trace is bounded in the $Y$ norm.

For cut kernels $F,G$, suppress the common angle variable and
parametrize the intermediate point by $z+y$. Splitting at $y=t$
gives
\begin{align}
 (FG)^\sharp(z,t)
 &=\int_0^t F^\sharp(z+y,t-y)G^\sharp(z,y)\,\dd y \notag\\
 &\quad+\int_t^2 F^\sharp(z+y,t-y+2)G^\sharp(z,y)\,\dd y .
 \label{eq:kr-product}
\end{align}
Tangential derivatives distribute over the factors by the product
rule. One normal derivative gives
\[
 \partial_t(FG)^\sharp
   =((\partial_t F)G)^\sharp+[F](z+t)G^\sharp(z,t),
\]
where $\partial_t F$ denotes the ordinary strip derivative. Iteration
gives, in addition to $((\partial_t^j F)G)^\sharp$, the boundary terms
\[
 \sum_{a'=0}^{j-1}\partial_t^{j-1-a'}
   \big([\partial_t^{a'}F](z+t)G^\sharp(z,t)\big).
\]
Differentiating a trace at $z+t$ with respect to $t$ takes a
tangential derivative of the trace. If $r$ derivatives fall on the
shifted trace, the ratio of the output weight to the product of the
input weights is
\[
 (\delta/\lambda)^j(\lambda/\delta)^{j-1-r}\lambda^r
     =\delta^{r+1}/\lambda\le1 .
\]
Additional tangential derivatives carry their own weights.
All formulas have limits at both endpoints, proving
\begin{equation}\label{eq:kr-algebra}
 |FG|_m\le C_m |F|_m|G|_m,\qquad |F^r|_m=|F|_m .
\end{equation}
The second equality follows from $(z,t)\mapsto(-z,2-t)$.
The constants are uniform for $\lambda\ge1$, $0<\delta<1/2$.
Multiplication by a coefficient on the left or right satisfies
the same estimate, with the coefficient evaluated at $x$ or $z$,
respectively.

We shall also need a regularity property of mixed products. If one
kernel is globally $C^m$ and the other is a cut kernel of class $C^m$,
their product in either order is globally $C^m$. If the left factor
has the cut, write the intermediate point as $x+y$, $0\le y\le2$.
The difference variable in this factor is then $2-y$ for $0<y<2$.
If the right factor has the cut, write the intermediate point as
$z+y$. In either case the cut is fixed, so all external derivatives
through order $m$ pass under the integral. With weight $\lambda^{-1}$
per ordinary derivative, the bounds are uniform in $\lambda$. The
conversion from \eqref{eq:kr-norm} may introduce constants depending
on the fixed width $\delta$. The same argument applies after
reflection of either argument of the globally regular kernel.

\subsection{Uniform solution of the two transport problems}

In the variables $X=\lambda Y$, $\xi=\lambda t/\delta$ the transport
equation takes the form
\begin{equation}\label{eq:kr-scaled}
 (\partial_\xi+\delta v\cdot\partial_X)J_h
       =(\delta/\lambda)\Psi_{\mathfrak d}(J_h),\qquad
 \Psi_{\mathfrak d}(J)=A^{-1}\Phi_{\mathfrak d}(\psi_\delta J),
 \qquad 0<|\xi|<\lambda .
\end{equation}
As before, we extend $\psi_\delta J$ by zero. Each derivative of
$v$ of positive order $l\le h_*+4$ in the scaled variables is bounded
by $C_l/\lambda$. Indeed, the corresponding derivatives of either
speed are bounded by $C_l M^{l-1}/\lambda^l$ by \eqref{eq:kr-data},
and $A^{-1}$ satisfies the same bounds by the product rule and
$A\ge1$. This is where the additional derivative of $c$ enters.
It also controls the scaled norm of the coefficient
$\partial_z c^r$ in \eqref{eq:kr-reg}, where $\partial_z$ is
taken in the original variables.

For the linear equation
$(\partial_\xi+\delta v\cdot\partial_X)u=f$ with initial value $u_0$
at either trace, we claim
\begin{equation}\label{eq:kr-linear}
 |u|_m\le C_m\big(|u_0|_m+\lambda |f|_m\big),
 \qquad 0\le m\le h_*+4 .
\end{equation}
The characteristics solve $\dot X=\delta v$ on the rescaled torus.
The vector field is Lipschitz, so the flow exists on both intervals.
For $m=0$ the integral formula along the flow gives
\eqref{eq:kr-linear} for continuous data. Differentiating with
respect to $X$ alone, for $|\alpha|\le m$, gives the commutator
on the right-hand side
\[
 -\delta\sum_{0<\beta\le\alpha}\binom{\alpha}{\beta}
 (\partial_X^\beta v)\cdot
             \partial_X\partial_X^{\alpha-\beta}u .
\]
Each term is bounded by $C_m\delta/\lambda$ times the maximum of
the tangential derivative norms through order $m$. The integration
interval along a characteristic has length at most $\lambda$,
so Gronwall's inequality gives a factor at most $\exp(C_m\delta)$.
For $C^m$ data, differentiating the integral formula along the flow
justifies this calculation at the highest tangential order. Replacing
$\partial_\xi u$ by $f-\delta v\cdot\partial_X u$ then proves
\eqref{eq:kr-linear} by induction on the number of $\xi$ derivatives.
Each substitution reduces the number of such derivatives on $u$
without increasing the total order.

Let $\mathcal Z_m$ be the product of the $C^m$ spaces on the two
closed half strips, with the maximum of their norms \eqref{eq:kr-norm}.
For $J=(J_+,J_-)\in\mathcal Z_m$ form one kernel $H_J$ by multiplying
both components by $\psi_\delta$ and extending by zero. Evaluate
$\Phi_{\mathfrak d}(H_J)$ on the entire circle, including all
operator products in \eqref{eq:kr-reg}. Restrict this source to the
two half strips and solve the linear initial value problems in
\eqref{eq:kr-scaled} with the respective traces in
\eqref{eq:kr-transport}. The integral products couple the two sides,
so we obtain a single map from $\mathcal Z_m$ to itself.

Multiplication by the cutoff
$\psi(\xi/\lambda)$ and extension by zero are bounded uniformly in the
scaled norms. On $|J|_m\le1$, \eqref{eq:kr-algebra} and the quadratic
formula for $\Phi_{\mathfrak d}$ give
\[
 |\Psi_{\mathfrak d}(0)|_m\le C_m|Q|_m,\qquad
 |\Psi_{\mathfrak d}(J_1)-\Psi_{\mathfrak d}(J_2)|_m
       \le C_m |J_1-J_2|_m .
\]
For example, with $H_i=\psi_\delta J_i$, the difference of the
quadratic terms in $\Phi_{\mathfrak d}$ is
$-(H_1-H_2)B^rH_1-H_2B^r(H_1-H_2)$.
In \eqref{eq:kr-linear} the factor $\lambda$ multiplying the source
combines with $\delta/\lambda$ in \eqref{eq:kr-scaled}. The resulting
map has Lipschitz constant at most $C_m\delta$ and its value at
zero has norm at most $C_m(|b_{\rm r}|_m+\delta|Q|_m)$.

Choose the constants simultaneously for $0\le m\le h_*+4$. First
fix $\eta_0\in(0,1)$ small enough that the Neumann series for the
inverse of $I+(\psi_\delta J)R$ converges in the algebra below whenever
$|J|_m\le\eta_0$. The cutoff bounds are uniform in $\delta$. Next
choose $\delta$ so that the Lipschitz constant is at most $1/4$
at every order. More precisely, after solving the transport equation
with zero traces, we bound each linear term and each of the two
quadratic difference terms separately. We require the sum of these
bounds to be at most $1/4$, uniformly in the data and in the two
kernels in the ball. This choice also covers terms whose coefficients
come from different parameter values, as in the mixed difference
estimate below. All constants chosen so far are independent of
$\Lambda$ and $M$.

Increase $\Lambda$ to make the positive-order scaled derivatives of
$b_{\rm r}$ and $Q$ small, using $C_j M^j/\lambda^j=C_j/\Lambda^j$.
Finally choose $\epsilon_{\rm r}$ so that the image of zero has norm
at most $\eta_0/2$ at every order. Each closed ball of radius
$\eta_0$ is now invariant and complete. The contraction principle
gives a unique fixed point $J_h$ in each ball. Set $H=\psi_\delta J_h$.
In the original coordinates the fixed point equation is independent
of $\lambda$. All the solutions belong to the same $C^0$ ball,
where uniqueness identifies the fixed points obtained at different
orders and admissible scales.

\subsection{The inverse, the remainder and reversibility}

For pairs of kernels use the sum norm and the product
\[
 (U,V)(U',V')=(UU'+V(V')^r,\,UV'+V(U')^r).
\]
It represents composition of $U+VR$ and $U'+V'R$. By
\eqref{eq:kr-algebra} its norm is bounded by $C_m$ times the
product of the two norms. Choosing $\eta_0$ above to ensure
$C_m|H|_m\le1/2$ gives
\[
 (U_h,V_h)=\sum_{l\ge1}(-1)^l(0,H)^l,\qquad
 |U_h|_m+|V_h|_m\le 2|H|_m .
\]
In the algebra obtained by adjoining an identity to the pairs, the
series inverts $1+(0,H)$ on both sides. We take differences of inverse
pairs in this algebra before passing to operators. This avoids any
assumption of uniqueness for the representation $U+VR$.
Since the kernels are bounded, $T_h$ and $T_h^{-1}$ act boundedly
on spatial $L^2$ at each angle.

By \eqref{eq:kr-resid} the kernel of $E_h$ is globally $C^{h_*}$
and its ordinary scaled derivatives are bounded uniformly in
$\lambda$ for fixed $\delta$. The same holds after reflection of the
input variable. The regularity statement following
\eqref{eq:kr-algebra} now applies to $T_h^{-1}E_h R$, in particular
to the term $V_h R E_h R$. The only possible cut in $BH^r$ lies on
$x=z$. Therefore \eqref{eq:kr-riccati} gives a remainder
\begin{equation}\label{eq:kr-output}
 W_h=BH^r+T_h^{-1}E_h R
\end{equation}
whose only possible cut lies on the ordinary diagonal. The scaled
norms of $J_h$ and of all four entries of $\mathfrak G$ are uniformly
bounded. Returning to ordinary derivatives costs at most
$(\lambda/\delta)^j$ at order $j$, proving \eqref{eq:kr-scale}.

For fixed data and $1\le m\le h_*$, integration with the cut fixed
relative to the output point shows that $T_h$ and $T_h^{-1}$
preserve $C^m$. Thus $T_h^{-1}LT_h$ and $L_d+W_h$ are continuous
from $C^m$ to $C^{m-1}$. Approximation in $C^m$ by smooth periodic
test functions extends the conjugacy in \eqref{eq:kr-conj} to this
domain.

Under $(Y,t)\mapsto(-Y,-t)$ the two traces are interchanged and
$b_{\rm r}$ changes sign. The coefficient $A$ and the vector $v$ are
even. In \eqref{eq:kr-reg}, $\partial_z c^r$ is odd, and each of
$a,b_{\rm r},P,Q$ is odd under conjugation by $\cI$. Hence replacing
$J_h(Y,t)$ by $J_h(-Y,-t)$ gives a solution to the same system
\eqref{eq:kr-transport}, since the transport changes sign and $\psi$
is even. Uniqueness gives $\cI H\cI=H$. As $R$ commutes with $\cI$,
$T_h$ commutes with $\cI$ as well. Both $L$ and $L_d$ anticommute
with $\cI$, which gives the last assertion of \eqref{eq:kr-conj}.
All constructions preserve reality.

\subsection{Parameter dependence and the loss in a first difference}

Write $\Delta$ for the first value minus the second, and define
\[
 D_m(\Delta\mathfrak d)
     =|\Delta\mathfrak d|_m+|\partial_x\Delta c|_m .
\]
Use a common scale for the two values. Put $J_i=J_h(\mathfrak d_i)$,
$v_i=v(\mathfrak d_i)$, $\Psi_i=\Psi_{\mathfrak d_i}$. Subtraction of
\eqref{eq:kr-scaled} gives
\begin{align}
 (\partial_\xi+\delta v_1\cdot\partial_X)\Delta J_h
  &=\frac{\delta}{\lambda}\big(\Psi_1(J_1)-\Psi_1(J_2)\big)
    +\frac{\delta}{\lambda}\big(\Psi_1(J_2)-\Psi_2(J_2)\big)
    \notag\\
  &\quad-\delta\,\Delta v\cdot\partial_XJ_2 .
 \label{eq:kr-first}
\end{align}
The trace difference, $|\Delta v|_m$ and the norm of the second
parenthesis are bounded by $C_m D_m(\Delta\mathfrak d)$. This follows
from the product estimates and
$A_1^{-1}-A_2^{-1}=-A_1^{-1}(A_1-A_2)A_2^{-1}$.
The last term of \eqref{eq:kr-first} lacks the factor $1/\lambda$.
Inserting the three terms into \eqref{eq:kr-linear} therefore yields
\[
 |\Delta J_h|_m
 \le \tfrac14|\Delta J_h|_m+
    C_m(1+\delta\lambda |J_2|_{m+1})D_m(\Delta\mathfrak d).
\]
We absorb the first term on the right and use the bound already
proved for $|J_2|_{m+1}$. For the inverse pair we use the identity
$\Delta(T_h^{-1})=-T_{h,1}^{-1}(\Delta T_h)T_{h,2}^{-1}$
in the pair algebra. Since \eqref{eq:kr-resid} contains no derivative
of $J_h$, \eqref{eq:kr-output} gives, for $0\le m\le h_*+3$,
\begin{equation}\label{eq:kr-difference}
 |\Delta J_h|_m+|\Delta\mathfrak G|_m
       \le C_m\lambda D_m(\Delta\mathfrak d).
\end{equation}
For two parameters at distance $d_{\rm par}$ the assumptions give
$D_m(\Delta\mathfrak d)\le C_m M^k d_{\rm par}$.
At order $j$ the return to unscaled derivatives contributes at most
$(\lambda/\delta)^j$. With $\lambda=\Lambda M$ this proves
\eqref{eq:kr-par}, including the extra power of $M$ from
\eqref{eq:kr-difference}.

\subsection{An estimate for two parameter families}

Finite differences allow us to prove \eqref{eq:kr-two} on an arbitrary
common set of amplitudes. Fix a bound on the $C^{s+5}$ Lipschitz
norms of the two families. Choose a fixed scale $\lambda=\Lambda M_0$
in terms of this bound and carry out the construction through order
$s+4$. The order-zero hypothesis in \eqref{eq:kr-data} remains
unchanged. Increasing $M_0$ gives \eqref{eq:kr-data} for
$1\le j\le s+4$, which suffices for the transport problem through
order $s+4$. Since the width $\delta$ and the $C^0$ contraction
are unchanged, the construction gives the same kernels as before.
The ordinary and scaled norms are now equivalent with fixed constants.

For two amplitudes and two families write $\mathfrak d_{ij}$ for
the four data values, with $i,j\in\{0,1\}$ marking family and point,
respectively. Let $\Delta_1,\Delta_2$ be forward differences in these
indices, and put $\Delta_{12}=\Delta_1\Delta_2$. Define
\[
 B_1=\max_j\|\mathfrak d_{1j}-\mathfrak d_{0j}\|_{C^{s+5}},\quad
 B_2=\max_i\|\mathfrak d_{i1}-\mathfrak d_{i0}\|_{C^{s+5}},\quad
 B_{12}=\|\Delta_{12}\mathfrak d\|_{C^{s+5}}.
\]
By \eqref{eq:kr-difference} at order $s+1$, the first differences
of $J_h$ have $C^{s+1}$ norm bounded by $C_s B_1$ and $C_s B_2$,
respectively. For any bilinear product, with factors in their
indicated order, the exact identity is
\begin{align}
 \Delta_{12}(FG)
 &= F_{11}\Delta_{12}G+(\Delta_{12}F)G_{00}\notag\\
 &\quad +(F_{11}-F_{10})(G_{10}-G_{00})
        +(F_{11}-F_{01})(G_{01}-G_{00}).
 \label{eq:kr-four}
\end{align}
In particular one obtains the mixed difference of $A^{-1}$ by
applying this identity to $AA^{-1}=1$. It follows that the mixed
differences of the traces, $v$, and the coefficients in $\Psi$,
including $\partial_z c^r$, are bounded at order $s$ by
$C_s(B_{12}+B_1B_2)$.

Apply $\Delta_{12}$ to \eqref{eq:kr-scaled}, putting the transport
with velocity $v_{11}$ on the left. In the other transport terms,
$\Delta_{12}v$ multiplies $\partial_X J_{00}$, and each first
difference of $v$ multiplies a first difference of $\partial_X J_h$
in the other index. The order $s+1$ estimate just established
bounds all these terms by $C_s(B_{12}+B_1B_2)$.
In the source the terms of $-A^{-1}HB^rH$ that contain
$\Delta_{12}H$ are exactly
\[
 -A_{11}^{-1}\big((\Delta_{12}H)B_{00}^r H_{00}
             + H_{11}B_{11}^r(\Delta_{12}H)\big).
\]
This follows by applying \eqref{eq:kr-four} twice to the ordered
product $HB^rH$ and once to the outer multiplication. Each term
linear in $H$ contributes one further term in $\Delta_{12}H$.
After solving the zero-trace transport problem, the sum of all these
contributions in scaled norm is at most
$\tfrac14|\Delta_{12}J_h|_s$. Here it is essential that we chose
$\delta$ using the separate operator bounds. Every remaining term
contains either a mixed coefficient difference or a product of
two first differences in distinct indices. Absorbing the preceding
contribution and returning to ordinary norms yields
\[
 \|\Delta_{12}J_h\|_{C^s}\le C_s(B_{12}+B_1B_2).
\]
Applying \eqref{eq:kr-four} to the inverse identity in the pair
algebra and to \eqref{eq:kr-resid} and \eqref{eq:kr-output}
gives the same estimate for $\Delta_{12}\mathfrak G$.
Divide by the distance between the two amplitudes. The quotient
for $B_2$ is uniformly bounded, and that for $B_{12}$ is controlled
by the Lipschitz seminorm of the difference of the families.
Together with \eqref{eq:kr-difference}, this proves \eqref{eq:kr-two}
for both $J_h$ and $\mathfrak G$. Finally, in the comparison family
set $b_{\rm r}=Q=0$ and leave all other data unchanged. Uniqueness
then gives $J_h=0$, so all four entries of $\mathfrak G$ vanish as
well. This proves \eqref{eq:kr-small} for $J_h$ and $\mathfrak G$
and completes the proof of Lemma~\ref{lem:kernel}.
\hfill$\square$

\begin{remark}[Restriction to finite regularity]\label{rem:lower}
Let $0\le s\le h_*$. Retain the reality, symmetry and speed
conditions of Lemma~\ref{lem:kernel}, the $j=0$ bound in
\eqref{eq:kr-data} (including the $C^1$ bound on $c$), and, separately,
\[
                 \|(b_{\rm r},Q)\|_{C^0}\le\epsilon_{\rm r}.
\]
Keep the same radius $\eta_0$, width $\delta$ and constant $\Lambda$.
Suppose the data are bounded only through order $s+5$. A single
auxiliary scale $M_0$ then gives \eqref{eq:kr-data} for
$1\le j\le s+4$, since the largest derivative of $c$ required there
has order $s+5$. Enlarging $M_0$ affects only positive orders and
cannot enforce either of the order-zero requirements.

The construction on the two half strips now applies through order
$s+4$. This suffices for \eqref{eq:kr-two} and \eqref{eq:kr-small}
at order $s$ for families bounded in the full $C^{s+5}$ Lipschitz
norm. In the original coordinates the equation and the cutoff are
independent of the auxiliary scale. Both solutions lie in the same
$C^0$ ball of radius $\eta_0$, where the fixed point is unique.
Thus the constructions agree whenever both are defined. We use
this fact to compare a correction with its Fourier truncation in
Section~\ref{sec:iteration}.
\end{remark}

\begin{remark}[Frequency dependence of the kernel]\label{rem:sharpkernel}
The extra power of $M$ in \eqref{eq:kr-par} can occur even for
constant speed. Let $d=1$, take an integer $N\ge1$ and set
\[
 M=N,\quad c=1,\quad a=P=Q=0,\quad
 b_{\rm r}=\kappa\sin(N\theta),\quad 1\le\omega\le2 .
\]
Use common bounds in \eqref{eq:kr-data} for $0<\kappa\le1$, fix
the width, and then take $\kappa$ sufficiently small. With $\omega$
as parameter the input satisfies the hypothesis of \eqref{eq:kr-par}
with $k=0$. On $t>0$ the homogeneous transport of the positive trace
in \eqref{eq:kr-transport} is
\[
 J^{\rm tr}_\omega(\theta,z,t)
       =\tfrac14\kappa\sin(N\theta+N\omega t/2).
\]
The fixed point has $|J_h|_j\le C_j\kappa$ in \eqref{eq:kr-norm}
by the contraction estimate and the value of the map at zero.
The only source in the unscaled transport equation is
$-Hb_{\rm r}^rH/2$. Thus \eqref{eq:kr-algebra} and
\eqref{eq:kr-linear} applied to the difference with zero initial
trace give $|J_h-J^{\rm tr}_\omega|_j\le C_j\delta\kappa^3$ on
the positive half strip. In ordinary derivatives this implies
\[
 \|\partial_\theta^j(J_h-J^{\rm tr}_\omega)\|_\infty
              \le C'_j\kappa^3 N^j,\qquad 0\le j\le h_* .
\]
Fix $0<t_0<\delta/3$. At $t_0$ we have $H=J_h$. For all large $N$
the frequencies $\omega_1=1$ and $\omega_2=1+2\pi/(Nt_0)$ belong
to the interval and the two transported phases differ by $\pi$.
Consequently
\[
 \|H_{\omega_2}-H_{\omega_1}\|_{C^j}
 \ge (\kappa/2-2C'_j\kappa^3)N^j\ge \kappa N^j/4,\qquad
 [H]_{C^j}^{\Lip(\omega)}\ge\frac{\kappa t_0}{8\pi}N^{j+1}.
\]
This example explains why Section~\ref{sec:bandwidth} tracks the
supremum and the parameter seminorm separately. It establishes
sharpness for the kernel constructed in Lemma~\ref{lem:kernel} and
leaves open the optimal loss in the full nonlinear iteration.
\end{remark}

\section{Spatial conjugation and the normal matrix}\label{sec:normal}

\subsection{The scalar transport defects}
An angle-dependent translation shows why the order of the
transformations matters. Let $\chi=x+\xi\sin\theta_1$ and
$A_\chi f=f(\theta,\chi)$. Then
\[
 (A_\chi^{-1}RA_\chi f)(\theta,x)=f(\theta,-x+2\xi\sin\theta_1).
\]
For the $j$th spatial Fourier mode, differentiating the translated
reflection with respect to $\theta_1$ introduces a factor of size
$O(|\xi j|)$. To avoid this loss, we apply Lemma~\ref{lem:kernel}
to \eqref{eq:Ld} before changing the spatial variable.

Set $\mathcal K_1=P+W_h$ and treat $\beta,h_0,m$ as independent
unknowns. We require $\beta$ to be odd and $h_0$ to be even under
$\cI$, with $1+\beta_x\ge1/2$ and $m$ a real scalar close to one.
Put
\begin{equation}\label{eq:defects}
 \begin{split}
 \chi=x+\beta,\qquad (A_\chi f)(\theta,x)&=f(\theta,\chi(\theta,x)),\\
 e_1=D_\omega\beta-c(1+\beta_x)+m,\qquad
 e_0&=D_\omega h_0-c(h_0)_x+a .
 \end{split}
\end{equation}
Under $\cI$ the defect $e_1$ is even and $e_0$ is odd. In general
the potential $a$ contributes independently to $e_0$. By reversibility
this defect has zero mean, as required to solve the equation for the
correction to $h_0$.

Define
\[
 F_f=(I+gR)T_h e^{h_0}A_\chi,\qquad \widetilde e_j=A_\chi^{-1}e_j .
\]
Applying the product and chain rules to
$(D_\omega-c\partial_x+a)e^{h_0}A_\chi f$ gives
\begin{equation}\label{eq:full}
 \cL F_f=F_f L_f,\qquad
 L_f=D_\omega-m\partial_x+
      \widetilde e_1\partial_x+\widetilde e_0+\mathcal K_2 .
\end{equation}
Write $\zeta(\theta,\cdot)=\chi(\theta,\cdot)^{-1}$ for the inverse
of the increasing lift. Changing the variable of integration and
suppressing the angle variable gives
\[
 \mathcal K_2(x,z)=e^{-h_0(\zeta(x))}\mathcal K_1(\zeta(x),\zeta(z))
                 e^{h_0(\zeta(z))}\zeta_x(z).
\]
For $0<t<2$ we have $0<\zeta(z+t)-\zeta(z)<2$, and at $t=0,2$
the difference is $0,2$, respectively. The pullback thus preserves
the two sides of the cut, so $\mathcal K_2$ is again a cut kernel.
Each factor of $F_f$ commutes with $\cI$. Thus $L_f$ anticommutes
with $\cI$, as do its differential part and $\mathcal K_2$ separately.

\subsection{Compression}
Let $P_f=I-\Pi$ project onto the omitted modes, including the
constant mode. At each angle consider $D_f=P_fF_f^{-1}P_f$ on
$\operatorname{ran}P_f$. We claim that this finite matrix is
uniformly invertible near the base. Fix a Fourier mode $\varphi$
in its domain. Each factor of $F_f^{-1}$ maps $\varphi$ to
$\varphi+o(1)$ in $C^0$ as the data approach the base. For
$T_h^{-1}$ this follows from \eqref{eq:kr-small} and for the inverse
substitution from the mean value theorem. The claim for the other
factors follows directly from their formulas. Since all factors
are uniformly bounded on $C^0$, their product has the same convergence
property. Thus $D_f$ tends uniformly to the identity on a fixed
finite-dimensional space. The argument uses only low-order norms
and avoids any assumption of norm continuity of translations on
$L^2$.

Given $w\in\operatorname{ran}\Pi$, we solve $\Pi F_f\Pi v=w$ for
$v\in\operatorname{ran}\Pi$. Write $F_fv=w+u$ with
$u\in\operatorname{ran}P_f$. The constraint $P_fv=0$ becomes
$D_fu=-P_fF_f^{-1}\Pi w$. Solving for $u$ and substituting in
$v=F_f^{-1}(w+u)$ yields the unique solution. This proves
\begin{equation}\label{eq:compressed}
 (\Pi F_f\Pi)^{-1}=
 \Pi F_f^{-1}\Pi-\Pi F_f^{-1}P_fD_f^{-1}P_f F_f^{-1}\Pi .
\end{equation}
Both sides act on $\operatorname{ran}\Pi$.
Set $V=I_{\RR^d}\oplus(\Pi F_f\Pi)$ on $Y$ and let $\partial$ act
as zero on the radial coordinates and as $\partial_x$ on the
complementary spatial modes.

We first verify the differential identities on smooth test vectors
depending on the angles. The identity in the next proposition then
extends by continuity to an equality of operators $C^1\to C^0$.
We assume that the coefficients have the requisite regularity. In
particular, $\widetilde e_1\in C^1$ suffices for the integration by
parts below. Operators with $C^1$ cut kernels preserve $C^1$ by the
integral formula with fixed cut, as do the substitution and its inverse.

\begin{proposition}\label{prop:normal}
There is an exact decomposition
\begin{equation}\label{eq:N}
 \begin{split}
 V^{-1}NV&=D_\omega-m\partial+\cR+\cE,\\
 \cE&=0\oplus\Pi(\widetilde e_1\partial_x+\widetilde e_0)\Pi .
 \end{split}
\end{equation}
The operator $\cR$ is the sum of a compressed cut kernel and terms
of finite spatial rank with regular rows and columns, including
the radial rows and columns. It acts without differentiating its
argument in the angles.
It preserves reality and anticommutes with $\cI_Y$. At the base
$(\eps,K,\omega,\beta,h_0,m)=(0,K_0,\alpha,0,0,1)$,
$\cR=-\ii\diag r^0$.
\end{proposition}
\begin{proof}
Put $N_f=N-\diag(D_\omega,\Pi\cL\Pi)$. Equations
\eqref{eq:normalrows} give the required finite rows and columns for
$N_f$. By \eqref{eq:full},
\begin{align*}
 &(\Pi\cL\Pi)(\Pi F_f\Pi)-(\Pi F_f\Pi)(\Pi L_f\Pi)\\
 &\hspace{18mm}=\Pi F_f P_f L_f\Pi-\Pi\cL P_f F_f\Pi=:\mathcal Q_f .
\end{align*}
Each product on the right factors through the omitted modes.
The projections are independent of the angles, so
$P_fD_\omega\Pi=\Pi D_\omega P_f=0$.
In particular, $\Pi D_\omega P_f F_f\Pi$ vanishes even when
$D_\omega$ differentiates the coefficients of $F_f$. In a row of
$P_f L_f\Pi$, integration by parts transfers the derivative in
$\widetilde e_1\partial_x$ to the product of the test mode and
$\widetilde e_1$. The integral of a cut kernel against a smooth
test function gives a regular row by the same fixed-cut argument
as in Section~\ref{sec:kernel}. We obtain
\[
 \cR=(0\oplus\Pi \mathcal K_2\Pi)+
      V^{-1}\big(N_f V+(0\oplus\mathcal Q_f)\big).
\]
The operators $V^{\pm1}$ preserve the regularity of the columns,
and their adjoints preserve that of the rows. Indeed,
\eqref{eq:compressed} reduces this assertion to the kernel
calculation above and the adjoint formula
$A_\chi^\dagger v=(A_\chi^{-1}v)\zeta_x$.
Subtracting the remaining terms in \eqref{eq:N} proves the parity
of $\cR$. At the base, $V=I$ and $e_1=e_0=0$, so the formula
for $N$ following \eqref{eq:normalrows} gives the last assertion.
\end{proof}

\subsection{Norms for vectors and matrices}\label{sec:norms}
For the rest of the proof we use Fourier norms. The scaled norms
of Lemma~\ref{lem:kernel} apply only to the kernel construction.
For a profile $f$ and a matrix $B(\theta)$ on $Y$ put
\begin{align}
 |f|_s&=\sum_{\ell,j}(1+|\ell|_1+|j|)^s|f_j(\ell)|,\nonumber\\
 |B|_{s,-1}
 &=\sum_{\ell,k}(1+|\ell|_1+|k|)^s
   \sup_{n_i-n_j=k}(1+|n_j|)|B_{ij}(\ell)| .
 \label{eq:matrix}
\end{align}
We take the supremum over an empty diagonal to be zero.
For $Y$-valued vectors replace the spatial index $j$ in the
first sum by a label $j$ and replace $|j|$ by $|n_j|$. For functions of the angles alone
we omit the spatial index. Omitting the last weight
in the matrix supremum gives $|B|_{s,0}$. Put
$|r|_*=\sup_i(1+|n_i|)|r_i|$ for diagonal sequences.
For each norm $|\cdot|_X$ and parameter set $\Omega\subset\cB$ we use
\begin{equation}\label{eq:lip}
 \|f\|_X=\sup_{b\in\Omega}|f(b)|_X+
  \sup_{\substack{b,b'\in\Omega\\ b\ne b'}}
        \frac{|f(b)-f(b')|_X}{|b-b'|}.
\end{equation}
For ordinary derivative norms we also write
$\|\cdot\|_{C^s}^{\Lip}$. For tuples we sum the component norms,
using the subscript $s$ for the appropriate Fourier or matrix norm
and absolute values for scalar unknowns. Restricting the parameter set
can only decrease these norms.

\begin{lemma}\label{lem:matrix}
Let $s\ge0$ be an integer. A cut kernel $H$ induces a matrix on
the complementary spatial modes satisfying
\[
 |\Pi H\Pi|_{s,-1}\le C_s\|H\|_{C^{s+d+5}}.
\]
For a finite sum of outer products of regular columns and rows,
the same estimate holds with the sum of the products of the
corresponding norms on the right. Either endpoint may be a radial
index.
Matrices of finite $|\cdot|_{s,-1}$ norm are closed under
multiplication and act boundedly on vectors of finite $|\cdot|_s$
norm.
\end{lemma}
\begin{proof}
The matrix entry for spatial indices $n_i,n_j$ is, up to normalization,
the integral of
\[
 H(\theta,z+t,z)
 \exp\big(-\ii(\ell\cdot\theta+\pi(n_i-n_j)z+\pi n_i t)\big)
\]
over the angles, $z$ and $0\le t\le2$. When
$(\ell,n_i-n_j)\ne0$, integrate by parts $s+d+4$ times in a
coordinate of largest frequency among the angles and the variable
$z$. Use the trivial bound for $(\ell,n_i-n_j)=0$. If $n_i\ne0$,
integrate by parts once more in $t$, retaining both boundary traces. Thus for $k=n_i-n_j$
\[
 |H_{ij}(\ell)|\le
 \frac{C_s\|H\|_{C^{s+d+5}}}
      {(1+|\ell|_1+|k|)^{s+d+4}(1+|n_i|)}.
\]
Multiplying by the weights in \eqref{eq:matrix} and using
$1+|n_j|\le(1+|n_i|)(1+|k|)$ leaves the summable power $-d-3$
in $d+1$ indices. For a radial endpoint take the kernel constant
in the corresponding spatial variable and retain the finite
multiplicity of that index. This also proves the assertion for
operators of finite spatial rank.

In the product $AB$, write $k=(n_i-n_l)+(n_l-n_j)$ and split the
angular frequency by convolution. For a fixed input label and a
fixed value of $n_l-n_j$, there are at most $d$ choices for the
intermediate label. Place $1+|n_j|$ on the right factor and use
the submultiplicativity of the other weight. The result is
$|AB|_{s,-1}\le C_d|A|_{s,0}|B|_{s,-1}$.
Dropping the smoothing weight and summing over the output index
gives the corresponding action on vectors. The same proofs apply
to two-point differences by the product rule.
\end{proof}

\subsection{The last conjugacy equation}
Let $T=I+G$ with $G$ small in $|\cdot|_{0,-1}$, real as an operator
on functions and commuting with $\cI_Y$. Put
\[
 \nu_i=m\pi n_i+r_i,\qquad r_{-i}=-r_i\in\RR\ (i\in\cJ),
 \qquad r_{0_a}=0,\qquad \cD=D_\omega-\ii\diag\nu .
\]
We seek a small $G$ and a sequence $r$ close to $r^0$ that make
the defect $\cP$ vanish. We define
\begin{equation}\label{eq:P}
 \begin{aligned}
 \cP&=(D_\omega-m\partial+\cR)T-T\cD\\
 &=D_\omega G-m[\partial,G]+\cR T+\ii T\diag r .
 \end{aligned}
\end{equation}
Here $D_\omega G$ differentiates the matrix entries and
$[\partial,G]_{ij}=\ii\pi(n_i-n_j)G_{ij}$.
Only the difference of the spatial indices occurs in this commutator.
Each term on the second line has finite norm of order $-1$ and
requires at most one extra Fourier weight on $G$. We retain the unbounded
operator $\cE$ separately.

More precisely, let $\mathcal X^s$ denote the space of vectors with
finite Fourier norm $|\cdot|_s$. If
$|G|_{s+1,-1}+|\cR|_{s,-1}+|r|_*<\infty$, the first line of
\eqref{eq:P} defines an operator $\mathcal X^{s+1}\to\mathcal X^s$.
For trigonometric polynomials, the derivatives of the input cancel
in the difference. By density the two lines agree on
$\mathcal X^{s+1}$, and by Lemma~\ref{lem:matrix} the second line
defines a bounded extension to $\mathcal X^s$. This argument also applies
to the commutators in the next section. For parameter families we
first establish the identity at each parameter and then estimate
the difference for each fixed pair. No density statement in the
full Lipschitz norm is required. In all matrix estimates the
identity in $I+G$ acts separately.

\section{Three corrections with frozen divisors}\label{sec:steps}
Denote the unknowns and their values at zero amplitude by
\[
 \cW=(K,\omega,\beta,h_0,m,G,r),\qquad
 \cW_{\rm lin}=(K_0,\alpha,0,0,1,0,r^0).
\]
All four defects $E,e_1,e_0,\cP$ vanish at $(\cW_{\rm lin},0)$.
At fixed $\eps$ the defect $E$ depends only on $K,\omega$.
The scalar defects $e_1,e_0$ also depend on $\beta,h_0,m$,
and only $\cP$ depends on $G,r$.
This triangular structure allows us to correct the variables in
three stages. After each of the first two stages we recompute the
right-hand side for the next one.

\subsection{Conditions at the beginning of each step}
Choose integers
\begin{equation}\label{eq:exponents}
 b_0>d+\tau_*+3,\qquad \tau>b_0+d+\tau_*+3
\end{equation}
and fix $0<\gamma<\min(1/4,\gamma_*/4)$ independently of $\eps$.
Set $\gamma_n=2^{-n}\gamma$ for $n\ge0$. We impose different
thresholds on the transport divisors and the divisors involving
pairs of normal frequencies. A
related device for asymptotically constant spectral gaps appears in
\cite[Introduction and Section~8.1.2]{FGP}. Here the choice of thresholds proportional to
$\gamma_n$ and $\gamma_n^2$ compensates for the number of normal
pairs left to consider after the transport test.
At the start of step $n$ we impose, for every $\ell\ne0$,
\begin{align}
 \left|\frac{\omega}{m}\cdot\ell-\pi k\right|
   &\ge\gamma_n L^{-b_0} &&(k\in\ZZ),\label{eq:tran}\\
 \left|\frac{\omega}{m}\cdot\ell-\frac{\nu_i-\nu_j}{m}\right|
   &\ge\gamma_n^2 L^{-\tau} &&(i,j\in\cA).
 \label{eq:mel}
\end{align}
Recall $L=1+|\ell|_1$. At $\ell=0$ the nonzero gaps of
Lemma~\ref{lem:base} persist, since
\[
 (\nu_i-\nu_j)/m=
 \nu_i^0-\nu_j^0+(r_i/m-r_i^0)-(r_j/m-r_j^0)
\]
and $|r/m-r^0|_*$ is small. Half the original lower bound on the
gaps therefore suffices. The only vanishing matrix divisors occur
at $\ell=0$ in the radial block and on the high-mode diagonal.
Taking one radial endpoint in \eqref{eq:mel} gives the divisors for
the normal vector equation, and taking $k=0$ in \eqref{eq:tran}
gives those for the tangential equation. All three stages use the
same set of parameters satisfying these tests.
Resonances can occur arbitrarily close to the base.
For example, take $m=1$ and choose $k\in\ZZ$, $q\in\NN$ so that
$\omega_1=\pi k/q$ approximates $\alpha_1$ to any prescribed
accuracy. The mean-zero function $\cos(q\theta_1+\pi kx)$ lies in
the kernel of $D_\omega-\partial_x$ and cannot belong to its range.

We mark the values at the beginning of a step by a superscript
$o$ and updated values by a star. Every division uses the data marked
$o$, even after the transport speed has changed.
We write $\av{\cdot}$ for the normalized average over all independent
variables of its argument. The identities below apply to the
untruncated increments. We truncate each increment before evaluating
the next right-hand side, as specified in Section~\ref{sec:iteration}.

\subsection{The torus and its frequency}
In this stage we suppress the superscript $o$. Decompose the
defect as $(f,g_{\rm N})=J^{-1}E$ and solve
\begin{equation}\label{eq:step1}
 \begin{aligned}
 \cD t &=-T^{-1}V^{-1}g_{\rm N},&\qquad \eta&=VTt,\\
 \Delta\omega&=-\av{f+C\eta},&
 D_\omega h&=-f-C\eta-\Delta\omega,\\
 \Delta K&=K_\theta h+Z\eta .
 \end{aligned}
\end{equation}
The oddness of $E$ under $\cI$ implies that $f$ is even in $\theta$
and $g_{\rm N}$ is odd under $\cI_Y$. Both $V^{-1}$ and $T^{-1}$
preserve this latter parity. Hence the radial components of
$T^{-1}V^{-1}g_{\rm N}$ are odd in $\theta$ and have zero mean.
Set the radial constant of $t$ to zero and divide
each remaining entry by $\ii(\omega\cdot\ell-\nu_i)$.
Anticommutation of $\cD$ with $\cI_Y$ and uniqueness of this
normalized solution give $\cI_Y t=t$ and hence $\cI_Y\eta=\eta$.
By the choice of $\Delta\omega$, the right-hand side for $h$
has zero mean. It is even by the parity of $C\eta$ established in
Section~\ref{sec:frame}.
Division by $\ii\omega\cdot\ell$ at $\ell\ne0$ gives the unique
mean-zero odd solution $h$. Thus $\Delta K$ has zero spatial mean
and is fixed by $\cI$. All corrections are real for real data.

To compute the residual we apply \eqref{eq:N} and \eqref{eq:P}
on their common domain. The estimates of Section~\ref{sec:loss}
give $t,Tt\in\mathcal X^{s_0+1}$ and hence $VTt\in C^1$.
Consequently
\[
 N\eta=V(T\cD t+\cP t+\cE Tt)=-g_{\rm N}+V(\cP t+\cE Tt).
\]
Substituting this expression into \eqref{eq:frame} and using
$E=K_\theta f+Zg_{\rm N}$ yields
\begin{equation}\label{eq:Elinear}
 E+\cL\Delta K+K_\theta\Delta\omega
     = E_\theta h+ZV(\cP t+\cE Tt).
\end{equation}
Taylor's formula with integral remainder now gives the full defect
before truncation,
\begin{equation}\label{eq:Eraw}
 \begin{aligned}
 E_{\rm new}^{\rm raw}
 &= E_\theta h+ZV(\cP t+\cE Tt)+D_{\Delta\omega}\Delta K+\mathcal T,\\
 \mathcal T&=-\int_0^1(1-\xi)X''(K+\xi\Delta K)
                          [\Delta K,\Delta K]\,\dd\xi .
 \end{aligned}
\end{equation}
The term $E_\theta h$ measures the effect of using an approximate
embedding $K$ in the moving frame. In $\cE Tt$ the spatial
derivative acts on the known vector $Tt$, and its coefficient is
itself a defect. Every term on the right thus contains at least two
small factors.

\subsection{The two transport equations}
With the updated values $K^*,\omega^*$, recompute $c^*,a^*$ and
$e_i^*$ from \eqref{eq:ab} and \eqref{eq:defects}, keeping
$\beta^o,h_0^o,m^o$ fixed. With $\chi=x+\beta^o$ put
$g_i=A_\chi^{-1}e_i^*$ for $i=1,0$. Solve
\begin{equation}\label{eq:step2}
 \begin{aligned}
 \Delta m&=-\av{g_1},\\
 (D_{\omega^o}-m^o\partial_x)u_i&=-g_i+\av{g_i},\qquad
             \av{u_i}=0,\\
 \Delta\beta&=A_\chi u_1,\qquad \Delta h_0=A_\chi u_0.
 \end{aligned}
\end{equation}
For $(\ell,k)\ne(0,0)$ the divisor is
$\ii(\omega^o\cdot\ell-m^o\pi k)$. Under simultaneous reversal
$g_1$ is even and $g_0$ is odd. In particular $\av{g_0}=0$.
It follows that $u_1$ is odd and $u_0$ even. Reversibility therefore
removes the need for an additional scalar parameter.

The coefficients $c^*,a^*$ stay fixed during this stage, so the
defects depend affinely on the variables being corrected. The chain
rule gives
\begin{align*}
 (D_{\omega^*}-c^*\partial_x)A_\chi u_i
 &= A_\chi\big((D_{\omega^o}-m^o\partial_x)u_i+
               D_{\omega^*-\omega^o}u_i+g_1\partial_xu_i\big).
\end{align*}
Here we used $(D_{\omega^*}-c^*\partial_x)\chi=e_1^*-m^o$.
Adding $\Delta m$ in the equation for $e_1$ and using
$\av{g_0}=0$ in the equation for $e_0$ yields
\begin{equation}\label{eq:eraw}
 (e_i)_{\rm new}^{\rm raw}
   = A_\chi\big(D_{\omega^*-\omega^o}u_i+g_1\partial_xu_i\big),
             \qquad i=1,0.
\end{equation}
The first term is the error due to freezing $\omega$ in the
inverse. In the second term the current speed defect multiplies
a derivative of the correction.

\subsection{The normal matrix}
After the first two updates, recompute $\cR^*$ and $\cP^*$ while
keeping $G^o,r^o$ fixed. For this stage write
\[
 T=I+G^o,\quad L_*=D_{\omega^*}-m^*\partial+\cR^*,\quad
 \cD^*=D_{\omega^*}-m^*\partial-\ii\diag r^o,\quad
 B_*=T^{-1}\cP^* .
\]
In particular $\cP^*=L_*T-T\cD^*$. Put
\begin{equation}\label{eq:step3}
 \begin{split}
 \Delta r_i&=\ii(B_*)_{ii}(0)\quad(i\in\cJ),\qquad \Delta r_{0_a}=0,\\
 [\cD^o,Y_1]&=-B_*-\ii\diag\Delta r,\qquad \Delta G=TY_1 .
 \end{split}
\end{equation}
For a matrix $A$, commutation or anticommutation with $\cI_Y$ gives
$A_{-i,-j}(-\ell)=\pm A_{ij}(\ell)$, where $-0_a=0_a$. Reality gives
$A_{-i,-j}(-\ell)=\overline{A_{ij}(\ell)}$.
Since $B_*$ is real and anticommutes with $\cI_Y$, its constant
radial block vanishes. At $\ell=0$ the diagonal entries indexed by
$i$ and $-i$ in $\cJ$ are complex conjugates and sum to zero.
Both entries are therefore purely imaginary. It follows that
$\Delta r$ is real and odd and that the right-hand side of the
commutator equation vanishes on the constant diagonal. Set all free entries of $Y_1$ to
zero and divide the remaining entries by
$\ii(\omega^o\cdot\ell-\nu_i^o+\nu_j^o)$. By uniqueness,
both $Y_1$ and $\Delta G$ are real and commute with $\cI_Y$.

Before truncation the new transformation is $T(I+Y_1)$. Expanding the
new defect gives
\begin{align*}
 L_*T(I+Y_1)-T(I+Y_1)(\cD^*-\ii\diag\Delta r)
   &=\cP^*(I+Y_1)+T[\cD^*,Y_1]\\
   &\quad+\ii T(I+Y_1)\diag\Delta r .
\end{align*}
Using \eqref{eq:step3} to cancel $\cP^*+T[\cD^o,Y_1]+\ii T\diag\Delta r$
leaves
\begin{equation}\label{eq:Praw}
 \cP_{\rm new}^{\rm raw}
   =\cP^* Y_1+T[\cD^*-\cD^o,Y_1]+\ii TY_1\diag\Delta r .
\end{equation}
In the commutator the scalar multiplier is
\[
 \ii\big((\omega^*-\omega^o)\cdot\ell
          -\pi(m^*-m^o)(n_i-n_j)\big).
\]
The matrix norm controls the factor $n_i-n_j$. Hence the change in
the effective speed costs only one Fourier weight on $Y_1$ and
preserves the order $-1$ of the residual matrix.

\section{Derivative estimates for one iteration step}\label{sec:loss}

Each stage requires two estimates for the correction. At low orders
we need a bound proportional to the current defect. At high orders
we need only control the tail discarded by Fourier truncation. For
inputs of bandwidth $M$, the latter estimate allows one additional
power of $M$ per derivative. Growth of order $M^{2s}$ at regularity
$s$ would be too fast for the cutoffs in Section~\ref{sec:iteration}.
We therefore track the power of $M$ separately from the loss of
derivatives in the low norms.

Fix integers $s_0>r_*+d+10$ and $b_0,\tau$ as in \eqref{eq:exponents}.
Define
\begin{equation}\label{eq:lossparameters}
 D_0=10(s_0+d+\tau+b_0+20),\qquad p=1000D_0,\qquad q=p/10 .
\end{equation}
The integer $q$ is the loss in the fixed-order estimates. We fix
$p$ before choosing the highest order $H_*\ge 20p$. In
Lemma~\ref{lem:kernel} we take $h_*=H_*+2p+10$. Constants may
depend on these fixed orders, the mass, the selected modes and the
amplitude box. They are uniform in the iteration index, the bandwidth
and the subset of the box on which we work.

Write $\mathfrak F=(E,e_1,e_0,\cP)$ and use the sum of the norms
of the components of a tuple. All norms include the unweighted
Lipschitz seminorm in $b$ as in \eqref{eq:lip}. In particular we
compute the norm of the difference at a fixed pair of parameter
values \emph{before} taking the supremum over pairs. At the three
stages let
\[
 \mathfrak f_1=E,\qquad \mathfrak f_2=(e_1^*,e_0^*),\qquad
 \mathfrak f_3=\cP^* .
\]
Write $\mathfrak u_a$ for the tuple of untruncated corrections at
stage $a$, including the intermediate solutions. Thus $\mathfrak u_1$
includes $t,\eta,h$, $\mathfrak u_2$ includes $u_1,u_0$, and
$\mathfrak u_3$ includes $Y_1$.

\begin{lemma}[Estimates for one step]\label{lem:bounds}
Work in the real reversible spaces of Sections~\ref{sec:frame},
\ref{sec:normal} and~\ref{sec:steps}. We require both the current
data and the data at the beginning of the step to satisfy
\[
 \begin{gathered}
 \int_{\mathbb S} K(\theta,x)\,\dd x=0,\qquad
 \cI K=K,\qquad \cI\beta=-\beta,\qquad \cI h_0=h_0,\\
 G\cI_Y=\cI_YG,\qquad r_{-i}=-r_i\quad(i\in\cJ),\qquad
 r_{0_a}=0\quad(1\le a\le d).
 \end{gathered}
\]
Here $G$ is real as an operator, and $\omega,m,r$ are real. Assume
that the two tuples are sufficiently close to $\cW_{\rm lin}$ in the norm
of order $s_0+3p$ and that $\eps$ is sufficiently small. When
comparing two families, we impose the same hypotheses on both,
restricting them to a common parameter set if necessary. The numbers
$\eps,\widehat\eps$ are constant on this set. For each homological
inverse we assume \eqref{eq:tran} and \eqref{eq:mel} for the data
at the beginning of the step and set the free entries of
$t,h,u_i,Y_1$ to zero as in Section~\ref{sec:steps}. For data of
limited regularity we use Remark~\ref{rem:lower}. The following
estimates hold at integer orders.
\begin{enumerate}
\item For $s_0\le s\le s_0+2p$ the defects satisfy
\begin{equation}\label{eq:defectlip}
 \|\mathfrak F(\cW,\eps)-\mathfrak F(\widehat{\cW},\widehat\eps)\|_s
 \le C\big(\|\cW-\widehat{\cW}\|_{s+q}+|\eps-\widehat\eps|\big).
\end{equation}
This estimate requires no divisor conditions. At each stage
\begin{equation}\label{eq:rawlow}
 \|\mathfrak u_a\|_s\le C\gamma_n^{-8}\|\mathfrak f_a\|_{s+q}.
\end{equation}
The right-hand side is finite even at the upper endpoint.
Both estimates extend to $s_0\le s\le s_0+9p$ provided the deviations
of all input data from the base have norm at most one at order $s+p$.
This extra hypothesis applies also to the comparison family in
\eqref{eq:defectlip}.
\item The norm at order $s_0$ of each summand in \eqref{eq:Eraw},
\eqref{eq:eraw} and \eqref{eq:Praw} is bounded by a constant times
the product of the norms at order $s_0+p$ of its defect and increment
factors. Intermediate solutions count as increments. For $\mathcal T$
assume $\|\Delta K\|_{s_0+p}\le1$ and count both displayed copies of
$\Delta K$. We verify this bound on the untruncated increment before
using the product estimate.
\item Suppose that the deviations from the base, both at the current stage
and at the beginning of the step, have Fourier support in
$|\ell|_1+|j|\le M$ for functions and
$|\ell|_1+|n_i-n_j|\le M$ for matrices, with $M\ge2$. Scalars and
diagonal sequences require no truncation. For $s_0\le s\le H_*$,
\begin{equation}\label{eq:rawhigh}
 \|\mathfrak F\|_s\le C M^{s+p},\qquad
 \|\mathfrak u_a\|_s\le C\gamma_n^{-p}M^{s+p}.
\end{equation}
The support hypothesis concerns the inputs to each stage. The defects
and intermediate solutions may have infinite Fourier support.
\end{enumerate}
\end{lemma}

The symmetry assumptions ensure solvability before we estimate the
homological inverses. For example, in \eqref{eq:step1} the radial
component of $T^{-1}V^{-1}g_{\rm N}$ is odd in $\theta$ and hence
has mean zero. The divisor tests alone do not imply this
compatibility condition. The small neighborhood guarantees $1+\beta_x\ge1/2$,
$m\ge1/2$, uniform inverse bounds for $J_L,D_f$ and the smallness of
$G$ needed below.

\subsection{Orders and scaled norms}\label{sec:lossnorm}
The rest of this section is devoted to the proof of
Lemma~\ref{lem:bounds}. We express the losses in terms of three
integers.
\[
 a_\circ=d+24,\qquad \ell_\circ=2\tau+1,\qquad
 D_{\rm corr}=5a_\circ+2\ell_\circ .
\]
Each regular transformation costs at most $a_\circ$ derivatives
and each homological inverse costs $\ell_\circ$ derivatives. The
longest composition involves five transformations and two divisions.
We first estimate these operations individually, including their
dependence on $b$. In Sections~\ref{sec:count} and~\ref{sec:lossend}
we combine the bounds and verify the regularity of the defects at
the upper endpoint.

For a derivative norm on a function or a cut kernel, a Fourier norm
on a vector or a weighted matrix norm, temporarily denote its full
parameter version at order $j$ by $|\,\cdot\,|_{(j)}$. Set
\[
 [v]_{s,M}=\max_{0\le j\le s} M^{-j}|v|_{(j)} .
\]
Use the superscripts $C$ and $F$ for derivative and Fourier norms,
respectively, including the matrix norm in the latter. At $M=1$
these are the usual fixed-order norms and we impose no support
condition. This convention is independent of the auxiliary scale
used to construct a kernel in Remark~\ref{rem:lower}.

For $M\ge2$ the support hypothesis in part 3 gives
\begin{equation}\label{eq:scaledinputs}
 \|\cW\|_{j+2}\le C_j M^j .
\end{equation}
Indeed, for the deviation we control two powers of the Fourier
weight by the fixed low-order bound and estimate each remaining
factor by $1+M$. The base functions have
fixed finite support and $|r^0|_*<\infty$. The argument applies to
each difference quotient, since the support bound is common to all
parameters. Powers of $\pi$ from spatial differentiation enter $C_j$.

The product rule and the split integrals in \eqref{eq:kr-product}
give the usual product estimates at each scale. A derivative costs
one input order and a factor $C_s M$. By integration by parts and
summation in $d+1$ indices for functions, and by Lemma~\ref{lem:matrix}
for kernels, we have
\begin{equation}\label{eq:scaleconversion}
 [v]^F_{s,M}\le C_s M^{d+5}[v]^C_{s+d+5,M}.
\end{equation}
For kernels we mean the induced matrix on the left. This estimate
includes both traces in the integration by parts and applies to a
finite-rank kernel with a radial endpoint. The reverse inequality
$[v]^C_{s,M}\le C_s[v]^F_{s,M}$ will be used only for functions.

\subsection{Fixed-order estimates for the coefficients}\label{sec:fixedcoeff}

Throughout this subsection we take $M=1$. We say that an output $A$ at order $j$
requires $j+\sigma$ input orders if, on bounded sets of inputs at
order $j+\sigma$, its full $C^j$ parameter norm is bounded and
\begin{equation}\label{eq:coeffpair}
 \|A(\cW,\eps)-A(\widehat{\cW},\widehat\eps)\|_{C^j}^{\Lip}
 \le C_j\big(\|\cW-\widehat{\cW}\|_{j+\sigma}
                         +|\eps-\widehat\eps|\big)
\end{equation}
holds. The inputs remain in the prescribed low-order neighborhood.
For kernels the derivatives are in closed strip coordinates. A row
is estimated by the function defining its pairing with the argument.
We keep rows, columns and kernels in these coordinates until the last
conversion to the Fourier norm.

\smallskip
\noindent\emph{Products, finite matrices and substitutions.}
By the mixed difference identity \eqref{eq:kr-four}, a product
satisfies \eqref{eq:coeffpair} with the larger of the two input
requirements. For an invertible finite matrix $A$ with a uniform
bound on its inverse at order zero, differentiating $AA^{-1}=I$
gives bounds for all derivatives through the order available for $A$.
Apply
\[
 A_1^{-1}-A_2^{-1}=-A_1^{-1}(A_1-A_2)A_2^{-1}
\]
first to two amplitudes and then to two families in the full
Lipschitz norm. Thus inversion of such a matrix preserves the
required order. Smooth scalar functions on a compact subinterval
of their domain have the same property by the integral formula for
first differences and the product rule.

For a substitution put $\phi(\theta,x)=(\theta,\chi(\theta,x))$
and $\psi=\phi^{-1}=(\theta,\zeta)$.
On the unit square interpolate the four lifts corresponding to two
amplitudes and two families. For the periodic displacements of the
lifts and for the functions being composed, use
\[
 f(s,t)=(1-s)(1-t)f_{00}+s(1-t)f_{10}
             +(1-s)t f_{01}+st f_{11},\qquad 0\le s,t\le1 .
\]
The indices refer to family and amplitude, respectively. Thus
$\partial_s\partial_t f=\Delta_{12}f$, and
$\partial_s f,\partial_t f$ are convex combinations of the first
differences in the corresponding directions. Every interpolated
lift has spatial derivative at least $1/2$. Use subscripts $1,2$
for derivatives in the two coordinate directions of the square.
Write $P_\phi=(D\phi)\circ\psi$, where $D$ denotes the full Jacobian.
Differentiating $\phi\circ\psi=\Id$ gives
\[
 \begin{aligned}
 P_\phi\psi_i&=-\phi_i\circ\psi,\\
 P_\phi\psi_{12}
 &=-\phi_{12}\circ\psi-((D\phi_1)\circ\psi)\psi_2
                         -((D\phi_2)\circ\psi)\psi_1\\
 &\quad-((D^2\phi)\circ\psi)[\psi_1,\psi_2].
 \end{aligned}
\]
The inverse of $P_\phi$ is uniformly bounded at order zero.
Differentiating $\phi\circ\psi=\Id$ in space and angle, we obtain
by induction a bound on the $C^j$ norm of $\psi$ in terms of
the $C^j$ norm of $\phi$ for $j\ge1$. Here the undifferentiated lift is
measured by its periodic displacement. The two variation identities
then use at most $j+2$ orders of $\phi$ at output order $j$. For
$f\circ\psi$ the mixed variation is
\[
 \begin{aligned}
 (f\circ\psi)_{12}
 &= f_{12}\circ\psi+((Df_1)\circ\psi)\psi_2
                          +((Df_2)\circ\psi)\psi_1\\
 &\quad+((D^2 f)\circ\psi)[\psi_1,\psi_2]
                          +((Df)\circ\psi)\psi_{12}.
 \end{aligned}
\]
Integrate over the square and divide by the distance between the
two amplitudes.
Each mixed derivative contributes a mixed difference of the inputs
or a product with one difference in each direction. One-sided
variations give the corresponding supremum estimate. For example,
\[
 \|f\circ\psi-\widehat f\circ\widehat\psi\|_{C^j}^{\Lip}
 \le C_j\big(\|f-\widehat f\|_{C^{j+2}}^{\Lip}
        +\|\phi-\widehat\phi\|_{C^{j+2}}^{\Lip}\big).
\]
The estimate is uniform in the parameter set. In a product of two
first variations, one factor is bounded by the distance between
the families in the supremum norm and the other by a fixed
Lipschitz constant times $|b-b'|$. In a mixed variation the single
input $\Delta_{12}f$ is bounded by $|b-b'|$ times the Lipschitz
seminorm of the difference of the families. These are estimates
at the four vertices alone. The interpolation requires no extension
of the families across gaps in the parameter set.

For $A_\chi^\dagger$, the spatial adjoint at fixed angle, the formula
is $A_\chi^\dagger f=(f\circ\psi)\zeta_x$.
The adjoint of $A_\chi^{-1}$ has the analogous formula with $\phi$
and $\chi_x$. A Jacobian uses one further derivative of the lift.
Thus $j+2$ orders of the argument and, conservatively, $j+5$ of
the lift suffice for all four operators. For a cut kernel the map
in strip coordinates is
\[
 (\theta,z,t)\longmapsto
 (\theta,\zeta(\theta,z),\zeta(\theta,z+t)-\zeta(\theta,z)).
\]
Throughout the interpolation the last component lies strictly between
$0$ and $2$ in the interior and equals the respective endpoint on each
boundary. Hence the same variation formulas use only derivatives on
the chosen strip, even when the two traces disagree.

\smallskip
\noindent\emph{From the embedding to the four kernels.}
The parity projections and $T_0^{\pm1}$ preserve Fourier orders.
They also preserve $C^j$ by the fixed kernel representations in
Section~\ref{sec:frame}. The multiplier $\ii\nu^0$ is a derivative
plus a fixed cut kernel. In \eqref{eq:Nonlin} the three scaled
coefficients are smooth functions of $(x,\eps,Z)$ on a fixed compact
range. Their derivatives in $Z$ of every required order are
$O(\eps)$, including those of $\eps^{-1}\FN(x,\eps Z)$.
The dependence on $\eps$ is smooth at zero by Taylor's formula.
For a coefficient evaluated at two varying triples, write the
difference by integration of its differential along the segment.
The product rule followed by a difference at two amplitudes gives
\eqref{eq:coeffpair} with no derivative loss for this operation.
Only $P_x,(V_0)_x$ in \eqref{eq:Nonlin} require differentiation.
Thus $E$ at order $j$ uses at most $j+1$ orders of $K$.
The functions $c,g$ depend smoothly on the undifferentiated triple
and its reflection. Equations \eqref{eq:jetlin}--\eqref{eq:Ld} give
\[
  c\text{ in }C^{j+1},\qquad
  a,b_{\rm r},P,Q\text{ in }C^j
  \quad\text{from at most }j+1\text{ input orders}.
\]
Indeed a derivative transferred to a continuous kernel of
$T_0^{\pm1}-I$ yields a fixed cut kernel. All other differentiated
factors contain at most one derivative of $K$. The same statements
hold for differences by the product estimates. Consequently
\eqref{eq:kr-two} at order $j$ uses $j+5$ derivatives of the data
$\mathfrak d$ and hence at most $j+6$ of the variables. This proves
\eqref{eq:coeffpair} with $\sigma=6$ for $H,U_h,V_h,W_h$.
The scalar defects $e_1,e_0$ use at most $j+1$ orders directly
by \eqref{eq:defects}.

We now specify how to choose the same kernel construction for all
these estimates. Before solving for $H$, bound the data in
\eqref{eq:kr-data} using the preceding formulas. At fixed orders
we use the unit ball about the base up to order $s_0+10p$ whenever
the corresponding bounds are assumed. For the bandwidth estimates
we use \eqref{eq:scaledinputs} through $j=h_*+5$.
The product rule in the formulas for $c,a,b_{\rm r},P,Q$ gives
\begin{equation}\label{eq:kernelinputs}
 \|c\|_{C^{j+1}}^{\Lip}
 +\|(a,b_{\rm r},P,Q)\|_{C^j}^{\Lip}\le C_j M^j .
\end{equation}
Indeed, the product rule distributes $j$ derivatives among factors
that each involve at most one derivative of the original variables.
A factor with $l$ additional derivatives costs at most $C_lM^l$
by \eqref{eq:scaledinputs}, even for a single difference quotient.
For $c$ apply this argument to its first derivatives.
The constants in these finitely many estimates determine the width
in Lemma~\ref{lem:kernel} independently of its output. We then shrink
the low neighborhood and the upper bound on $\eps$ so that
$\|(b_{\rm r},Q)\|_{C^0}\le\epsilon_{\rm r}$, using \eqref{eq:Ld}.
Remark~\ref{rem:lower} now identifies the construction at every lower
order with the one at high regularity. This order of choices applies
also when a comparison involves an untruncated update.

\smallskip
\noindent\emph{Finite rows and columns before compression.}
By \eqref{eq:Jinv} the only varying columns of $J$ are $K_\theta$
and the prescribed low modes. The finite inverse $J_L^{-1}$ needs
the same number of derivatives as $J_L$. In \eqref{eq:normalrows},
$B_r$ uses one derivative on a prescribed column or a coefficient.
In $Q_S A_x$ the derivative on the input in \eqref{eq:jetlin} falls
by duality on a test mode or on $\bar A,\bar B$. These coefficients
depend on no derivative of $K$.
In the high-mode component $K_\theta$ multiplies the row $C$
without differentiating it.
These formulas express the finite parts of $J^{\pm1}$, $Z$, $C$
and $N_f=N-\diag(D_\omega,\Pi\cL\Pi)$ as finite sums of products
of columns and rows. They satisfy \eqref{eq:coeffpair} with at most
$j+2$ input orders at order $j$. Here and below the identity on the
complementary modes acts separately.

\smallskip
\noindent\emph{The full transformation and its compression.}
For a cut kernel $B$ use
\[
 (Bv)(\theta,x)=\int_0^2 B^\sharp(\theta,x-t,t)v(\theta,x-t)\,\dd t .
\]
All derivatives pass through the integral with the cut fixed.
For $B^\dagger$ use $\overline{B^\sharp(\theta,x,t)}v(\theta,x+t)$
in the integral. Both operations preserve $C^j$ for inputs and
kernels of that order. This also estimates a row by applying the
adjoint to a fixed test function.

Each of $F_f^{\pm1}$ and its adjoint contains one substitution, with
a possible Jacobian, and kernel factors from Lemma~\ref{lem:kernel}.
If the substitution acts after integration, the integral output must
be available through order $j+2$. Thus the kernel requires at most
$(j+2)+6=j+8$ orders of the variables.
If the substitution acts first, the subsequent integration costs
no additional derivative. Multiplication by $e^{\pm h_0}$ and the pointwise changes
involving $gR$ preserve these bounds. In all cases $j+8$ orders of
the variables and $j+2$ of the test function suffice, including mixed
differences.

Put $C_f=\Pi F_f^{-1}P_f$ and $R_f=P_f F_f^{-1}\Pi$. By
\eqref{eq:compressed}, on the complementary space we have
\[
 (\Pi F_f\Pi)^{-1}v=\Pi F_f^{-1}\Pi v-C_fD_f^{-1}(R_fv).
\]
Compute the columns of $C_f$, the rows of $R_f$ and the entries of
$D_f$ independently on the fixed omitted modes. Each uses $j+8$
orders of the variables. The finite inverse $D_f^{-1}$ has the same
requirement. In the second term each derivative is assigned to one
of the three coefficient factors or to $v$, with total order $j$.
The bound for $F_f^{\pm1}$ therefore carries over to $V^{\pm1}$
and their adjoints. In particular, the losses in the estimates
for the three finite-rank factors do not accumulate.

\smallskip
\noindent\emph{The remaining normal operator.}
The formula for $\mathcal K_2$ uses the simultaneous substitution
in the strip described above. The requirement is $j+2$ orders of
$\mathcal K_1=P+W_h$, hence $j+8$ of the original variables.
We now inspect both finite-rank corrections in
Proposition~\ref{prop:normal}. Recall that
\[
 \begin{aligned}
 \mathcal Q_f&=\Pi F_fP_f L_f\Pi-\Pi\cL P_fF_f\Pi,\\
 \cR&=(0\oplus\Pi\mathcal K_2\Pi)
         +V^{-1}\big(N_fV+(0\oplus\mathcal Q_f)\big).
 \end{aligned}
\]
For an omitted mode $\varphi$, the differentiated part of the row
$P_f L_f\Pi$ acts by
\[
 \int_{\mathbb S}\overline\varphi\,\widetilde e_1\,\partial_x v\,\dd x
 =-\int_{\mathbb S}\partial_x(\overline\varphi\,\widetilde e_1)v\,\dd x .
\]
The extra derivative falls on the test mode or on
$\widetilde e_1=e_1\circ\psi$. To bound the latter in $C^{j+1}$
we need $j+3$ orders of $e_1$ and at most $j+6$ of the lift.
The row of $\mathcal K_2$ is a separate summand and uses no such
derivative. The entire row therefore requires at most $j+8$ orders.
The columns of $\Pi F_fP_f$ and the rows of $P_fF_f\Pi$ have already
been estimated. In $\Pi\cL P_f$ the angular derivative cancels
because $\Pi D_\omega P_f=0$. Only $\cL-D_\omega$ acts on the
omitted modes.

In $N_fV$ apply $V^\dagger$ to the rows of $N_f$. The required
orders of the variables are at most $\max\{j+8,(j+2)+2\}=j+8$.
It remains to apply $V^{-1}$ to the columns of the two finite-rank
terms. Here the requirement is at most
$\max\{j+8,(j+2)+8\}=j+10$. In particular every kernel, column
and row representing $\cR$ satisfies \eqref{eq:coeffpair} with
$\sigma=10$. A rank-one kernel $u(\theta,x)v(\theta,z)$ obeys the
same product estimate after setting $x=z+t$. A radial endpoint
just removes one spatial variable.

\nobreak\smallskip
\begin{center}
\small
\begin{tabular}{@{}ll@{}}
\toprule
Output in the derivative norm of order $j$ & Input orders of $\cW$\\
\midrule
$E,e_1,e_0$ and the data for \eqref{eq:Ld} & $j+1$\\
Finite parts of $J^{\pm1},Z,C,N_f$ & $j+2$\\
$H,U_h,V_h,W_h$ & $j+6$\\
$F_f^{\pm1},V^{\pm1}$ on fixed tests, $\mathcal K_2,\mathcal Q_f$ & $j+8$\\
Kernels, columns and rows of $\cR$ & $j+10$\\
\bottomrule
\end{tabular}
\end{center}
\smallskip
\noindent
These are sufficient upper bounds. Constants for tests on the
omitted modes may depend on the fixed set $S$. The last row
is converted to a matrix norm only once. In particular
\eqref{eq:scaleconversion} requires at most $s+d+15$ orders of the
variables to estimate $\cR$ at Fourier order $s$.

\subsection{Bandwidth and parameter differences}\label{sec:bandwidth}

We next derive estimates for the same coefficients that are uniform
in $M\ge2$. This part of the proof involves a single parameter
difference. We estimate values and difference quotients separately.
For a coefficient $v$ (also a column, a row or a cut kernel) put
\[
 \mathsf P_j(v)=\sup_b\|v(b)\|_{C^j},\qquad
 \mathsf Q_j(v)=\sup_{b\ne b'}
             \frac{\|v(b)-v(b')\|_{C^j}}{|b-b'|}.
\]
We claim that the quantities in the preceding table satisfy
\begin{equation}\label{eq:PQbounds}
 \mathsf P_j(v)\le C_j M^j,\qquad
 \mathsf Q_j(v)\le C_j M^{j+1}.
\end{equation}
We use these bounds only at orders for which the extra derivatives
specified below are available. We verify this restriction at the
end of the derivative count.

\smallskip
\noindent\emph{Products and inversion.}
By \eqref{eq:scaledinputs} and \eqref{eq:kernelinputs}, the first
two rows of the table obey \eqref{eq:PQbounds}, with the stronger
bound $C_j M^j$ also for their differences. Lemma~\ref{lem:kernel},
specifically \eqref{eq:kr-scale} and \eqref{eq:kr-par} with $k=0$,
gives \eqref{eq:PQbounds} for the four kernels in the third row.
The additional power of $M$ here comes from the transport term
$\Delta v\cdot\partial_XJ_2$ in \eqref{eq:kr-first}.

For a product with a total of $j$ differentiations, the value
estimate uses $\prod_i M^{j_i}=M^j$, where $\sum_i j_i=j$.
In the difference of two products, each summand contains the
difference of just one factor. After division by the parameter
distance, each summand has size at most $C_jM^{j+1}$. This applies to the
split integrals of \eqref{eq:kr-product} as well, since the
boundary terms use at most $j-1$ derivatives. In a finite inverse
with a uniform order-zero bound, differentiate $AA^{-1}=I$ for
the value estimate and use the inverse difference identity for
the parameter estimate. The terms of the latter have powers
$M^{j_1}M^{j_2+1}M^{j_3}=M^{j+1}$, where $j_1+j_2+j_3=j$.
Thus products and finite inversion preserve both bounds.

\smallskip
\noindent\emph{Substitutions.}
For each $l\ge1$ the derivatives of the lifts satisfy
\[
 \|D^l\phi\|_\infty+\|D^l\psi\|_\infty\le C_l M^{l-1}.
\]
For $\phi$ use \eqref{eq:scaledinputs} and the fixed low bound.
For $\psi$ start with the uniform inverse bound at order one.
Differentiate $\phi\circ\psi=\Id$ to order $l$ and isolate
$(D\phi\circ\psi)D^l\psi$. Each term with $k\ge2$ outer
derivatives contains $k$ inner derivatives of positive orders
summing to $l$. By induction they cost at most
$C_lM^{k-1}M^{l-k}$. The argument applies along the entire line segment between two
lifts. Denote differentiation along the segment by a dot. The identity
\[
 \dot\psi=-((D\phi)\circ\psi)^{-1}(\dot\phi\circ\psi)
\]
gives $\|D^l\dot\psi\|_\infty\le C_l M^l|b-b'|$ for $l\ge0$.
In fact the matrix in parentheses has derivatives of order $r$
bounded by $C_rM^r$, as does its inverse. For the other factor use
\eqref{eq:scaledinputs} on the displacement difference.

For $f$ satisfying \eqref{eq:PQbounds}, a term with $k$ outer
derivatives in $D^j(f\circ\psi)$ is bounded by $C_jM^kM^{j-k}$.
For a difference write $f_i,\psi_i$ for the values at two amplitudes.
Split it as
\[
 (f_1-f_2)\circ\psi_1+
           \big(f_2\circ\psi_1-f_2\circ\psi_2\big).
\]
In the first term one obtains $M^{k+1}M^{j-k}$ after taking the
difference quotient. In the second term integrate the variation
of the lift with the outer function fixed. Varying the evaluation
point uses one further derivative of the undifferenced $f_2$.
Varying an inner derivative of order $l\ge1$ replaces $M^{l-1}$
by $M^l$. Each possibility gives $M^{j+1}$. This proves
\eqref{eq:PQbounds} for the composition. The proof works with
$\phi$ in place of $\psi$ and with the map of the closed strip in
Section~\ref{sec:fixedcoeff}. The Jacobian $\zeta_x$ has the same
two bounds by the estimates for the lift and its variation.

\smallskip
\noindent\emph{The differentiated row and the action on a vector.}
For the extra derivative in the row of $P_fL_f\Pi$, use the formula
\[
 \partial_x\widetilde e_1=((\partial_x e_1)\circ\psi)\zeta_x,\qquad
 \partial_x e_1=D_\omega\beta_x-c_x(1+\beta_x)-c\beta_{xx}.
\]
At most two derivatives of the original data occur. Hence
\eqref{eq:scaledinputs} gives
$\mathsf P_j(\partial_x e_1)+\mathsf Q_j(\partial_x e_1)
\le C_jM^j$ before substitution. After substitution and multiplication
by $\zeta_x$ we recover \eqref{eq:PQbounds}. This is the only row
in the compression that needs this additional differentiation.
The other rows and columns, including those obtained by applying
$V^{-1}$ or $V^\dagger$, are now covered by the product, integration,
substitution and inverse estimates. This proves the claim for the
last two rows of the table.

Let $\mathcal U$ denote any one of
\[
             J^{\pm1},\quad Z,\quad C,\quad V^{\pm1},
                      \quad A_\chi^{\pm1}.
\]
For an arbitrary varying input $v$, put $r=s+d+5$ and
$B_v=[v]^F_{r+1,M}$. Then for $l\le r+1$,
$\mathsf P_l(v)+\mathsf Q_l(v)\le C_l M^l B_v$.
Since $\mathcal Uv$ depends linearly on $v$, the preceding
estimates give \eqref{eq:PQbounds} through order $r$ with a factor
$B_v$ on the right. One additional derivative of $v$ suffices to
control the variation of the substitution point. Thus
$[\mathcal Uv]^C_{r,M}\le C_r M B_v$.
Converting once by \eqref{eq:scaleconversion} gives
\begin{equation}\label{eq:actionband}
 [\mathcal Uv]^F_{s,M}
 \le C_sM^{d+6}[v]^F_{s+d+6,M}\qquad(M\ge2).
\end{equation}
In particular the argument $v$ need not be band limited.
At $M=1$, Section~\ref{sec:fixedcoeff} gives
$\|\mathcal Uv\|_s\le C_s\|v\|_{s+d+7}$ when the requisite
coefficient orders are bounded. We use the fixed-order estimate for
$s+a_\circ\le s_0+10p$ and the bandwidth estimate for
$s+a_\circ\le h_*$. The resulting common bound is
\begin{equation}\label{eq:actionreg}
 [\mathcal Uv]^F_{s,M}\le C_s M^{a_\circ}[v]^F_{s+a_\circ,M}.
\end{equation}
For $M=1$ a bound on the variables through $s+a_\circ$ suffices.
Indeed, $s+d+15$ covers the largest coefficient requirement above,
and $a_\circ=d+24$. This margin simplifies the composition estimates.

\subsection{Matrix inversion and the direct defect estimate}\label{sec:direct}

We estimate $T=I+G$ and its inverse directly in the matrix norm.
Put $w(\ell,k)=1+|\ell|_1+|k|$.
In a product, $w$ is bounded by the sum of the individual
weights. Place $1+|n_j|$ on the right
factor in \eqref{eq:matrix}. The convolution argument of
Lemma~\ref{lem:matrix} then gives for matrices of order $-1$
\[
 \|AB\|_j\le C_j\big(\|A\|_j\|B\|_0+\|A\|_0\|B\|_j\big),\qquad
 [AB]^F_{s,M}\le C_s[A]^F_{s,M}[B]^F_{s,M}.
\]
The vector estimate follows by dropping the input weight and
summing over the output index.

For one parameter value and $l\ge1$, the same argument gives
\begin{equation}\label{eq:powerG}
 |G^l|_{j,-1}\le C_d^{l-1} l^{j+1}|G|_{j,-1}|G|_{0,-1}^{l-1}.
\end{equation}
Indeed, the $j$th power of the total weight is bounded by $l^j$
times the sum of the $j$th powers of the individual weights.
There are $l$ choices of the factor bearing this weight. The
rightmost factor always carries the input weight, and each
intermediate label contributes multiplicity at most $C_d$.
Choose the low neighborhood so that $C_d|G|_{0,-1}<1/2$.
The series obtained by summing \eqref{eq:powerG} over $l$
converges at every required order $j$, with no smallness condition
on $|G|_{j,-1}$ at positive orders.
For two amplitudes use
\[
 T_1^{-1}-T_2^{-1}=-T_1^{-1}(G_1-G_2)T_2^{-1}.
\]
Expand each inverse as $I+(T_i^{-1}-I)$ before applying the product
estimate. This gives $[T^{-1}-I]^F_{s,M}\le C_s$ under the relevant
fixed-order or bandwidth hypotheses. The same bound holds for $G$.
Consequently
\begin{equation}\label{eq:actionT}
 [T^{\pm1}v]^F_{s,M}\le C_s[v]^F_{s,M},\qquad
 [T^{\pm1}B]^F_{s,M}+[BT^{\pm1}]^F_{s,M}\le C_s[B]^F_{s,M}.
\end{equation}
Here $B$ has order $-1$ and the identity acts separately throughout.
Constant diagonal extraction and $r\mapsto\diag r$ are bounded at
every order by the definition of $|\cdot|_*$.

We can now estimate the defects \emph{directly from the variables}.
For $\cP$ use the second line of \eqref{eq:P}. The terms
$D_\omega G$ and $[\partial,G]$ each use one Fourier weight on
$G$. In the second term the multiplier is $\ii\pi(n_i-n_j)$.
The term $\cR T$ uses the matrix bound for $\cR$ and no derivative
on either factor. Since these terms are added, the largest of their individual
requirements suffices. At fixed orders use
\eqref{eq:coeffpair} on the rows, columns and kernels, then
\eqref{eq:scaleconversion}, and apply the difference formula for the
matrix products. The other three defects require at most one original
derivative before conversion. Take $s_0\le u$ with $u+a_\circ\le s_0+10p$.
On bounded sets at order $u+a_\circ$ within the prescribed low
neighborhood, we have
\begin{equation}\label{eq:defectdirect}
 \|\mathfrak F(\cW,\eps)-\mathfrak F(\widehat{\cW},\widehat\eps)\|_u
 \le C_u\big(\|\cW-\widehat{\cW}\|_{u+a_\circ}
                         +|\eps-\widehat\eps|\big).
\end{equation}
This estimate involves no homological inverse.
Taking $u=s$ yields \eqref{eq:defectlip}, since $a_\circ<q$.
We shall also need \eqref{eq:defectdirect} at $u=s+q$.

For $M\ge2$ the bounds \eqref{eq:PQbounds} on the kernel of $\cR$
and its finite-rank terms give $[\cR]^F_{u,M}\le C_u M^{d+6}$
by \eqref{eq:scaleconversion}. The same conversion applies to
$E,e_1,e_0$. Differentiation of $G$ in \eqref{eq:P} costs a single
power of $M$ and all matrix products are bounded as above. Hence
\begin{equation}\label{eq:defectband}
 [\mathfrak F]^F_{u,M}\le C_u M^{d+6}\le C_u M^{a_\circ}.
\end{equation}
This holds whenever $u+a_\circ\le h_*$, which leaves enough orders
for the conversions and the construction of the coefficients.

\subsection{Division and the loss along each correction}\label{sec:count}

Let $f$ be a nonzero Fourier divisor in \eqref{eq:step1},
\eqref{eq:step2} or \eqref{eq:step3}. We omit the common factor
$\ii$ and work before normalization by $m$.
Put $L=1+|\ell|_1$. Use $k=n_i-n_j$ for the matrix equation,
$k=n_i$ for the normal vector equation, the spatial Fourier index
for transport and $k=0$ for the tangential equation.
For $|k|\le C L$, the tests \eqref{eq:tran}--\eqref{eq:mel},
the bounds on $m$ and the nonzero gaps at $\ell=0$ give
\[
 |f|\ge c\gamma_n^2 L^{-\tau},\qquad [f]_{\Lip}\le C' L .
\]
Here a normal vector divisor is obtained by using a radial label
at the second endpoint. In the matrix equation the variation of the
principal spatial term is proportional to $k=n_i-n_j$, and the
variations of $r_i$ and $r_j$ are bounded uniformly in their indices.
For $|k|>CL$, with $C$ sufficiently
large, we have $|f|\ge c|k|$ and $[f]_{\Lip}\le C'|k|$.
At a fixed pair of parameter values use
\[
 \left|\frac{v_1}{f_1}-\frac{v_2}{f_2}\right|
 \le\frac{|v_1-v_2|}{|f_1|}
    +\frac{|v_2|\,|f_1-f_2|}{|f_1 f_2|}.
\]
In both regions the reciprocal and its Lipschitz seminorm are
bounded by $C\gamma_n^{-4}L^{2\tau+1}$. Take the supremum along a
matrix diagonal and the weighted Fourier sum at this pair, and only
then take the supremum over pairs. As $L\le w(\ell,k)$, every homological
inverse $\mathcal H$ on its normalized domain satisfies
\begin{equation}\label{eq:divisorloss}
 [\mathcal H v]^F_{s,M}\le C_s\gamma_n^{-4}
        M^{\ell_\circ}[v]^F_{s+\ell_\circ,M},
       \qquad \ell_\circ=2\tau+1 .
\end{equation}
All three stages use the divisors fixed at the beginning of the
step. The projections that remove free entries and the averaging
operators are bounded without loss.

\smallskip
\noindent\emph{First stage.}
In the next table a row with entries $\sigma,\kappa$ means that
its output $v$ satisfies
\[
 [v]^F_{s,M}\le C_s\gamma_n^{-\kappa}M^\sigma[E]^F_{s+\sigma,M}.
\]
For scalar outputs we use the full parameter norm. For a sum we
take the maximum in each column. When an operator of loss
$\sigma'$ acts on an expression of loss $\sigma$, we estimate that
expression at order $s+\sigma'$, so the two losses add. In particular
each application of $T^{\pm1}$ has zero loss by \eqref{eq:actionT}.

\nobreak\smallskip
\begin{center}
\small
\renewcommand{\arraystretch}{1.16}
\begin{tabular}{@{}lll@{}}
\toprule
Quantity in \eqref{eq:step1} & Cumulative loss $\sigma$ & Exponent $\kappa$\\
\midrule
$(f,g_{\rm N})=J^{-1}E$ & $a_\circ$ & $0$\\
$T^{-1}V^{-1}g_{\rm N}$ & $2a_\circ$ & $0$\\
$t$ & $2a_\circ+\ell_\circ$ & $4$\\
$\eta=VTt$ & $3a_\circ+\ell_\circ$ & $4$\\
$f+C\eta,\ \Delta\omega$ & $4a_\circ+\ell_\circ$ & $4$\\
$h$ & $4a_\circ+2\ell_\circ$ & $8$\\
$\Delta K=J(h,\eta)$ & $5a_\circ+2\ell_\circ$ & $8$\\
\bottomrule
\end{tabular}
\end{center}
\smallskip
\noindent
For example, successive applications of \eqref{eq:divisorloss},
\eqref{eq:actionT} and \eqref{eq:actionreg} give
\[
 \begin{aligned}
 [t]^F_{s,M}
 &\le C_s\gamma_n^{-4}M^{\ell_\circ}
             [T^{-1}V^{-1}g_{\rm N}]^F_{s+\ell_\circ,M}\\
 &\le C_s\gamma_n^{-4}M^{a_\circ+\ell_\circ}
             [g_{\rm N}]^F_{s+a_\circ+\ell_\circ,M}\\
 &\le C_s\gamma_n^{-4}M^{2a_\circ+\ell_\circ}
             [E]^F_{s+2a_\circ+\ell_\circ,M}.
 \end{aligned}
\]
The tangential division has right-hand side
$-(f+C\eta)+\av{f+C\eta}$. At this point, estimating $C\eta$ has required
$J^{-1},V^{-1},V,C$ and one homological inverse, whereas estimating
$f$ has required only $J^{-1}$. Subtracting the mean costs no
derivatives. Applying $J$ after the second division gives the last
row of the table.

\smallskip
\noindent\emph{Second and third stages.}
In \eqref{eq:step2}, $g_i=A_\chi^{-1}e_i^*$ costs $a_\circ$
orders, taking the mean costs none, and obtaining $u_i$ costs
$\ell_\circ$ more orders and a factor $\gamma_n^{-4}$.
The last substitution $A_\chi$ gives $2a_\circ+\ell_\circ$ in
all. In \eqref{eq:step3}, $B_*=T^{-1}\cP^*$ and $\Delta r$ use
no additional order. Computing $Y_1$ requires one division and
forming $TY_1$ preserves the order. Consequently
\[
 \begin{aligned}
 [\mathfrak u_2]^F_{s,M}
 &\le C_s\gamma_n^{-4}M^{2a_\circ+\ell_\circ}
                   [\mathfrak f_2]^F_{s+2a_\circ+\ell_\circ,M},\\
 [\mathfrak u_3]^F_{s,M}
 &\le C_s\gamma_n^{-4}M^{\ell_\circ}
                   [\mathfrak f_3]^F_{s+\ell_\circ,M}.
 \end{aligned}
\]
Combining the three stages gives the common estimate
\begin{equation}\label{eq:chain}
 [\mathfrak u_a]^F_{s,M}\le C_s\gamma_n^{-8}M^{D_{\rm corr}}
               [\mathfrak f_a]^F_{s+D_{\rm corr},M},\qquad
 D_{\rm corr}=5d+4\tau+122 .
\end{equation}
Each stage uses the defect computed at the start of that stage.
The maximum of the three losses therefore suffices in the common
bound.

\subsection{Endpoint regularity and the highest order}\label{sec:lossend}

At $M=1$, \eqref{eq:chain} implies \eqref{eq:rawlow} by monotonicity
of the norms, since
\begin{equation}\label{eq:ordercomparison}
 D_{\rm corr}=5a_\circ+2\ell_\circ<D_0<100D_0=q=p/10 .
\end{equation}
The direct estimate of the composition is essential here. A bound
in terms of $\|\mathfrak f_a\|_{s+p}$ alone would not imply
\eqref{eq:rawlow}. We must also verify that $\mathfrak f_a$ has
finite norm at order $s+q$ even at the largest admissible $s$.
For this purpose use the direct estimate
\eqref{eq:defectdirect} at $u=s+q$, comparing with $(\cW_{\rm lin},0)$,
where all defects vanish. The largest required order of the variables is
\[
 s+q+a_\circ<s+101D_0
 \le s_0+2p+101D_0=s_0+2.101p<s_0+3p .
\]
Thus the endpoint $s=s_0+2p$ is covered. All coefficient norms
needed at intermediate orders in \eqref{eq:chain} are covered by
the same bound. In the extended fixed-order range the requirement
is $s+q+a_\circ<s+p\le s_0+10p$.
Here we use the coefficient formulas directly at order $s+q$,
independently of the stated range of \eqref{eq:defectlip}.
Requiring a defect at $s+p$ at the first
endpoint would leave no derivative for $D_\omega K$.

For $M\ge2$ insert \eqref{eq:defectband} at $u=s+D_{\rm corr}$
in \eqref{eq:chain}, obtaining
\[
 \|\mathfrak u_a\|_s
 \le C_s\gamma_n^{-8}M^{s+D_{\rm corr}+a_\circ},\qquad
 D_{\rm corr}+a_\circ=6d+4\tau+146<D_0 .
\]
In particular $s+D_{\rm corr}+a_\circ<H_*+D_0<h_*$ for $s\le H_*$.
This accounts for all kernel orders, including the extra derivatives
in the substitutions and the final Fourier conversion.
The separate input hypothesis \eqref{eq:kr-data} through $h_*+5$
uses at most $h_*+6$ derivatives of the variables, available by
\eqref{eq:scaledinputs} at the entrance to the stage.
The constants may depend on $H_*$, but the loss is independent
of $H_*$. Since $p>8$ and $0<\gamma_n<1$, the last estimate and
\eqref{eq:defectband} prove \eqref{eq:rawhigh}.

\subsection{Products in the exact remainders}\label{sec:lossproducts}

To prove part 2 of Lemma~\ref{lem:bounds}, we take $M=1$
throughout this subsection. We specify the orders of all the
factors because the remainder of the first correction still
contains an unbounded operator. Let $v=s_0+2a_\circ$. In \eqref{eq:N} we have
$\widetilde e_i=A_\chi^{-1}e_i$, so the product estimate in the vector
norm and \eqref{eq:actionreg}--\eqref{eq:actionT} give
\[
 \begin{aligned}
 \|\cE Tt\|_v
 &\le C\big(\|\widetilde e_1\|_v\|Tt\|_{v+1}
                +\|\widetilde e_0\|_v\|Tt\|_v\big)\\
 &\le C(\|e_1\|_{v+a_\circ}+\|e_0\|_{v+a_\circ})\|t\|_{v+1}.
 \end{aligned}
\]
The derivative acts on the already computed $Tt$. In particular this
estimate uses no order $-1$ matrix norm for $\cE$. Applying $ZV$
costs at most $2a_\circ$ orders, whence
\[
 \|ZV(\cP t+\cE Tt)\|_{s_0}
 \le C\big(\|\cP\|_v+\|e_1\|_{v+a_\circ}+\|e_0\|_{v+a_\circ}\big)
                    \|t\|_{v+1}.
\]
In the other terms of \eqref{eq:Eraw}, $E_\theta h$ and
$D_{\Delta\omega}\Delta K$ require at most one extra derivative
on $E$ and $\Delta K$, respectively. For the Taylor remainder,
write $\delta Z=\Zs(\Delta K)$. The second derivative of
$\bar A P_x$ in the repeated direction $\delta Z$ is
\[
 D_Z^2\bar A[\delta Z,\delta Z]P_x+
                  2D_Z\bar A[\delta Z]\partial_x\delta P .
\]
Replace $\bar A,P$ by $\bar B,V_0$ for the mixed term, and use
$D_Z^2\bar F[\delta Z,\delta Z]$ for the last coefficient. Each
term contains two increments and a coefficient of size $O(\eps)$.
At most one derivative falls on the triple or on an increment. The bound
on $\Delta K$ keeps the segment uniformly bounded through
$s_0+d+6$ in the full parameter norm. Applying the product rule
at $s_0+d+5$, then \eqref{eq:scaleconversion} and the fixed
multiplier bound, yields
\[
  \|\mathcal T\|_{s_0}\le C\eps\|\Delta K\|_{s_0+d+6}^2 .
\]

For \eqref{eq:eraw} put $\delta\omega=\omega^*-\omega^o$ and
$\delta m=m^*-m^o$. One substitution on the outside, one on
$e_1^*$ and the derivative on $u_i$ give
\[
 \|A_\chi(D_{\delta\omega}u_i+g_1\partial_xu_i)\|_{s_0}
 \le C\big(\|\delta\omega\|+\|e_1^*\|_{s_0+2a_\circ}\big)
                                \|u_i\|_{s_0+a_\circ+1}.
\]
Finally the commutator in \eqref{eq:Praw} has multiplier
$\ii(\delta\omega\cdot\ell-\pi\delta m(n_i-n_j))$.
This multiplier costs one Fourier weight, even after taking a
parameter difference. Hence
\[
 \begin{aligned}
 \|\cP_{\rm new}^{\rm raw}\|_{s_0}
 &\le C\big(\|\cP^*\|_{s_0}+\|\Delta r\|_*\big)\|Y_1\|_{s_0}\\
 &\quad+C(\|\delta\omega\|+\|\delta m\|)\|Y_1\|_{s_0+1}.
 \end{aligned}
\]
The scalar and sequence norms in these formulas include the parameter
seminorm. The largest additional order used in the product estimates
is at most $3a_\circ+1<p$. This proves part 2 and completes the proof
of Lemma~\ref{lem:bounds}. \hfill$\square$

\section{Truncation and the nonlinear iteration}\label{sec:iteration}

Each step of the iteration consists of three successive corrections.
The divisors are fixed at the beginning of the step, whereas the
right-hand side of each equation is evaluated after the preceding
correction has been truncated and added. We first prepare initial
data for which all four defects are of order $\rho=\eps^2$ on the
whole amplitude box. The measure estimates in Section~\ref{sec:measure}
will then ensure that the sets of admissible amplitudes remain
nonempty.

\subsection{Choice of scales and order of the construction}
With the exponents in \eqref{eq:exponents} and \eqref{eq:lossparameters},
set
\begin{equation}\label{eq:scales}
 A=1000p,\qquad H_*=100A,\qquad
 N_0=(C_0\rho)^{-1/A},\qquad N_{n+1}=N_n^{3/2}.
\end{equation}
The separation of $p$, $A$ and $H_*$ allows us to absorb the losses
from interpolation and to control the tails of all three corrections.
The constant $C_0$ will be fixed in Lemma~\ref{lem:prep}.

We use a single kernel construction through order $h_*=H_*+2p+10$.
In choosing the constants in \eqref{eq:kr-data} we include both the
bounds of Section~\ref{sec:fixedcoeff} and the bounds for the
prescribed inputs in Section~\ref{sec:preparation}. These inputs are
determined before the kernel equation \eqref{eq:kr-transport} is
solved. We then fix the width $\delta$, the scale factor $\Lambda$
and the threshold $\epsilon_{\rm r}$, in that order, as in
Lemma~\ref{lem:kernel}. We also fix the low-norm neighborhood on which
the changes of variables are invertible. Remark~\ref{rem:lower}
ensures that the kernels used at the finite orders of the preparation
and in the low-norm comparisons agree with those of the full
construction.

\subsection{Preparation on the whole amplitude box}\label{sec:preparation}
At positive amplitude the initial tuple $\cW_0$ differs from the
linear tuple $\cW_{\rm lin}$. We reserve the symbol $K_0$ for the
linear embedding in \eqref{eq:base}. Define
\[
 K_1=T_0^{-1}(\partial_x U_1+D_\alpha U_1),\qquad
 a^{[1]}=\left.\partial_\eps a(\eps,K_0,\alpha)\right|_{\eps=0}.
\]
The formula \eqref{eq:ab} determines $a^{[1]}$ directly. The
coefficients of $\eps$ in $\bar A,\bar B$ are linear in $\Za$.
In $l_j$ the terms of this order are products of
$\partial_{Z_j}\AN_1$ or $\partial_{Z_j}\BN_1$ with a spatial
derivative of a component of $\Za$, together with
$\partial_{Z_j}\FN_2(\Za)$. Hence $a^{[1]}$ has only the angle
labels $\pm e_i$ and is odd under $\cI$. By \eqref{eq:base-tran}
there is a unique zero-mean solution $h_1$ of
\begin{equation}\label{eq:h1}
 (D_\alpha-\partial_x)h_1=-a^{[1]} .
\end{equation}
It is even under $\cI$.

The functions $K_0,K_1,\beta_1,h_1$ are smooth in all variables,
including $b$ on the full box. Put
\[
 s_{\rm pre}=s_0+10p+A,\qquad u_{\rm pre}=s_{\rm pre}+\ell_\circ .
\]
We use bounds on these functions through
$u_{\rm pre}+a_\circ+10<h_*$ in the choice just described.
The kernel estimates in the preparation use the fixed scale $M=1$.
We impose no Fourier support condition at this point. For orders
beyond the fixed-order range of Lemma~\ref{lem:bounds}, we apply
the coefficient formulas of Section~\ref{sec:fixedcoeff},
\eqref{eq:kr-small}, \eqref{eq:scaleconversion} and
\eqref{eq:divisorloss} directly to the prescribed data.

Let $\mathsf S_R$ retain the Fourier coefficients with
$|\ell|_1+|j|\le R$ for functions and with
$|\ell|_1+|n_i-n_j|\le R$ for matrices. It leaves scalars and
diagonal sequences unchanged.

\begin{lemma}[Initial defects]\label{lem:prep}
For each sufficiently large fixed $C_0$ and all sufficiently small
$\eps>0$, there is a tuple $\cW_0=(K,\omega,\beta,h_0,m,G,r)$ on
$\cB$ such that
\begin{align}
 &(\omega,m,r)=(\alpha,1,r^0),\qquad
 \|\cW_0-\cW_{\rm lin}\|_{s_0+10p}\le C_\mu\eps ,
 \label{eq:preinitial}\\
 &\|(K-K_0-\eps K_1,\beta-\eps\beta_1,h_0-\eps h_1)\|_{s_0+10p}
        \le C_\mu\rho,\label{eq:preexpand}\\
 &\|\mathfrak F(\cW_0,\eps)\|_{s_0+9p}\le C_0\rho .
 \label{eq:predef}
\end{align}
Moreover, $\cW_0-\cW_{\rm lin}$ lies in the range of
$\mathsf S_{N_0^{2/3}}$. All estimates include the Lipschitz
seminorm in $b$.
\end{lemma}

\begin{proof}
Start with the untruncated tuple
\[
 \cW^a=(K_0+\eps K_1,\alpha,\eps\beta_1,\eps h_1,1,0,r^0).
\]
Its physical variables are exactly $\Za+\eps\Zb$. In \eqref{eq:physicalerror}
the first equation holds with zero right-hand side, and
\eqref{eq:u1} cancels the coefficient of $\eps$ in the second.
Equations \eqref{eq:b1} and \eqref{eq:h1} likewise cancel the
terms linear in $\eps$ in $e_1$ and $e_0$. Thus $E,e_1,e_0$
are $O_{\Lip}(\eps^2)$ through order $s_0+9p$.

The fourth defect is $\cP^a=\cR^a+\ii\diag r^0$.
Let $\mathfrak D$ retain the diagonal on the complementary
spatial modes and the entire radial block, in both cases at
angle frequency zero. These are exactly the entries on which
the commutator with the linear diagonal operator vanishes.
We claim that
\begin{equation}\label{eq:preavg}
 \|\cP^a\|_{u_{\rm pre}}\le C_\mu\eps,\qquad
 \|\mathfrak D\cP^a\|_{u_{\rm pre}}\le C_\mu\eps^2 .
\end{equation}
The first bound follows from the fixed-order estimates for $\cR$
and its value at the linear tuple. For the second, the constant
radial block vanishes by reversibility. We prove the stronger
assertion that the angular average of the entire complementary
block is $O_{\Lip}(\eps^2)$.

\smallskip
\noindent\emph{Step 1. The kernel data and the two spare derivatives.}
Throughout this proof let
\[
 j=u_{\rm pre}+d+5,\qquad
 \mathbb E_\theta f=(2\pi)^{-d}\int_{\TT^d} f(\theta,\cdot)\,\dd\theta .
\]
Write $O_l(\xi)$ for a bound $C_l\xi$ in $C^l$ including the
Lipschitz seminorm in $b$. For kernels we use the closed strip,
and for $J_h$ the maximum of the two closed half-strip norms.
The extra $d+5$ derivatives in $j$ will be used only at the
final passage to the matrix norm.

At $\cW^a$ the data in \eqref{eq:Ld} satisfy
\[
 (c-1,g,a,b_{\rm r},P-P^0,Q)=
 \eps(c^{[1]},g^{[1]},a^{[1]},b^{[1]},P^{[1]},Q^{[1]})
       +O_{j+2}(\eps^2).
\]
Every first variation on the right has only the angle labels
$\pm e_i$. Indeed, each term linear in $\eps$ in
\eqref{eq:jetlin} and $S_1-I$ has one factor from $\Za$ or its
derivatives. The fixed multipliers, reflections, differentiation
and the parity projections preserve this set of labels.
The correction $\eps K_1$ enters only at second order, since
the linearized operator at $\eps=0$ is independent of the embedding.
Taylor's formula with integral remainder gives the stated estimate
also for differences in $b$. In particular,
\[
 \mathbb E_\theta b_{\rm r},\quad \mathbb E_\theta Q,\quad
 \mathbb E_\theta(P-P^0)=O_{j+2}(\eps^2).
\]
The same coefficient formulas yield
$(b_{\rm r},Q)=O_{j+7}(\eps)$ and bounded data $\mathfrak d$
through order $j+7$, using at most $j+8$ derivatives of the
prescribed variables. Applying \eqref{eq:kr-small} with $s=j+2$
gives
\begin{equation}\tag{\ref*{eq:preavg}a}\label{eq:prepker}
          J_h,H,U_h,V_h,W_h=O_{j+2}(\eps).
\end{equation}
We will use one derivative to freeze the transport equation and
the other to control a parameter difference in the spatial
substitution. In particular, we keep the full estimate
\eqref{eq:prepker} even after estimating the angular average in a
weaker norm.

\smallskip
\noindent\emph{Step 2. Direct averaging of the kernel equation.}
The kernel $P^0$ of the linear problem need not be small.
The two products involving $P^0$ must therefore be retained in
the equation for the mean. We derive this equation directly from
\eqref{eq:kr-transport}, without differentiating the solution map
of the kernel problem.

In Steps~2 and~3 we use the strip coordinates $Y=(\theta,z)$ and
$t=x-z$ of Section~\ref{sec:kernel}. To distinguish the coefficient in
\eqref{eq:kr-transport} from the exponent in \eqref{eq:scales},
write
\[
 A_{\rm k}=c(\theta,z+t)+c^r(\theta,z),\qquad
 A_{\rm k,0}=A_{\rm k}(Y,0),\qquad
 v=-A_{\rm k}^{-1}(\alpha,c^r(\theta,z)).
\]
Put
\[
 v^0=-\tfrac12(\alpha,1),\qquad
 \mathcal T_0=\partial_t+v^0\cdot\partial_Y,\qquad
 \mathcal L_{\rm k}H=\tfrac12\big(P^0H-H(P^0)^r\big).
\]
For every product we extend $H=\psi_\delta J_h$ by zero to the
whole circle before integration. With
\[
 D_{\rm k}=\partial_z c^r(\theta,z)+a(\theta,z+t)-a^r(\theta,z),
 \qquad B=b_{\rm r}+Q ,
\]
where $b_{\rm r}$ acts by multiplication, define
\[
 \mathcal N_{\rm k}(H)=
      D_{\rm k}H+(P-P^0)H-H(P-P^0)^r-HB^rH .
\]
Here $D_{\rm k}$ multiplies the kernel pointwise, as does
$A_{\rm k}^{-1}$ below. Products involving $P$, $P^0$ or $B^r$
denote composition in the spatial variable. In particular,
$\Phi_{\mathfrak d}(H)=Q+2\mathcal L_{\rm k}H+\mathcal N_{\rm k}(H)$.
On the two half strips, \eqref{eq:kr-transport} becomes
\begin{equation}\tag{\ref*{eq:preavg}b}\label{eq:prepfrozen}
 \begin{aligned}
 \mathcal T_0 J_h&=\mathcal L_{\rm k}H+\tfrac12 Q+F_2,\\
 J_h(Y,0\pm)&=\pm\tfrac14 b_{\rm r}+g_{2,\pm},
 \end{aligned}
\end{equation}
with the exact remainders
\[
 \begin{aligned}
 F_2={}&-(v-v^0)\cdot\partial_Y J_h
       +(A_{\rm k}^{-1}-\tfrac12)\Phi_{\mathfrak d}(H)
       +\tfrac12\mathcal N_{\rm k}(H),\\
 g_{2,\pm}={}&\pm b_{\rm r}\big((2A_{\rm k,0})^{-1}-\tfrac14\big).
 \end{aligned}
\]

We check that $F_2,g_{2,+},g_{2,-}=O_{j+1}(\eps^2)$.
By Step~1 the differences $v-v^0$ and $A_{\rm k}^{-1}-1/2$
are $O_{j+2}(\eps)$. The derivative in the first product of
$F_2$ leaves $\partial_YJ_h=O_{j+1}(\eps)$ by
\eqref{eq:prepker}. The coefficient $D_{\rm k}$ is
$O_{j+1}(\eps)$, since $\partial_z c^r$ costs one derivative.
In the next two products of $\mathcal N_{\rm k}$ the factors
$P-P^0$ and $H$ are both $O_{j+2}(\eps)$. The last product
contains two copies of $H$ and a bounded operator $B^r$.
Using \eqref{eq:kr-algebra} at the fixed scale gives
\[
 \mathcal N_{\rm k}(H)=O_{j+1}(\eps^2),\qquad
 \Phi_{\mathfrak d}(H)=O_{j+1}(\eps).
\]
Finally $A_{\rm k,0}=2+O_{j+2}(\eps)$, which gives the trace
estimate. All these bounds hold in the full parameter norm.
For instance, the difference of the first product of $F_2$
at $b$ and $b'$ is, up to sign,
\[
 \big(v(b)-v(b')\big)\cdot\partial_YJ_h(b)
 +(v(b')-v^0)\cdot\partial_Y\big(J_h(b)-J_h(b')\big).
\]
Each summand is bounded in $C^{j+1}$ by
$C\eps^2|b-b'|$. The same two-factor estimate applies, in the
indicated order, to the integral products.

Let $\mathcal S_0(f,g)$ solve $\mathcal T_0 U=f$ on the two half
strips with traces $g=(g_+,g_-)$. Explicitly, on either side of zero,
\[
 (\mathcal S_0(f,g))(Y,t)=
 g_\pm(Y-tv^0)+\int_0^t f\big(Y-(t-s)v^0,s\big)\,\dd s .
\]
Define $\mathcal G_0 J=\mathcal S_0(\mathcal L_{\rm k}(\psi_\delta J),0)$,
with the extension convention above. In the fixed norm
\eqref{eq:kr-norm} on the pair of half strips,
\[
 \|\mathcal G_0\|_{\mathcal Z_{j+1}\to\mathcal Z_{j+1}}\le\tfrac14,
 \qquad \|(I-\mathcal G_0)^{-1}\|\le\tfrac43 .
\]
Indeed, the two summands of $\mathcal L_{\rm k}$ occur in the
separate bounds used to choose $\delta$ in Section~\ref{sec:kernel},
evaluated at the linear data. The factor that makes their sum
small is the width of the strip.

Write $\overline J=\mathbb E_\theta J_h$. The operators
$\mathcal S_0$ and $\mathcal L_{\rm k}$ commute with angular averaging,
since $v^0$ is constant and $P^0$ is independent of $\theta$.
Multiplication by $\psi_\delta$ and extension by zero commute with
averaging as well. Applying $\mathbb E_\theta$ to the solution
formula for \eqref{eq:prepfrozen} therefore gives
\begin{equation}\tag{\ref*{eq:preavg}c}\label{eq:prepmean}
 (I-\mathcal G_0)\overline J=\mathcal S_0(\overline f,\overline g),
 \qquad
 \begin{aligned}
 \overline f&=\tfrac12\mathbb E_\theta Q+\mathbb E_\theta F_2,\\
 \overline g_\pm&=\pm\tfrac14\mathbb E_\theta b_{\rm r}
                       +\mathbb E_\theta g_{2,\pm}.
 \end{aligned}
\end{equation}
Both data on the right are $O_{j+1}(\eps^2)$. In deriving this
identity we averaged the variable-coefficient products as a whole.
Only the fixed linear terms were brought outside the average.

Neither $\mathcal S_0$ nor $\mathcal G_0$ depends on $b$. Hence
$\overline J(b)-\overline J(b')$ satisfies \eqref{eq:prepmean}
with the corresponding differences of the data on the right. By
\eqref{eq:kr-linear}, the inverse bound above and equivalence of
the scaled and ordinary norms at this fixed scale, we obtain
\[
 \|\mathbb E_\theta J_h\|_{C^{j+1}}^{\Lip}
 +\|\mathbb E_\theta H\|_{C^{j+1}}^{\Lip}\le C_\mu\eps^2 .
\]

\smallskip
\noindent\emph{Step 3. From the mean of $J_h$ to that of the conjugated kernel.}
The decomposition of $\Phi_{\mathfrak d}$ and Step~2 imply
$\mathbb E_\theta\Phi_{\mathfrak d}(H)=O_{j+1}(\eps^2)$.
To take the average in \eqref{eq:kr-resid}, write
\[
 \mathbb E_\theta(A_{\rm k}J_h)
 =2\overline J+\mathbb E_\theta\big((A_{\rm k}-2)J_h\big)
 =O_{j+1}(\eps^2).
\]
The cutoff and its derivative are independent of $\theta$.
Consequently $E_h=O_{j+1}(\eps)$ and
$\mathbb E_\theta E_h=O_{j+1}(\eps^2)$ as globally regular kernels.
These estimates hold across the cut because both summands in
\eqref{eq:kr-resid} vanish for $|t|<\delta/3$. They are unchanged
by reflecting the input.

In \eqref{eq:kr-output} the two terms $BH^r$ and
$(T_h^{-1}-I)E_hR$ are $O_{j+1}(\eps^2)$ before averaging, by
\eqref{eq:prepker} and the product estimates of Section~\ref{sec:kernel}.
It follows that $W_h=E_hR+O_{j+1}(\eps^2)$. With
$B_1=\mathcal K_1-P^0=P-P^0+W_h$, we have proved
\begin{equation}\tag{\ref*{eq:preavg}d}\label{eq:prepB}
 \|B_1\|_{C^{j+2}}^{\Lip}\le C_\mu\eps,\qquad
 \|\mathbb E_\theta B_1\|_{C^{j+1}}^{\Lip}\le C_\mu\eps^2 .
\end{equation}
The first estimate comes directly from Step~1. The argument for
the mean uses one fewer derivative.

\smallskip
\noindent\emph{Identification of the first variation.}
For completeness, the cancellation in \eqref{eq:prepB} can also
be seen at the level of individual angle labels. The same fixed
inverse determines a unique pair $J^{[1]}$ by
\[
 \begin{aligned}
 \mathcal T_0 J^{[1]}&=\tfrac12 Q^{[1]}+\mathcal L_{\rm k} H^{[1]},
 & H^{[1]}&=\psi_\delta J^{[1]},\\
 J^{[1]}(Y,0\pm)&=\pm b^{[1]}(\theta,z)/4 .
 \end{aligned}
\]
Commutation with angle translations shows that $J^{[1]}$ has only
the labels $\pm e_i$. Subtract $\eps$ times this equation, including
its traces, from \eqref{eq:prepfrozen}. With
$R_J=J_h-\eps J^{[1]}$ one obtains
\[
 \begin{aligned}
 (I-\mathcal G_0)R_J &=\mathcal S_0(f_R,g_R),\\
 f_R&=\tfrac12(Q-\eps Q^{[1]})+F_2,\qquad
 g_{R,\pm}=\pm\tfrac14(b_{\rm r}-\eps b^{[1]})+g_{2,\pm}.
 \end{aligned}
\]
Step~2 gives $R_J=O_{j+1}(\eps^2)$. In particular, \eqref{eq:kr-resid}
gives the explicit first-order kernel
\[
 E_h^{[1]}=(1-\psi_\delta)
       \big(Q^{[1]}+P^0H^{[1]}-H^{[1]}(P^0)^r\big)
       -2\psi_\delta'J^{[1]} .
\]
It vanishes near the cut. Thus
$B_1=\eps(P^{[1]}+E_h^{[1]}R)+O_{j+1}(\eps^2)$,
and the coefficient of $\eps$ has zero angular mean.

\smallskip
\noindent\emph{Step 4. The spatial substitution.}
At $\cW^a$ we have $\chi(x)=x+\eps\beta_1(x)$ and $h_0=\eps h_1$,
with the angle suppressed. Put $x=z+t$ on the closed strip.
By the inverse-lift estimates of Section~\ref{sec:fixedcoeff},
$\zeta(x)=x-\eps\beta_1(x)+O_{j+3}(\eps^2)$. Indeed,
$\zeta-x=-\eps\beta_1\circ\zeta$ first gives
$\zeta-x=O_{j+3}(\eps)$, and substitution in the same identity
gives the expansion, since $\beta_1$ is a prescribed smooth function.
In the formula for $\mathcal K_2$ following \eqref{eq:full}, set
\[
 \begin{aligned}
 \Phi(\theta,z,t)
    &=\big(\theta,\zeta(z),\zeta(z+t)-\zeta(z)\big)=I+\Delta,\\
 w(\theta,z,t)
    &=\exp\big(\eps h_1(\zeta(z))-\eps h_1(\zeta(x))\big)\zeta_x(z).
 \end{aligned}
\]
Then $\Delta,w-1=O_{j+2}(\eps)$. Each map $I+s\Delta$,
$0\le s\le1$, preserves the strip and each boundary face.
Denote the kernel of $P^0$ on this strip by $p^0(t)$.
Writing $B_1$ in the same coordinates, we have
$\mathcal K_2^\sharp=w\big((p^0+B_1)\circ\Phi\big)$.

For the term involving $B_1$ use
\[
 B_1\circ\Phi-B_1
       =\int_0^1 \big(DB_1\circ(I+s\Delta)\big)\Delta\,\dd s.
\]
A parameter difference on $DB_1$ requires $j+1$ derivatives of
the difference of $B_1$. A difference on the evaluation point may
require $j+2$ derivatives of $B_1$ itself. The first estimate in
\eqref{eq:prepB} covers both terms. A difference on the last
factor $\Delta$ also leaves a product of two small factors.
Thus $w(B_1\circ\Phi)=B_1+O_j(\eps^2)$.

For the fixed kernel $p^0$, Taylor expansion on the closed strip gives
\[
 \begin{aligned}
 w(p^0\circ\Phi)&=p^0+\eps K_{\rm lift}^{[1]}+O_j(\eps^2),\\
 K_{\rm lift}^{[1]}
 &=p^0(t)\big(h_1(z)-h_1(x)-\partial_x\beta_1(z)\big)\\
 &\quad +(p^0)'(t)\big(\beta_1(z)-\beta_1(x)\big).
 \end{aligned}
\]
The two traces are taken separately. The functions $h_1$ and
$\beta_1$ have zero angular mean at each spatial point, so
$\mathbb E_\theta K_{\rm lift}^{[1]}=0$. Combining the last two
calculations with \eqref{eq:prepB} gives
\[
 \mathcal K_2-P^0=O_j(\eps),\qquad
 \mathbb E_\theta(\mathcal K_2-P^0)=O_j(\eps^2).
\]

\smallskip
\noindent\emph{Step 5. Compression and the normal frame.}
We return to the normal space $Y$ of Section~\ref{sec:frame}.
Let $\Pi_z$ be the projection in $Y$ onto the complementary
spatial modes, write $V_z=\Pi F_f\Pi$ on these modes, and set
$C_z z=C(0,z)$. Since $V$ is block diagonal and
$\Pi P^0\Pi=-\ii\diag_{i\in\cJ}r_i^0$, Proposition~\ref{prop:normal}
and \eqref{eq:normalrows} give
\[
 \Pi_z\cP^a\Pi_z
 =\Pi(\mathcal K_2-P^0)\Pi
   -V_z^{-1}\Pi K_\theta C_z V_z+V_z^{-1}\mathcal Q_f .
\]
Here each term is evaluated at $\cW^a$. Both $\Pi K_\theta$
and $C_z$ vanish at the linear tuple. By the fixed-order estimates
they are $O_{j+2}(\eps)$ as columns and rows. The same holds for
each of the four factors in
\[
 \mathcal Q_f=(\Pi F_fP_f)(P_fL_f\Pi)
                         -(\Pi\cL P_f)(P_fF_f\Pi).
\]
Indeed, at the linear tuple $F_f=I$ and the spatial operators are
diagonal. Estimating these factors requires substitutions or their
adjoints only on fixed smooth modes. In particular, no smallness
of the translation operator minus the identity on $L^2$ is used.
The estimates for $V_z^{-1}$ on columns and $V_z^\dagger$ on rows
preserve their factors of $\eps$ at order $j$. Both finite-rank
terms in the complementary block are therefore $O_j(\eps^2)$
before averaging. The radial and mixed blocks are $O_j(\eps)$
by their vanishing at the linear tuple.

We now apply Lemma~\ref{lem:matrix} and \eqref{eq:scaleconversion}
once, at $M=1$. As $j=u_{\rm pre}+d+5$, Step~4 and the block
identity give
\begin{equation}\tag{\ref*{eq:preavg}e}\label{eq:prepblock}
 \|\cP^a\|_{u_{\rm pre}}\le C_\mu\eps,\qquad
 \big\|\mathbb E_\theta(\Pi_z\cP^a\Pi_z)\big\|_{u_{\rm pre}}
            \le C_\mu\eps^2 .
\end{equation}
These are the full parameter norms of matrices of order $-1$.
Extraction of the constant diagonal is bounded in this norm.
Since the constant radial block vanishes, \eqref{eq:prepblock}
implies \eqref{eq:preavg}. Even if we use the full loss of ten
derivatives from Section~\ref{sec:fixedcoeff} for the factors at
order $j+2$, the required order is at most
$j+12=u_{\rm pre}+d+17<u_{\rm pre}+a_\circ+10$.

\smallskip
\noindent\emph{Step 6. Preliminary conjugation and truncation.}
Keep $r=r^0$ and write $\cD_{\rm lin}=D_\alpha-\ii\diag\nu^0$ on $Y$.
Solve
\[
 [\cD_{\rm lin},G^a]=-(I-\mathfrak D)\cP^a,\qquad
 \mathfrak D G^a=0 .
\]
Lemma~\ref{lem:base} and \eqref{eq:divisorloss} give
$\|G^a\|_{s_{\rm pre}}\le C_\mu\eps$, since
$u_{\rm pre}-s_{\rm pre}=\ell_\circ$. The symmetries follow as in
\eqref{eq:step3}. Replacing $G=0$ by $G^a$ leaves the first three
defects unchanged and transforms the fourth into
\[
 \cP^a+[\cD_{\rm lin},G^a]+\cP^aG^a
                =\mathfrak D\cP^a+\cP^aG^a .
\]
By \eqref{eq:preavg} and Lemma~\ref{lem:matrix} this is
$O_{\Lip}(\eps^2)$ at order $s_0+9p$. The frequencies used for the
first division in the iteration are still the linear frequencies.

Denote the resulting tuple by $\cW^b$ and set
$\cW_0=\cW_{\rm lin}+\mathsf S_{N_0^{2/3}}(\cW^b-\cW_{\rm lin})$.
Since $s_{\rm pre}-(s_0+10p)=A$, the Fourier weights give
\[
 \|\cW_0-\cW^b\|_{s_0+10p}
 \le C_\mu\eps N_0^{-2A/3}
 =C_\mu\eps(C_0\rho)^{2/3}=o(\rho)
\]
for fixed $C_0$. By \eqref{eq:defectlip} the change in the
defects at order $s_0+9p$ is also $o(\rho)$. Choose $C_0$ larger
than twice the constant in the untruncated defect bound and then
decrease $\eps$ to absorb the tail. This proves
\eqref{eq:preinitial}--\eqref{eq:predef}.
\end{proof}

\subsection{Nested sets and successive cutoffs}

Choose $\rho$ small enough that
\begin{equation}\label{eq:growth}
 N_0\ge 2+\max_i j_i,\qquad \gamma_n^{-1}\le N_n^2\quad(n\ge0).
\end{equation}
A single choice of $N_0$ suffices for the second inequality since
$2\log N_n=2(3/2)^n\log N_0$ dominates
$n\log2+\log(1/\gamma)$ uniformly in $n$ for large $N_0$.

Set $\cB_0=\cB$ and take $\cW_0$ from Lemma~\ref{lem:prep}.
Given $\cW_n$ on $\cB_n$, let $\cB_{n+1}$ consist of the amplitudes
in $\cB_n$ for which \eqref{eq:tran} and \eqref{eq:mel} hold at
$\cW_n$. Each inequality defines a relatively closed set by
Lipschitz continuity. Thus $\cB_{n+1}$ is compact by induction. Lemma~\ref{lem:base} and the
choice of $\gamma$ imply $\cB_1=\cB$. Perform all corrections at
step $n$ only on $\cB_{n+1}$. The data $\cW_{n+1}$ are then defined
there before any test with index $n+1$.

At a step with $N=N_n$ put
\begin{equation}\label{eq:cutoffs}
 a'_0=2/3,\qquad a'_1=3/4,\qquad a'_2=5/6,\qquad a'_3=1,
 \qquad \mathsf S^{(j)}=\mathsf S_{N^{a'_j}} .
\end{equation}
Perform the updates in the following order.
\begin{enumerate}
\item Add $\mathsf S^{(1)}\Delta K$ and $\Delta\omega$ from
\eqref{eq:step1}. Recompute the two scalar defects.
\item Add $\mathsf S^{(2)}\Delta\beta$,
$\mathsf S^{(2)}\Delta h_0$ and $\Delta m$ from \eqref{eq:step2}.
Recompute the normal matrix defect.
\item Add $\mathsf S^{(3)}(TY_1)$ and $\Delta r$ from
\eqref{eq:step3}. Projecting the product $TY_1$ is important because
$T$ may itself have nonzero Fourier bandwidth.
\end{enumerate}
The projections preserve reality, reversibility and the zero
spatial mean of $K$. The matrix projection bounds the index
difference, allowing infinitely many entries on a fixed diagonal.

\subsection{Closing one step}
\begin{proposition}\label{prop:step}
Suppose that $\cW_n-\cW_{\rm lin}$ lies in the range of
$\mathsf S^{(0)}$ and that its norm at order $s_0+3p$ is at most
half the radius of the prescribed low-norm neighborhood. Assume
also that
$\|\mathfrak F(\cW_n,\eps)\|_{s_0}\le N^{-A}$.
On $\cB_{n+1}$ the three stages are defined and
\begin{align}
 \|\mathfrak F(\cW_{n+1},\eps)\|_{s_0}
     &\le N^{-3A/2}=N_{n+1}^{-A},\label{eq:nextdefect}\\
 \|\cW_{n+1}-\cW_n\|_{s_0+3p}&\le C N^{-A+51p}.
 \label{eq:increment}
\end{align}
The new support bound is $N=N_{n+1}^{2/3}$. The estimates are
uniform in the step index once $N_0$ is sufficiently large.
\end{proposition}
\begin{proof}
At the beginning of stage $j\in\{1,2,3\}$, both the current
deviation and the deviation at the beginning of the step have
bandwidth at most $M=N^{a'_{j-1}}$. For $s\le h$, the Fourier
weights give
\begin{equation}\label{eq:smoothing}
 \|(I-\mathsf S_R)v\|_s\le R^{s-h}\|v\|_h,\qquad
 \|\mathsf S_R v\|_h\le(1+R)^{h-s}\|v\|_s .
\end{equation}
For diagonal sequences the tail is zero and the norm is independent
of the order. The same inequalities apply to parameter differences.

\smallskip
\noindent\emph{Tails of the untruncated corrections.}
For any untruncated increment $\Delta$ at stage $j$, the bandwidth
bound \eqref{eq:rawhigh}, together with \eqref{eq:growth} and
\eqref{eq:smoothing}, gives
\begin{align}
 \|(I-\mathsf S^{(j)})\Delta\|_{s_0+3p}
 &\le C N^{-a'_j(H_*-s_0-3p)+2p+a'_{j-1}(H_*+p)}
       \notag\\
 &\le C N^{-H_*/12+7p}\le N^{-3A} .
 \label{eq:tail}
\end{align}
Indeed, the coefficient of $H_*$ in the exponent is
$-(a'_j-a'_{j-1})\le-1/12$, and
$a'_j(s_0+3p)+(2+a'_{j-1})p<7p$ since $s_0<p$. We need a strictly
larger cutoff at each stage because the preceding update determines
the bandwidth of the new input.

\smallskip
\noindent\emph{Low norms and interpolation.}
Set $B_j=-A+20(j-1)p$. As our induction hypothesis at stage
$j$, assume that the sum of the norms at order $s_0$ of the
defects still to be corrected is at most $N^{B_j}$. This is
the hypothesis of the proposition for $j=1$. The corresponding
sum at order $H_*$ is at most $C N^{H_*+p}$ by \eqref{eq:rawhigh}.
For any such tuple $v$ weighted H\"older interpolation gives
\[
 \|v\|_{s_0+2p}
 \le C\|v\|_{s_0}^{1-\xi}\|v\|_{H_*}^{\xi},\qquad
 \xi=\frac{2p}{H_*-s_0}.
\]
In the matrix norm the supremum along each diagonal is taken before
the weighted sum, so the interpolation is the same as for a sequence
of nonnegative numbers. Apply it also to each difference quotient
and then take the supremum over the pair. It follows that
\begin{equation}\label{eq:interpolated}
 \|v\|_{s_0+2p}
 \le C N^{B_j+\xi(H_*+p-B_j)}\le N^{B_j+5p}.
\end{equation}
Indeed $s_0<p$, $-B_j\le A$ and $H_*=100A$ give
\[
 \xi(H_*+p-B_j)\le
 2p\,\frac{H_*+p+A}{H_*-p}<3p .
\]
The remaining $2p$ in the exponent absorbs the fixed constant.
We apply \eqref{eq:rawlow} at $s=s_0+p$. The required defect
order is $s+q=s_0+11p/10$, which is covered by
\eqref{eq:interpolated}. Since $\gamma_n^{-8}\le\gamma_n^{-p}$,
\eqref{eq:growth} gives
\begin{equation}\label{eq:lowinc}
 \|\mathfrak u_j\|_{s_0+p}\le C N^{B_j+7p}\le N^{B_j+9p}.
\end{equation}
This bound includes the intermediate solutions that occur in the
exact remainder formulas.

\smallskip
\noindent\emph{Comparison before and after truncation.}
Apply the second inequality of \eqref{eq:smoothing} to the
low-frequency part of the raw increment and \eqref{eq:tail} to
its high-frequency part. We obtain
\begin{equation}\label{eq:bothinc}
 \|\Delta\|_{s_0+3p}
 \le C N^{2p+B_j+9p}+N^{-3A}.
\end{equation}
The same bound holds for the truncated increment. Hence both
updated tuples lie in the neighborhood of Lemma~\ref{lem:bounds}.
For the untruncated tuple we need only the low-order kernel
construction. By Remark~\ref{rem:lower} it agrees with the high-order
construction on their common domain. Since the two tuples differ
by the tail in \eqref{eq:tail}, their defects differ by at most
$C N^{-3A}$ at order $s_0$ by \eqref{eq:defectlip}. This comparison
requires no smallness of the raw increment at order $H_*$.

For $j<3$, \eqref{eq:defectlip} and \eqref{eq:lowinc} bound the
sum of the norms of the remaining defects at order $s_0$ by
$N^{B_j}+C N^{B_j+9p}\le N^{B_{j+1}}$. This proves the induction
hypothesis for the next stage.

For the defects corrected at the current stage we use
\eqref{eq:Eraw}, \eqref{eq:eraw} or \eqref{eq:Praw}, respectively.
Every term has at least two small factors. A previously updated scalar difference
has the bound from its own stage. In particular the commutator uses
only $\omega^*-\omega^o$ and $m^*-m^o$ from earlier stages.
By \eqref{eq:interpolated} and \eqref{eq:lowinc}, each small
factor is bounded at order $s_0+p$ by $N^{B_3+9p}=N^{-A+49p}$
before differentiation and composition. Part~2 of
Lemma~\ref{lem:bounds} accounts for these operations in passing to
order $s_0$. Adding the truncation errors, we bound the sum of the
norms of the final defects by
\[
 C N^{-2A+98p}+C N^{-3A}\le N^{-3A/2}.
\]
Later stages leave the previously treated equations unchanged.
Summing \eqref{eq:bothinc} over the three stages gives \eqref{eq:increment}.
The support follows from \eqref{eq:cutoffs}.
\end{proof}

By Lemma~\ref{lem:prep} the initial deviations lie within one
quarter of the fixed neighborhood. Since for every fixed $a>0$
\begin{equation}\label{eq:tailseries}
 \sum_{l\ge n} N_l^{-a}\le 2N_n^{-a}
\end{equation}
for $N_0$ sufficiently large, the sum of \eqref{eq:increment}
stays within another quarter of the fixed neighborhood. Indeed consecutive terms
in \eqref{eq:tailseries} have ratio at most $N_0^{-a/2}$.
This closes the induction, including the neighborhood requirement.
All comparisons on nested sets are made after restriction to the
smaller set.

\subsection{A sharper estimate at the first step}
At $n=0$, \eqref{eq:increment} bounds the correction by a constant
times $(C_0\rho)^{1-51p/A}=(C_0\rho)^{0.949}$. This is too large to
determine an order-$\rho$ frequency shift. We recover the missing
power by using the extra regularity of the initial data.

\begin{lemma}\label{lem:first}
For each $n\ge1$, on $\cB_n$ before imposing the tests at that step,
\begin{equation}\label{eq:sharp}
 \|\cW_n-\cW_0\|_{s_0+3p}\le C_\mu\rho,\qquad
 \|\mathfrak F(\cW_n,\eps)\|_{s_0}\le C_\mu\rho^2.
\end{equation}
Here and below $C_\mu$ can also depend on the fixed modes,
regularity and box.
\end{lemma}
\begin{proof}
At step zero all denominators use $\omega=\alpha$, $m=1$, $r=r^0$.
Since $\gamma$ is fixed, we can apply the extended fixed-order
estimates of Lemma~\ref{lem:bounds} at successively lower orders.
\begin{enumerate}
\item By \eqref{eq:preinitial} and \eqref{eq:predef} the prepared
deviations are small through $s_0+10p$ and the defects are
$O_\mu(\rho)$ at $s_0+9p$.
The first raw increment has this size at $s_0+8p$ by
\eqref{eq:rawlow}. Fourier truncation preserves the bound.
\item The new deviations are at most one through $s_0+8p$ for
small $\rho$. Compare with $(\cW_0,\eps)$ in \eqref{eq:defectlip}
to estimate the two scalar defects by $C_\mu\rho$ at $s_0+7p$.
The second increment is $O_\mu(\rho)$ at $s_0+6p$.
\item Recompute $\cP$ and apply the same two estimates at $s_0+5p$
and $s_0+4p$, respectively. The third truncated increment is
$O_\mu(\rho)$ at $s_0+4p$.
\end{enumerate}
These bounds include differences in $b$. At each application the
preceding estimate supplies the required bound at order $s+p$.
The projections have norm at most one at each fixed order, so
the constants are independent of $N_0$.
By \eqref{eq:increment} and \eqref{eq:tailseries} the subsequent
increments through step $n-1$, restricted to $\cB_n$, sum at order
$s_0+3p$ to at most
\[
 C_\mu N_1^{-A+60p}=C_\mu (C_0\rho)^{(3/2)(1-60p/A)}
 =O_\mu(\rho^{1.41}).
\]
This proves the first assertion.

At step zero the same decreasing-order estimates control all
intermediate solutions and every defect at its own stage by
$C_\mu\rho$ at order $s_0+p$. Each term in \eqref{eq:Eraw},
\eqref{eq:eraw} and \eqref{eq:Praw} therefore has norm at most
$C_\mu\rho^2$ at $s_0$ by the product part of Lemma~\ref{lem:bounds}.
At each stage the difference between the defects before and after
truncation is at most
$C_\mu N_0^{-3A}=C_\mu(C_0\rho)^3$ by \eqref{eq:tail} and
\eqref{eq:defectlip}. Later stages preserve earlier equations.
This proves the second assertion at $n=1$ on the entire box.
For $n\ge2$ it follows directly from
$N_n^{-A}\le N_2^{-A}=(C_0\rho)^{9/4}$.
\end{proof}

The two bounds in \eqref{eq:sharp} serve different purposes.
The first controls the change in the normal frequencies at order
$\rho$. For the frequency expansion with a cubic remainder the
general defect bound $O(\rho^{3/2})$ at $n=1$ would suffice. The
second bound in \eqref{eq:sharp} gives the fourth-order remainder
for equations that are odd in the unknown.

\section{The normalized twist and exclusion of amplitudes}\label{sec:measure}

We estimate the measure of the excluded set in the squared
amplitudes $b$. To determine which parameters to retain at step $n$,
we need the frequency shifts on all of $\cB_n$ before defining
$\cB_{n+1}$. We therefore derive the expansions directly from the
approximate invariance equation.

\subsection{Projection of the approximate invariance equation}
\begin{lemma}\label{lem:twist}
Uniformly in $n\ge1$, the data on $\cB_n$ at the beginning of
step $n$ satisfy
\begin{align}
 \omega_i&=\alpha_i+\frac{\rho}{2\alpha_i}(\Mt b)_i+
                   O_{\Lip}(\eps^3),\label{eq:wexp}\\
 m&=1+\rho\st^\tr b+O_{\Lip}(\eps^3),\qquad
              \|r/m-r^0\|_*\le C_\mu\rho,\label{eq:mexp}\\
 \frac{\omega}{m}&=\alpha+\rho Wb+O_{\Lip}(\eps^3).
                 \label{eq:normtwist}
\end{align}
\end{lemma}
\begin{proof}
We suppress the step index $n$. Lemmas~\ref{lem:prep}
and~\ref{lem:first} give
\[
 \Zs(K)=\Za+\eps\Zb+O_{\Lip(C^{r_*})}(\rho),\quad
 \beta=\eps\beta_1+O_{\Lip(C^{r_*})}(\rho),\quad
 \|r-r^0\|_*\le C_\mu\rho .
\]
Since $[U_1]_i=0$, we have $[U]_i=a_i+O_{\Lip}(\rho)$. The box
$\cB$ is bounded away from the coordinate hyperplanes, so the
reciprocal of $[U]_i$ has uniformly bounded Lipschitz norm on
$\cB_n$. In \eqref{eq:physicalerror} the residual
$R_E=(T_0 E)_o+D_\omega\partial_x^{-1}(T_0 E)_e$ is
$O_{\Lip(C^0)}(\rho^2)$ by \eqref{eq:sharp}, which provides the
one angle derivative needed here. Projecting onto the $i$th
fundamental harmonic and keeping the velocity component of $\Zs(K)$
in the nonlinearity gives
\begin{equation}\label{eq:projected}
 \omega_i^2=\alpha_i^2+
       \frac{[\Nz_\eps[\Zs(K)]]_i-[R_E]_i}{[U]_i}.
\end{equation}
Since $\Nz_\eps$ involves only one spatial derivative of its
argument, Taylor's formula in $C^0$, applied also to parameter
differences, yields
\[
 \Nz_\eps[\Zs(K)]=
  \eps N_2[\Za]+\rho\big(N_3[\Za]+DN_2[\Za]\Zb\big)
       +O_{\Lip(C^0)}(\eps^3).
\]
The quadratic term has no fundamental angle harmonic. Hence, by
\eqref{eq:twistdef}, the numerator in \eqref{eq:projected} is
$\rho a_i(\Mt b)_i+O_{\Lip}(\eps^3)$. Dividing by $[U]_i$ and
taking the positive square root proves \eqref{eq:wexp}.

Averaging the equation for $e_1$ in \eqref{eq:defects} over the
angles and space gives the exact identity
\begin{equation}\label{eq:speed}
 m=\av c+\av{(c-1)\beta_x}+\av{e_1}.
\end{equation}
Here $c=1+\eps c_1+\rho c_2+O_{\Lip(C^0)}(\eps^3)$,
$\av{c_1}=0$ and $\av{e_1}=O_{\Lip}(\rho^2)$. The leading term
of $\av{(c-1)\beta_x}$ is $\rho\av{c_1\partial_x\beta_1}$.
Together with \eqref{eq:twistdef} this gives the expansion of $m$
in \eqref{eq:mexp}. The sequence estimate follows from
$r/m-r^0=(r-r^0)/m+(1/m-1)r^0$ and \eqref{eq:base-tail}.
Dividing \eqref{eq:wexp} by $m$ now gives \eqref{eq:normtwist}.

If $\AN,\BN$ are even in $z$ and $\FN$ is odd in $z$, then
$K_1$ and $\beta_1$ vanish. In this case the expansions of the
nonlinearity and the speed at a fixed triple contain only even
powers of $\eps$. The $O_{\Lip}(\rho)$ correction to the triple
first enters at order $\eps^2\rho$. Thus the Taylor remainders
in the frequency and speed expansions are $O_{\Lip}(\eps^4)$.
\end{proof}

\subsection{From the linear gap to the amplitude estimate}
Fix $n\ge1$ and write $\Omega=\omega/m$ and $s_i=r_i/m$ on
$\cB_n$. The two families of divisors in \eqref{eq:tran} and
\eqref{eq:mel} are
\begin{equation}\label{eq:fg}
 f_{\ell k}=\Omega\cdot\ell-\pi k,\qquad
 g_{\ell ij}=f_{\ell,n_i-n_j}-s_i+s_j .
\end{equation}
All constants below are independent of $n$.

\begin{proposition}\label{prop:measure}
For sufficiently small $\rho$ and every $n\ge1$ we have
\begin{equation}\label{eq:stepmeasure}
 \frac{\meas(\cB_n\setminus\cB_{n+1})}{\meas(\cB)}
      \le C_\mu\gamma_n\,\rho^{\delta_*},\qquad
 \delta_*=\frac{\min\{b_0-d,\tau-b_0-d\}}{\tau_*+1}-1>0.
\end{equation}
\end{proposition}
\begin{proof}
\emph{Persistence of the gaps at low angle frequencies.}
By Lemma~\ref{lem:twist}, each divisor in \eqref{eq:fg} differs
from its value at zero amplitude by at most $C_\mu\rho L$. Indeed,
normalization makes the leading spatial term $\pi(n_i-n_j)$
independent of $b$, so this bound is uniform in the individual
normal indices. Choose
\[
 L_*=c_0\rho^{-1/(\tau_*+1)},\qquad
 C_\mu c_0^{\tau_*+1}\le\gamma_*/2 .
\]
For $2\le L\le L_*$ the perturbation is at most
$(\gamma_*/2)L^{-\tau_*}$. Both tests then follow from
Lemma~\ref{lem:base}, \eqref{eq:exponents} and the choice of $\gamma$.
The angle-independent gaps were treated separately in
Section~\ref{sec:steps}.

\smallskip
\noindent\emph{Widths of the resonant strips on $\cB_n$.}
For $L>L_*$ set $v=W^\tr\ell/|W^\tr\ell|$, using the Euclidean
norm. Since $W$ is invertible, $|W^\tr\ell|\ge c L$ whenever
$\ell\ne0$. For any two points $b,b'\in\cB_n$ on a line parallel
to $v$ we have
\[
 |\rho\,\ell\cdot W(b-b')|=\rho |W^\tr\ell|\,|b-b'|.
\]
For either function $\mathfrak g$ in \eqref{eq:fg}, Lemma~\ref{lem:twist} yields
\begin{align}
 |\mathfrak g(b)-\mathfrak g(b')|
 &\ge (c\rho L-C_\mu\eps^3L-C_\mu\rho)|b-b'|
 \notag\\
 &\ge c'\rho L |b-b'| .\label{eq:twopoint}
\end{align}
Indeed, the two normal corrections contribute at most $C_\mu\rho$
to the Lipschitz seminorm. Relative to $\rho L$, the total error
is at most $C_\mu(\eps+L_*^{-1})$, which tends to zero uniformly
in the indices. This argument uses only the values of the divisors
at pairs of points in $\cB_n$.

For $h>0$, the intersection of $\{b\in\cB_n:|\mathfrak g(b)|<h\}$
with any such line has diameter at most $2h/(c'\rho L)$ by
\eqref{eq:twopoint}. This bounds the entire slice even if it has
infinitely many connected components. The sublevel set is Borel
by relative continuity on the compact set $\cB_n$. The projection
of the original box onto $v^\perp$ has uniformly bounded
$(d-1)$-dimensional volume. Fubini's theorem, or the diameter
bound alone if $d=1$, gives
\begin{equation}\label{eq:strip}
 \frac{\meas\{b\in\cB_n:|\mathfrak g(b)|<h\}}{\meas(\cB)}
       \le C_\mu\frac{h}{\rho L}.
\end{equation}

\smallskip
\noindent\emph{Counting pairs of normal indices.}
Fix $\ell$. Since $\Omega$ and $|s|_*$ are bounded, the transport
test can fail only for $|k|\le C_\mu L$ and the normal test only
for $|n_i-n_j|\le C_\mu L$. Remove the transport strips first.
For the remaining parameters, if
\[
 \min(|n_i|,|n_j|)>C_1\gamma_n^{-1} L^{b_0},
\]
then $|s_i|+|s_j|\le\tfrac12\gamma_n L^{-b_0}$ for a fixed sufficiently
large $C_1$. The triangle inequality gives
\[
 |g_{\ell ij}|\ge \tfrac12\gamma_n L^{-b_0}
                    \ge\gamma_n^2 L^{-\tau}.
\]
Thus these pairs require no further exclusions. For each remaining
pair we may choose an endpoint with at most
$C_\mu\gamma_n^{-1} L^{b_0}$ possible signed indices. There are
at most $C_\mu L$ choices for the signed difference. Allowing for
both choices of endpoint and the multiplicity $d$ at index zero,
we obtain at most $C_\mu\gamma_n^{-1} L^{b_0+1}$ ordered pairs.

\smallskip
\noindent\emph{Summation.}
Apply \eqref{eq:strip} with $h=\gamma_n L^{-b_0}$ for the
transport divisors and $h=\gamma_n^2 L^{-\tau}$ for the normal
divisors. Multiplying by the respective counts and summing over
the $O_d(L^{d-1})$ angle labels in each shell gives
\begin{align*}
 \frac{\meas(\cB_n\setminus\cB_{n+1})}{\meas(\cB)}
 &\le \frac{C_\mu\gamma_n}{\rho}
     \sum_{L>L_*} L^{d-1}\big(L^{-b_0}+L^{b_0-\tau}\big)\\
 &\le \frac{C_\mu\gamma_n}{\rho}
       \big(L_*^{d-b_0}+L_*^{d+b_0-\tau}\big).
\end{align*}
The definition of $L_*$ gives \eqref{eq:stepmeasure}. Both exponents
$b_0-d$ and $\tau-b_0-d$ exceed $\tau_*+1$ by
\eqref{eq:exponents}, so $\delta_*>0$.
\end{proof}

We can now construct the parameter sets and the iterates by
simultaneous induction. At step zero every amplitude passes both
tests. Once $\cW_n$ has been constructed on $\cB_n$ for $n\ge1$
with the inductive bounds, Lemma~\ref{lem:first} and
Lemma~\ref{lem:twist} apply on all of $\cB_n$.
Proposition~\ref{prop:measure} bounds the relative measure lost
in passing to $\cB_{n+1}$. Every finite sum of these losses is at
most $C_\mu\rho^{\delta_*}\sum_{n\ge1}\gamma_n$, which is less
than $1/2$ for sufficiently small $\rho$. Thus $\cB_{n+1}$ is
nonempty, and Proposition~\ref{prop:step} gives the next iterate
on this set.

\section{Passage to the limit}\label{sec:limit}

\begin{proof}[Proof of Theorem~\ref{thm:main}]
The intersection $\cB_{\eps,\mu}=\bigcap_{n\ge0}\cB_n$ is compact.
Summing \eqref{eq:stepmeasure} in Proposition~\ref{prop:measure} gives
\eqref{eq:measuremain} with $\eta=2\delta_*$, since $\rho=\eps^2$
and $\sum_{n\ge1}\gamma_n=\gamma$.

Restrict all iterates to $\cB_{\eps,\mu}$. The spaces defined by
the Fourier norms and the weighted supremum norm on diagonal
sequences are complete, as are the corresponding spaces of
Lipschitz families. Thus \eqref{eq:increment} and
\eqref{eq:tailseries} give a limit $\cW_\infty$ satisfying
\begin{equation}\label{eq:limitest}
 \|\cW_\infty-\cW_n\|_{s_0+3p}\le C_\mu N_n^{-A+60p},\qquad
 \|\cW_\infty-\cW_0\|_{s_0+3p}\le C_\mu\rho ,
\end{equation}
where the second bound uses \eqref{eq:sharp}. By
\eqref{eq:nextdefect} and \eqref{eq:defectlip} all four defects
vanish at $\cW_\infty$. In applying the continuity estimate to
the kernels we use the fixed low-order construction of
Section~\ref{sec:kernel}. Estimate \eqref{eq:limitest} supplies
all the required derivatives. In particular, $E_\infty=0$.

\smallskip
\noindent\emph{Uniform nonresonance in the limit.}
Since $\gamma_n$ tends to zero, we choose a finite step for each
angle label and compare the divisors at that step with their limits.
For $\ell\ne0$, put $L=1+|\ell|_1$ and $n=\lceil\log_2 L\rceil$.
Then $\gamma_n\ge\gamma/(2L)$ and $N_n\ge N_0^{L^\sigma}$ with
$\sigma=\log_2(3/2)>0$. The leading spatial term $\pi k$ cancels
when we subtract two normalized divisors with the same indices.
By \eqref{eq:limitest} the change in either divisor from step $n$
to the limit is at most
\[
 C_\mu L N_n^{-A+60p}
 \le C_\mu L N_0^{-(A-60p)L^\sigma}
 \le \tfrac18\gamma^2 L^{-\tau-2}.
\]
Since $(\log L)/L^\sigma$ is bounded, one choice of $N_0$ suffices
for the last inequality to hold for all $L\ge2$. The tests
\eqref{eq:tran} and \eqref{eq:mel} at step $n$ therefore imply
\begin{align*}
 |(\omega_\infty/m_\infty)\cdot\ell-\pi k|
   &\ge \tfrac14\gamma L^{-b_0-1},\\
 |(\omega_\infty/m_\infty)\cdot\ell-
                (\nu_{i,\infty}-\nu_{j,\infty})/m_\infty|
   &\ge \tfrac18\gamma^2 L^{-\tau-2}.
\end{align*}
Taking $k=0$ and using $m_\infty\ge1/2$ gives the Diophantine
bound with $c=\gamma/8$ and $\tau_{\mathrm D}=b_0+1$, uniformly
in $b$ and $\eps$.

\smallskip
\noindent\emph{Reconstruction and embedding.}
Write $\omega=\omega_\infty$ and $K=K_\infty$. By
\eqref{eq:physicalerror}, the velocity is $(T_0K)_o=D_\omega U$
and the displacement $U=\partial_x^{-1}(T_0K)_e$ solves
\eqref{eq:profile}. The symmetries pass to the limit and give
\eqref{eq:parity}. As $U$ is odd and two-periodic
in $x$, it vanishes at both endpoints. The Fourier norm controls the
$C^{r_*}$ norm, so \eqref{eq:preexpand} and \eqref{eq:limitest}
give \eqref{eq:profilemain}. For small $\eps$ we have
$1-\AN(\eps\Zs(K))\ge1/2$, and the solution stays in the
hyperbolic region. Since the profile equation holds at every
angle, the initial phase is arbitrary.

To prove the embedding assertion, project $K$ onto its $d$ selected
complex Fourier coefficients. For $K_0$ these coefficients are
$d_i e^{\ii\theta_i}/2$. Choose lifts with
$\theta-\theta'\in[-\pi,\pi]^d$. The chord inequality gives a
lower bound of $(\min_i d_i/\pi)|\theta-\theta'|$ for the distance
between the projected points. By \eqref{eq:preinitial} and
\eqref{eq:limitest}, passing from $K_0$ to $K$ changes the
projection by $O_\mu(\eps)$ in $C^1$. Thus a positive lower
Lipschitz bound persists, and the differential has full rank.

Reconstruction defines a bounded linear isomorphism from the real
mean-zero subspace of $L^2(\mathbb S)$ onto
$H^1_0(0,1)\times L^2(0,1)$. After odd extension of both components,
the inverse maps $(U,V_0)$ to $T_0^{-1}(U_x+V_0)$. Indeed, $U_x$
is then even with mean zero, and $T_0^{-1}$ is bounded by
Section~\ref{sec:frame}. It follows that the pair
$\eps(U,D_\omega U)$ defines an embedding. Each fundamental
coefficient $[U]_i=a_i+O_\mu(\rho)$ is nonzero.

Finally, \eqref{eq:wexp} passes to the limit on the same compact
set with its Lipschitz bound, proving \eqref{eq:freq}.
\end{proof}

\begin{remark}
By \eqref{eq:normtwist} and \eqref{eq:twistcondition}, the
normalized frequency map $\Omega=\omega/m$ satisfies
$c_\mu\rho |b-b'|\le|\Omega(b)-\Omega(b')|\le C_\mu\rho |b-b'|$
on the retained set. The same estimate holds for $\omega$ if
$\Mt$ is invertible. For the amplitude exclusion argument the
invertibility of $W$ suffices.
\end{remark}

\section{Explicit nonlinearities and the scope of the twist condition}\label{sec:laws}

\subsection{A pure quadratic strain law}\label{sec:quad}
Consider $\AN=\lambda p$, $\BN=\FN=0$ with $\lambda\ne0$.
The argument applies to every finite mode set, with no restrictions
on additive relations among the spatial indices. Write $x_i=P_i^2$,
$E_i=\cos\theta_i\cos(P_i x)$ and $P=U_{0x}=\sum_i a_i P_i E_i$.
Let $\Sigma$ be the union of the Fourier supports of the products
$E_iE_j$ in the joint variables $(\theta,x)$. Define the scalar
multiplier $\mathcal T_2$ by
\[
 \mathcal T_2(\ell,n)=
 \begin{cases}
 \displaystyle\frac{(\pi n)^2}
 {(\pi n)^2+\mu-(\alpha\cdot\ell)^2},
                           &(\ell,n)\in\Sigma,\quad n\ne0,\\[4pt]
 0,                        &\text{otherwise}.
 \end{cases}
\]
We verify below that all denominators used in this definition are
nonzero for every $\mu>0$. Restricting the multiplier to $\Sigma$
allows us to extend the twist formulas beyond $\mathfrak M$.
For example, if $S=\{1\}$ and $\mu=5\pi^2/3$, then
$9\pi^2+\mu=4(\pi^2+\mu)$. The resonant label $(2,3)$ lies outside
$\Sigma$. In the next display $\mathcal L_\alpha^{-1}$ denotes the
multiplier given by the reciprocal symbol on $\Sigma\cap\{n\ne0\}$
and by zero elsewhere. Equation~\eqref{eq:u1} gives
\[
 U_1=-\frac{\lambda}{2}\mathcal L_\alpha^{-1}\partial_x(P^2),
 \qquad \partial_x U_1=\frac{\lambda}{2}\mathcal T_2(P^2).
\]
Here $c_1=-\lambda P/2$ and
$c_2=-\lambda\partial_x U_1/2-\lambda^2 P^2/8$. The first term in
$c_2$ integrates to zero. On an exponential with temporal frequency
$\Omega$ and spatial frequency $k$, the operator taking $c_1$ to
$\partial_x\beta_1$ has symbol $k/(\Omega-k)$. The arithmetic mean
of this symbol over the four labels $(\pm\alpha_j,\pm P_j)$ is
\[
 \frac12\left(\frac{P_j}{\alpha_j-P_j}
                 -\frac{P_j}{\alpha_j+P_j}\right)=\frac{x_j}{\mu}.
\]
The mean square of the $j$th summand of $c_1$ is
$\lambda^2 x_j b_j/16$. Therefore
\begin{equation}\label{eq:squad}
 \st_j=-\frac{\lambda^2 x_j}{32}
        +\frac{\lambda^2 x_j^2}{16\mu}
       =\frac{\lambda^2 x_j(2x_j-\mu)}{32\mu}.
\end{equation}

The second-order forcing is $\lambda\partial_x(P\partial_x U_1)$.
Integrating by parts in the projection onto the $i$th harmonic
gives
\[
 a_i(\Mt b)_i=-2\lambda^2P_i
            \av{E_iP\mathcal T_2(P^2)} .
\]
For $i\ne j$, $\av{E_i^2\mathcal T_2(E_j^2)}=0$, since $2P_j$ is
the only spatial frequency that survives in $\mathcal T_2(E_j^2)$.
The cross term $E_iE_j$ occurs twice in the expansion of $P^2$.
Collecting coefficients gives
\begin{equation}\label{eq:Mquad}
 \begin{aligned}
 \Mt_{ii}&=-2\lambda^2 x_i^2\av{E_i^2\mathcal T_2(E_i^2)},\\
 \Mt_{ij}&=-4\lambda^2 x_i x_j\av{E_iE_j\mathcal T_2(E_iE_j)}
                         \qquad(i\ne j).
 \end{aligned}
\end{equation}
Only two terms in the expansion of $E_i^2$ contribute.
The term $\cos(2P_i x)/4$ has squared norm $1/32$ and multiplier
$4x_i/(4x_i+\mu)$. The term $\cos(2\theta_i)\cos(2P_i x)/4$ has
squared norm $1/64$ and multiplier $-4x_i/(3\mu)$. Thus
\[
 \av{E_i^2\mathcal T_2(E_i^2)}
      =\frac{x_i}{8(4x_i+\mu)}-\frac{x_i}{48\mu}.
\]
For $i\ne j$, the product $E_iE_j$ has four orthogonal components
$\cos(\theta_i+\sigma\theta_j)\cos((P_i+\tau P_j)x)/4$ with
$\sigma,\tau=\pm1$. Each has squared norm $1/64$, so
\begin{equation}\label{eq:quadS}
 \av{E_iE_j\mathcal T_2(E_iE_j)}=\frac{S_{ij}}{64},\qquad
 S_{ij}=\sum_{\sigma,\tau=\pm1}
 \frac{(P_i+\tau P_j)^2}{2\tau P_iP_j-\mu-2\sigma\alpha_i\alpha_j}.
\end{equation}
For $i\ne j$ we have
\[
 (\alpha_i\alpha_j)^2-(P_iP_j+\mu)^2=\mu(P_i-P_j)^2\ge0.
\]
Hence each denominator in \eqref{eq:quadS} is at most $-3\mu$
when $\sigma=1$ and at least $\mu$ when $\sigma=-1$.
Together with the diagonal calculation, these bounds establish
the claimed nonresonance on $\Sigma\cap\{n\ne0\}$ for every $\mu>0$.

To test the determinant, we first eliminate the square roots in
\eqref{eq:quadS} by summing over $\sigma$. Set $H=x_i+x_j$,
$J=x_ix_j$ and $q'=P_iP_j$. For either sign of $\tau$ the two
fractions have common denominator
\[
 (2\tau q'-\mu)^2-4(x_i+\mu)(x_j+\mu)
             =-\mu(4H+4\tau q'+3\mu).
\]
The numerator is $2(H+2\tau q')(2\tau q'-\mu)$. Summation over
$\tau$ therefore gives the exact rational expression
\[
 \mu S_{ij}=-4\,\frac{8HJ+20\mu J-4\mu H^2-3\mu^2H}
                         {(4H+3\mu)^2-16J}.
\]
In particular
\[
 \lim_{\mu\downarrow0}\mu S_{ij}
 =-\frac{2HJ}{H^2-J}
 =-\frac{2x_ix_j(x_i+x_j)}{x_i^2+x_ix_j+x_j^2}.
\]
We use this limit only to show that a rational determinant is
not identically zero. The estimates in the iteration need not be
uniform as $\mu$ tends to zero.

Write $\Lambda=\Al$ and $\be=(1,\ldots,1)^\tr$. Each entry of
$\Lambda W=\Mt/2-\diag(\alpha_i^2)\be\st^\tr$ is now a rational
function of $\mu$. Set
$B_\mu=-16\mu\Lambda W\diag(x_j^{-3})/\lambda^2$.
Equations \eqref{eq:squad}--\eqref{eq:quadS} give
\[
 \begin{aligned}
 (B_\mu)_{ii}&=\frac23+\frac{z_i}{2}-\frac{z_i^2}{2}
                         +\frac{2z_i}{4+z_i},\qquad z_i=\frac{\mu}{x_i},\\
 (B_\mu)_{ij}&=\frac{x_i}{2x_j^2}\,\mu S_{ij}
                 +\frac{(x_i+\mu)(2x_j-\mu)}{2x_j^2}
                                  \qquad (i\ne j).
 \end{aligned}
\]
As $\mu\downarrow0$, the diagonal entries tend to $2/3$ and the
off-diagonal entries to $x_i/x_j-x_i HJ/(x_j^2(H^2-J))$.
Simplifying the latter expression yields
\begin{equation}\label{eq:gram}
 -\frac{16\mu}{\lambda^2}\Al W\diag(x_j^{-3})
 \ \longrightarrow\ \frac13 I+
 \left(\frac{x_ix_j}{x_i^2+x_ix_j+x_j^2}\right)_{i,j=1}^d .
\end{equation}
We use positive definiteness only for the limiting matrix. Indeed,
when $d=1$ the entry $(B_\mu)_{11}$ changes sign as $\mu$ ranges
over the positive axis.

The matrix $Q=(q_{ij})$ with $q_{ij}=x_ix_j/(x_i+x_j)^2$
is a Gram matrix since
\[
 q_{ij}=\int_0^\infty (x_i e^{-t x_i})(x_j e^{-t x_j})\,t\,\dd t .
\]
The entries of $Q$ are at most $1/4$. For every $k\ge1$, the
entrywise power $Q^{\circ k}$ is the Gram matrix of the $k$th
tensor powers of the same vectors and is therefore positive
semidefinite. The entries of the matrix in parentheses in
\eqref{eq:gram} are $q_{ij}/(1-q_{ij})$. This matrix is thus
$\sum_{k\ge1}Q^{\circ k}$, so the limit in \eqref{eq:gram} is
bounded below by $I/3$ as a quadratic form.

It follows that the rational function $\det(\Al W)$ is nonzero
except at finitely many positive masses, for each fixed $S$.
Excluding these finite sets for all choices of $S$ removes at most
countably many points from the full-measure set $\mathfrak M$.

We can also locate the exceptional masses arithmetically. Set
$y=\mu/\pi^2$. Every entry of $\Al W/(\lambda^2\pi^4)$ is a
rational function of $y$ with rational coefficients. Indeed, we
can factor $\pi^2$ out of both the numerator and the denominator
of each summand in \eqref{eq:quadS} and sum over $\sigma$ to
eliminate the square roots. The diagonal formula and
\eqref{eq:squad} give the same scaling for the remaining entries.
The resulting nonzero rational determinant can vanish only at
algebraic $y$. For positive algebraic $\mu$, algebraicity of $y$
would imply algebraicity of $\pi^2$. Thus the transcendence of
$\pi$ suffices to rule out these zeros. Proposition~\ref{prop:algebraic}
supplies the separate quantitative bounds on the small divisors
needed for the iteration.

\subsection{Constant cubic coefficients}
Assume $N_2=0$ and write $D_i=P_i^2$ and $L_i=\alpha_i^2$.
Consider the cubic terms determined by
\begin{equation}\label{eq:cubiclaw}
 \AN_2=a u^2+b_*p^2+c_*v^2,\qquad
 \BN_2=d_*pv,\qquad
 \FN_3=e u^3+f u p^2+g_*u v^2 .
\end{equation}
These exhaust the constant-coefficient cubic terms allowed by
\eqref{eq:sym} in the normalized equation. The scalar coefficient
$b_*$ is distinct from the amplitude vector $b$. Higher-order
terms are arbitrary subject to our hypotheses. Since
$U_1=\beta_1=0$, we have
\[
 \st_j=-\tfrac18(a+b_*D_j+c_*L_j).
\]
Indeed, each undifferentiated mode of unit amplitude has mean
square $1/4$, and $pv$ has zero mean. Projection onto the
fundamental harmonics gives
\begin{align}
 16\Mt_{ii}&=-9aD_i-3b_*D_i^2-3c_*D_iL_i+d_*D_iL_i
                  +9e+3fD_i+3g_*L_i ,\label{eq:mcubic}\\
 4\Mt_{ij}&=-a(D_i+2D_j)-b_*D_iD_j-c_*D_iL_j
                   +3e+fD_j+g_*L_j\qquad(i\ne j).\notag
\end{align}
To check these coefficients, write $C_i=\cos\theta_i$,
$S_i=\sin\theta_i$, $s_i=\sin(P_i x)$ and $c_i=\cos(P_i x)$
in this calculation. For a single mode of unit amplitude, the
factors $u,p,v,u_{xx},u_{tx}$ are respectively
\[
 C_i s_i,\quad P_i C_i c_i,\quad -\alpha_i S_i s_i,\quad
 -D_i C_i s_i,\quad -P_i\alpha_i S_i c_i .
\]
The projection multiplies the product by $4C_i s_i$ before
averaging. The fourth power of a sine or cosine has mean $3/8$,
and the product of their squares has mean $1/8$. In particular,
the coefficient of the mixed derivative term is
$4D_i L_i/64=D_iL_i/16$.

For distinct labels, the product of two squared spatial harmonics
has mean $1/4$. In $u^2u_{xx}$, the factor $u_{xx}$ carries label
$i$ in one contribution and label $j$ in two, giving
$-(D_i+2D_j)/4$. In $p^2u_{xx}$ and $up^2$, terms with different
labels on the two factors of $p$ vanish because $s_ic_i s_jc_j$
has zero spatial mean. In $v^2u_{xx}$ and $uv^2$, the corresponding
terms vanish upon averaging over the angles. In $pv u_{tx}$,
time parity forces $p$ to carry label $i$, and the spatial mean
of $s_ic_i s_jc_j$ again vanishes. This proves \eqref{eq:mcubic}.

Substitution into \eqref{eq:twistdef} yields a diagonal matrix
plus a rank-one correction,
\begin{equation}\label{eq:rank}
 \begin{aligned}
 32\Al W&=\diag(t_i)+4\be z_*^\tr ,\\
 t_i&=3aD_i+b_*D_i^2+(c_*+d_*)D_iL_i-3e-fD_i-g_*L_i,\\
 (z_*)_j&=a(\mu-2D_j)+\mu(b_*D_j+c_*L_j)+3e+fD_j+g_*L_j .
 \end{aligned}
\end{equation}
We apply this formula to the following examples.
\begin{enumerate}
\item For $\partial_x(u_x^3)$ take $b_*=3$ and set all other
coefficients to zero. With $D=\diag(D_i)$, we obtain
\[
 W=\tfrac3{32}\diag(\alpha_i^{-1})(D+4\mu\be\be^\tr)D .
\]
The middle factor is positive definite, so $W$ is invertible.
\item For $\lambda u_x u_t u_{tx}$ the only nonzero coefficient
is $d_*=\lambda$. In this case
\begin{equation}\label{eq:mixed}
              W=\frac{\lambda}{32}\diag(D_i\alpha_i).
\end{equation}
This matrix is invertible for every $\mu>0$ when $\lambda\ne0$.
\item For $\lambda u^2u_{xx}$ we take $a=\lambda$ and set all
other coefficients to zero. Factoring $3\lambda\diag(D_i)$ out of
the right side of \eqref{eq:rank} leaves a rank-one perturbation
of the identity with determinant
\[
     1+\frac43\left(\mu\sum_i D_i^{-1}-2d\right).
\]
Thus the twist condition fails at precisely one positive mass,
$\mu=(8d-3)/(4\sum_i D_i^{-1})$.
\item For \eqref{eq:BI} let $R_*=1+p^2-v^2$. Multiplying the
equation by $R_*^{3/2}$ gives the differential part
$(1+p^2)u_{tt}-(1-v^2)u_{xx}-2pv u_{tx}$ and the term
$\mu u R_*^{3/2}$. Division by $1+p^2$ gives
$b_*=c_*=1$, $d_*=-2$, $f=\mu/2$, $g_*=-3\mu/2$, $a=e=0$.
Thus $t_i=3\mu^2/2$ and $(z_*)_j=\mu D_j-\mu^2/2$.
The determinant of the right side of \eqref{eq:rank} is
$(3\mu^2/2)^{d-1}(3\mu^2/2+4\sum_j(z_*)_j)$. For this $S$ the
only positive mass at which the twist condition fails is
\[
                   \mu=\frac{8\sum_j D_j}{4d-3}.
\]
The small solutions have $R_*>0$, justifying the normalization.
\end{enumerate}
Both exceptional masses just computed are nonzero rational
multiples of $\pi^2$, hence transcendental. As $S$ varies, they
form a countable set. Together with Proposition~\ref{prop:algebraic}
and Section~\ref{sec:quad}, this proves the constant-coefficient
assertions of Corollary~\ref{cor:laws}.

\subsection{A nonconstant leading coefficient}
For the mixed derivative term, we can allow a variable coefficient
under a single condition independent of the finite mode set $S$.
Consider $h(x)u_xu_tu_{tx}$, where $h$ is smooth, even and
two-periodic. Suppose
\begin{equation}\label{eq:spatial}
             0<h_{\min}=\min h,\qquad h_{\max}=\max h<2h_{\min}.
\end{equation}
The calculation also applies if $-h$ satisfies \eqref{eq:spatial}.
Set $f_i(x)=\sin(P_i x)\cos(P_i x)$ and form the Gram matrix
$G_{ij}=\tfrac12\int_0^2 h(x) f_i(x) f_j(x)\,\dd x$.
Since the angle average of $pv$ vanishes at each $x$, the speed
shift is zero. In the projection of $pv u_{tx}$ the two angular
sine factors must carry the same label, and the cosine
factor must carry the test label. Including the factor four from
the projection, the angle average is one for distinct labels and
$1/2$ when they agree. Hence
\[
 \Mt_{ij}=(1-\tfrac12\delta_{ij})P_iP_j\alpha_j^2 G_{ij},\qquad
 W=\tfrac12\diag(P_i/\alpha_i)
       \big(G-\tfrac12\diag(G_{ii})\big)\diag(P_j\alpha_j^2).
\]
Since $f_i=\sin(2P_i x)/2$, the unweighted Gram matrix is $I/8$.
Under \eqref{eq:spatial} we have $h_{\min}I/8\le G\le h_{\max}I/8$ and
therefore
\[
 G-\tfrac12\diag(G_{ii})
       \ \ge\ \tfrac1{16}(2h_{\min}-h_{\max}) I>0 .
\]
Replacing $h$ by $-h$ reverses the sign of the middle factor
in $W$ and preserves invertibility. Thus \eqref{eq:twistcondition}
holds for every finite $S$ and every positive mass. Existence
still requires the arithmetic hypotheses on the mass. For instance,
$h(x)=1+\delta\cos(\pi x)$ satisfies \eqref{eq:spatial} for
$|\delta|<1/3$. This completes the proof of Corollary~\ref{cor:laws}.

\begin{remark}[Boundary compatibility]
The inequalities in \eqref{eq:spatial} alone do not ensure the
odd extension in Theorem~\ref{thm:main}. Indeed, take
$h(x)=1+\delta\sin(\pi x)$ with $0<\delta<1/3$. Then
\eqref{eq:spatial} holds, but $h'(0)\ne0$. For a $C^4$ solution
odd in space, $u_{xx}$, $u_{xxxx}$ and $u_{ttxx}$ vanish at
$x=0$. The product $q=u_xu_tu_{tx}$ is odd in space, with
$q_x(t,0)=u_x(t,0)u_{tx}(t,0)^2$. Differentiating the equation
twice in $x$ and passing to the limit as $x\downarrow0$ gives
\[
               2h'(0)u_x(t,0)u_{tx}(t,0)^2=0 .
\]
Excite a single mode with initial phase $\pi/4$. At $(t,x)=(0,0)$
the expansions in Theorem~\ref{thm:main} would give
\[
 u_x=\eps a_1P_1/\sqrt2+O(\eps^2),\qquad
 u_{tx}=-\eps a_1P_1\alpha_1/\sqrt2+O(\eps^2),
\]
a contradiction. This argument concerns the asserted odd extension
and leaves open the existence of solutions with other boundary
regularity.
\end{remark}

\subsection{A perturbation test and a degenerate example}
Fix an equation satisfying the hypotheses of Theorem~\ref{thm:main}
without imposing the twist condition, and add $\lambda u_xu_tu_{tx}$ to
its left side. This leaves both the quadratic correction and the
first-order transport equation unchanged. By \eqref{eq:twistdef}
and \eqref{eq:mixed},
\[
           W(\lambda)=W(0)+\frac{\lambda}{32}\diag(D_i\alpha_i).
\]
For fixed $\mu\in\mathfrak M$ and $S$, $\det W(\lambda)$ is a
polynomial of degree $d$ with nonzero leading coefficient. Thus
there are at most $d$ exceptional real values of $\lambda$ for
this $S$ and at most countably many for all $S$ together.
We keep $\lambda$ fixed throughout the iteration.

The twist can vanish even in the presence of a quadratic term in
the principal part. To see this, let $w$ solve the linear
Klein--Gordon equation with Dirichlet boundary conditions. Define
$u$ implicitly by $y=x+\lambda u(t,x)$, $u(t,x)=w(t,y)$.
For small smooth solutions this change of variable preserves both
endpoints. The identities $w_y=p/(1+\lambda p)$ and
$w_t=v/(1+\lambda p)$ give
\[
 u_{tt}=\frac{1-\lambda^2v^2}{(1+\lambda p)^2}u_{xx}
       +\frac{2\lambda v}{1+\lambda p}u_{tx}
       -\mu u(1+\lambda p).
\]
Here $c=(1+\lambda v)/(1+\lambda p)$. Taking
$w=\eps U_0(\alpha t,y)$ gives the exact frequency $\alpha$ and
$U=U_0+\eps\lambda U_0U_{0x}+O(\eps^2)$. The first correction
has only quadratic angle labels and hence agrees with the solution
of \eqref{eq:u1}. The exact spatial lift satisfies
$\beta=\lambda\eps U$ and $D_\alpha\beta-c(1+\beta_x)+1=0$, so
$m=1$. Its first variation is the zero-mean solution of
\eqref{eq:b1}. Projecting these exact equations through second
order gives $\Mt=0$, $\st=0$ and $W=0$. In this example the
coordinate change itself produces the tori even though
\eqref{eq:twistcondition} fails. The amplitude exclusion argument
leaves the general degenerate case open.

\subsection{Limits of the result}
Time reversibility ensures solvability at the zero modes in the
iteration. The following example shows why dropping this symmetry
requires an additional hypothesis. We adapt the Lyapunov argument
of Berti, Biasco and Procesi \cite[Proposition~1.1(iii)]{BBPR}
to a quasilinear strain law. Consider
\[
 u_{tt}-u_{xx}+\mu u+\partial_x(u_x^3)+\delta u_t^3=0,\qquad
 \delta>0 .
\]
This equation still admits the odd spatial extension and has the
same principal speed as the cubic strain equation. For any smooth
Dirichlet solution, integration by parts gives
\[
 \frac{\dd}{\dd t}\int_0^1
 \left(\frac{u_t^2+u_x^2+\mu u^2}{2}-\frac{u_x^4}{4}\right)\dd x
               =-\delta\int_0^1 u_t^4\,\dd x .
\]
Along a quasi-periodic solution, the energy returns arbitrarily
close to its initial value at arbitrarily large positive times.
A continuous nonincreasing function with this recurrence at
every initial time is constant. Hence $u_t=0$. Testing the
stationary equation against $u$ gives
$\int_0^1(u_x^2-u_x^4+\mu u^2)\,\dd x=0$, which forces $u=0$
for $\|u_x\|_\infty<1$. Thus the equation admits no nonzero small
recurrent solutions of the proposed form.

The arithmetic assumption on the mass plays a different role.
For example, if $\mu=3\pi^2$ and $1\in S$, then the linear
temporal frequency of the first mode is $2\pi$. The transport
condition \eqref{eq:base-tran} already fails at a unit angle
label. The present argument leaves existence at this resonance
open. It also relies throughout on a single spatial variable and
its reflection, so it gives no higher-dimensional conclusion.

\vspace{2em}
\vspace{8pt}
\noindent\textbf{AI Disclosure.}
During the preparation of this work, the author used OpenAI's ChatGPT and Codex
to assist with developing proof strategies, deriving and checking intermediate
calculations, conducting literature searches, and refining the English exposition.
Every mathematical argument, citation, theorem, and proof presented in this paper
has been rigorously verified and finalized by the author, who bears sole
responsibility for the mathematical validity and content of the manuscript.

\vspace{2em}
\vspace{8pt}
\begin{minipage}{\linewidth}
\textbf{Huining XUE}

College of Artificial Intelligence, Lishui University, 323000, Lishui, Zhejiang, China

Email: \href{mailto:xhn\_lsxy627@lsu.edu.cn}{xhn\_lsxy627@lsu.edu.cn}
\end{minipage}


\begin{thebibliography}{99}
\bibitem{Kuk}
S.~B.~Kuksin, \emph{Hamiltonian perturbations of infinite-dimensional linear
systems with an imaginary spectrum},
Funct. Anal. Appl. \textbf{21} (1987), 192--205.

\bibitem{Way}
C.~E.~Wayne, \emph{Periodic and quasi-periodic solutions of nonlinear wave
equations via KAM theory},
Comm. Math. Phys. \textbf{127} (1990), 479--528.

\bibitem{Pos}
J.~P\"oschel, \emph{Quasi-periodic solutions for a nonlinear wave equation},
Comment. Math. Helv. \textbf{71} (1996), 269--296.

\bibitem{CW}
W.~Craig and C.~E.~Wayne,
\emph{Newton's method and periodic solutions of nonlinear wave equations},
Comm. Pure Appl. Math. \textbf{46} (1993), 1409--1498.

\bibitem{Bou}
J.~Bourgain, \emph{Construction of quasi-periodic solutions for Hamiltonian
perturbations of linear equations and applications to nonlinear PDE},
Int. Math. Res. Not. \textbf{1994} (1994), no.~11, 475--497.

\bibitem{BBi}
M.~Berti and L.~Biasco,
\emph{Branching of Cantor manifolds of elliptic tori and applications to PDEs},
Comm. Math. Phys. \textbf{305} (2011), 741--796.

\bibitem{BBPH}
M.~Berti, L.~Biasco and M.~Procesi,
\emph{KAM theory for the Hamiltonian derivative wave equation},
Ann. Sci. \'Ec. Norm. Sup\'er. (4) \textbf{46} (2013), 301--373.

\bibitem{BBPR}
M.~Berti, L.~Biasco and M.~Procesi,
\emph{KAM for reversible derivative wave equations},
Arch. Ration. Mech. Anal. \textbf{212} (2014), 905--955.

\bibitem{BBPQ}
M.~Berti, L.~Biasco and M.~Procesi,
\emph{Existence and stability of quasi-periodic solutions for derivative wave
equations}, Rend. Lincei Mat. Appl. \textbf{24} (2013), 199--214.
\href{https://doi.org/10.4171/RLM/652}{doi:10.4171/RLM/652}.

\bibitem{KM}
S.~Klainerman and A.~Majda,
\emph{Formation of singularities for wave equations including the
nonlinear vibrating string}, Comm. Pure Appl. Math. \textbf{33} (1980),
241--263.

\bibitem{Del}
J.-M.~Delort, \emph{A quasi-linear Birkhoff normal forms method.
Application to the quasi-linear Klein--Gordon equation on $\mathbb S^1$},
Ast\'erisque \textbf{341} (2012), v+115 pp.

\bibitem{FG}
R.~Feola and F.~Giuliani,
\emph{Long time dynamics of quasi-linear Hamiltonian Klein--Gordon
equations on the circle},
J. Dynam. Differential Equations \textbf{37} (2025), 2003--2075.

\bibitem{BFPT}
M.~Berti, R.~Feola, M.~Procesi and S.~Terracina,
\emph{Reducibility of Klein--Gordon equations with maximal order perturbations},
Mem. Eur. Math. Soc., to appear.
\href{https://arxiv.org/abs/2402.11377}{arXiv:2402.11377}.

\bibitem{CS}
A.~Chatzikaleas and J.~Smulevici,
\emph{Null coordinates for quasi-periodic $(1+1)$-dimensional wave
operators on the circle with applications to reducibility},
\href{https://arxiv.org/abs/2502.04826}{arXiv:2502.04826} (2025).

\bibitem{BB}
M.~Berti and P.~Bolle,
\emph{A Nash--Moser approach to KAM theory},
in \emph{Hamiltonian Partial Differential Equations and Applications},
Fields Inst. Commun. \textbf{75} (2015), 255--284.

\bibitem{BBM}
P.~Baldi, M.~Berti and R.~Montalto,
\emph{KAM for autonomous quasi-linear perturbations of KdV},
Ann. Inst. H. Poincar\'e C Anal. Non Lin\'eaire \textbf{33}
(2016), 1589--1638.

\bibitem{FGPlin}
R.~Feola, F.~Giuliani and M.~Procesi,
\emph{Reducibility for a class of weakly dispersive linear operators
arising from the Degasperis Procesi equation},
Dyn. Partial Differ. Equ. \textbf{16} (2019), 25--94.

\bibitem{FGP}
R.~Feola, F.~Giuliani and M.~Procesi,
\emph{Reducible KAM tori for the Degasperis--Procesi equation},
Comm. Math. Phys. \textbf{377} (2020), 1681--1759.

\bibitem{Mon}
R.~Montalto, \emph{Quasi-periodic solutions of forced Kirchhoff equation},
NoDEA Nonlinear Differential Equations Appl. \textbf{24} (2017), Art.~9.

\bibitem{CG}
Y.~Chen and J.~Geng,
\emph{Linearly stable KAM tori for higher dimensional Kirchhoff equations},
J. Differential Equations \textbf{315} (2022), 222--253.

\bibitem{CGD}
Y.~Chen and J.~Geng,
\emph{Linearly stable KAM tori for one dimensional forced Kirchhoff
equations with refined T\"oplitz--Lipschitz property},
J. Differential Equations \textbf{387} (2024), 324--377.

\bibitem{CuG}
R.~Cui and J.~Geng,
\emph{Linearly stable KAM tori for reversible perturbations of higher
dimensional Kirchhoff equations},
J. Math. Phys. \textbf{67} (2026), 022702.

\bibitem{MPP}
N.~Manojlovic, V.~Perlick and R.~Potting,
\emph{Standing wave solutions in Born--Infeld theory},
Ann. Physics \textbf{422} (2020), 168303.

\bibitem{YZ}
W.~Yan and B.~Zhang,
\emph{Quasi-periodic relativistic strings in the Minkowski space
$\mathbb R^{1+n}$}, J. Geom. Anal. \textbf{31} (2021), 2183--2211.

\bibitem{FM}
R.~Feola and J.~E.~Massetti,
\emph{Non-resonant conditions for the Klein--Gordon equation on the circle},
Regul. Chaotic Dyn. \textbf{29} (2024), 541--564.

\bibitem{Nest}
Y.~Nesterenko, \emph{Mahler and transcendence. Effective constructions
in transcendental number theory}, Doc. Math., Extra Volume
Mahler Selecta (2019), 123--148.
\href{https://ems.press/content/book-chapter-files/27396?nt=1}{EMS Press}.

\end{thebibliography}
\end{document}